\documentclass[12pt,oneside,reqno,fleqn]{amsart}
\usepackage{amssymb}
\usepackage{bbm}
\usepackage{cases}
\usepackage{amsmath,mathtools}
\usepackage{graphicx}
\usepackage{mathrsfs}
\usepackage{stmaryrd}
\usepackage[polish,english]{babel}  
\usepackage{color}
\usepackage{soul}
\usepackage[dvipsnames]{xcolor}
\usepackage{amsfonts}
\usepackage{amsmath,amssymb,amsthm}
\usepackage{libertine}
\usepackage[T1]{fontenc}
\usepackage[libertine,varbb]{newtxmath}
\usepackage[colorlinks,linkcolor=Red,citecolor=Red,urlcolor=Red]{hyperref}
\usepackage[shortlabels] {enumitem}
\usepackage[nameinlink,capitalize]{cleveref}
\crefformat{equation}{#2(#1)#3}
\Crefformat{equation}{#2(#1)#3}
\crefrangeformat{equation}{#3(#1)#4--#5(#2)#6}
\Crefrangeformat{equation}{#3(#1)#4--#5(#2)#6}
\crefmultiformat{equation}{#2(#1)#3}{ and~#2(#1)#3}{, #2(#1)#3}{ and~#2(#1)#3}
\Crefmultiformat{equation}{#2(#1)#3}{ and~#2(#1)#3}{, #2(#1)#3}{ and~#2(#1)#3}
\crefrangemultiformat{equation}
 {#3(#1)#4--#5(#2)#6}{ and~#3(#1)#4--#5(#2)#6}
 {, #3(#1)#4--#5(#2)#6}{ and~#3(#1)#4--#5(#2)#6}
\Crefrangemultiformat{equation}
 {#3(#1)#4--#5(#2)#6}{ and~#3(#1)#4--#5(#2)#6}
 {, #3(#1)#4--#5(#2)#6}{ and~#3(#1)#4--#5(#2)#6}
\usepackage{todonotes}
\usepackage[spacing=true,kerning=true,tracking=true,letterspace=50]{microtype}
\usepackage{orcidlink}
\usepackage{ulem}
\usepackage{verbatim}
\usepackage[T1]{fontenc}  
\usepackage[utf8]{inputenc}  
\usepackage{CJKutf8}
\usepackage{graphicx}
\hypersetup{pdftitle={Singular Drifts and Multiplicative Fractional Noise: Euler and Milstein schemes}, pdfauthor={Ke Song, Chengcheng Ling, Haiyi Wang and Sheng Wang}}
\numberwithin{equation}{section}

\newcommand{\be}{\begin{eqnarray}}
\newcommand{\ee}{\end{eqnarray}}
\newcommand{\ce}{\begin{eqnarray*}}
\newcommand{\de}{\end{eqnarray*}}
\newtheorem{theorem}{Theorem}[section]
\newtheorem{lemma}[theorem]{Lemma}
\newtheorem{proposition}[theorem]{Proposition}
\newtheorem{corollary}[theorem]{Corollary}
\theoremstyle{remark}

\newtheorem{example}[theorem]{Example}
\newtheorem{remark}[theorem]{Remark}
\newtheorem{definition}[theorem]{Definition}

\crefname{eqn}{Equation}{Equations}
\crefname{assumption}{Assumption}{Assumptions}
\crefname{innercustomthm}{Condition}{Conditions}
\crefrangelabelformat{innercustomthm}{#3#1#4-#5#2#6}

\newcommand{\bone}{\mathbf 1}
\newcommand{\indep}{\mathrel{\perp\!\!\!\perp}}

\def\={&\!\!=\!\!&}

\def\eps{\varepsilon}

\def\<{{\langle}}
\def\>{{\rangle}}
\def\({{\Big(}}
\def\){{\Big)}}

\def\bx{{\mathbf{x}}}

\def\min{{\mathord{{\rm min}}}}

\def\={&\!\!=\!\!&}
\def\bt{\begin{theorem}}
\def\et{\end{theorem}}
\def\bl{\begin{lemma}}
\def\el{\end{lemma}}
\def\br{\begin{remark}}
\def\er{\end{remark}}
\def\bd{\begin{definition}}
\def\ed{\end{definition}}
\def\bp{\begin{proposition}}
\def\ep{\end{proposition}}
\def\bc{\begin{corollary}}
\def\ec{\end{corollary}}
\def\bx{\begin{example}}
\def\ex{\end{example}}
\def\cA{{\mathcal A}}

\def\cE{{\mathcal E}}
\def\cF{{\mathcal F}}

\def\cH{{\mathcal H}}

\def\cI{{\mathcal I}}
\def\cJ{{\mathcal J}}
\def\cK{{\mathcal K}}
\def\cL{{\mathcal L}}

\def\cN{{\mathcal N}}

\def\cQ{{\mathcal Q}}

\def\cU{{\mathcal U}}

\def\cX{{\mathcal X}}

\def\mE{{\mathbb E}}
\def\E{\mE}

\def\mN{{\mathbb N}}

\def\mP{{\mathbb P}}

\def\mR{{\mathbb R}}

\def\geq{\geqslant}
\def\leq{\leqslant}

\newcommand{\R}{{\mathbb R}}

\renewcommand{\le}{\leq}
\renewcommand{\ge}{\geq}

\usepackage{url}
\allowdisplaybreaks
\makeatletter
\newcommand{\centerdisplaytag}[1][0pt]{%
  \def\emdf@Ra{%
    \hbox to\displaywidth{%
      \rlap{\hbox to\displaywidth{\hfil\raise#1\box4}}%
      \hskip\@mathmargin\unhbox\z@\unskip\hfil}%
  }%
}
\newbox\equationnumber@box
\newcommand{\positionequationnumber}[1]{%
  \let\equationnumber@tag\maketag@@@
  \def\maketag@@@##1{%
    \global\setbox\equationnumber@box\hbox{\equationnumber@tag{##1}}%
    \phantom{\copy\equationnumber@box}%
  }%
  \def\emdf@R{\restore@hfuzz\emdf@Ra}%
  \def\emdf@Ra{%
    \skip@\displayindent minus\displayindent
    \displayindent\z@ \displaywidth\columnwidth
    \spread@equation \everycr{}\tabskip\z@skip
    \halign{\hbox to\displaywidth{####}\cr
      \relax
      \rlap{\hbox to\dimexpr\displaywidth+#1\relax{\hfil\copy\equationnumber@box}}%
      \ifdim\skip@>\z@ \hskip\skip@ \fi
      \hskip\@mathmargin\unhbox\z@\unskip\hfil\cr
      \noalign{\raise@tag}%
      \hfil\box4\cr}%
  }%
}
\makeatother
\AtBeginDocument{%
  \setlength{\abovedisplayskip}{4pt}%
  \setlength{\belowdisplayskip}{4pt}%
  \setlength{\abovedisplayshortskip}{0pt}%
  \setlength{\belowdisplayshortskip}{2pt}%
}
\begin{document}
\title{Singular Drifts and Multiplicative Fractional Noise: Euler and Milstein schemes}
\date{\today}

	\date{\today}
  \author{ Ke Song}
  \address{China University of Petroleum, College of Science, Qingdao, Shandong 266580, China.}
\email{ske2022@126.com}
  \author{ Chengcheng Ling}
 \address{University of Augsburg, Institut f\"ur Mathematik, 
86159 Augsburg,  Germany.}
\email{chengcheng.ling@uni-a.de}
\author{ Haiyi Wang}  
\address{Peking University, School of Mathematical Sciences, China.}
\email{wanghaiyi@stu.pku.edu.cn}
\author{Sheng Wang}
\address{International School for Advanced Studies (SISSA), Via Bonomea, 265, 34136 Trieste TS,
Italy.}
\email{swang@sissa.it}
	\begin{abstract}
	We establish the first strong convergence rates for numerical schemes for stochastic differential equations (SDEs) driven by multiplicative fractional noise with singular drift. The drift is only H\"older continuous: $b\in C^\alpha$ with $\alpha\in(1-\frac{1}{2H},1)$, $H\in(\frac{1}{2},\infty)\backslash\mN$, which aligns with the condition from \cite{DG} for the strong well-posedness of the SDEs. In this setting the known results for regular coefficients and for additive noise do not indicate which rates to expect. For the Euler scheme we obtain the rate $n^{-\min(2H-1,1)}$: it does not depend on $\alpha$ and matches the optimal rate known for regular coefficients, so the singular drift costs nothing. For the Milstein scheme we obtain the rate $n^{-\min(\frac{1}{2}+\alpha H,1)}$. A posteriori, this is the rate known for additive noise (there up to an arbitrarily small loss), where the noise is not discretized; it was not clear beforehand that the multiplicative noise would cost nothing.
		\bigskip
		

	\end{abstract}
	
\maketitle

\section{Introduction}
Let $(\Omega,\cF,\mP)$ carry a two-sided $d_0$-dimensional Brownian motion $W$ and a complete filtration $(\cF_t)_{0\le t\le1}$ such that $\sigma(W_u:u\le0)\subset\cF_0$ and $(W_t-W_0)_{0\le t\le1}$ is Brownian with respect to $(\cF_t)_{0\le t\le1}$. For $0<H<1$, define
\begin{equation}\label{eq:fbm<1}
 B_t^H=\int_{-\infty}^0\bigl((t-r)^{H-\frac{1}{2}}-(-r)^{H-\frac{1}{2}}\bigr)\,dW_r
       +\int_0^t(t-r)^{H-\frac{1}{2}}\,dW_r,
\end{equation}
and for $H\in(1,\infty)\backslash\mN$, define
\begin{equation}\label{eq:fbm>1}
 B_t^H=\int_{0\le r_1\le\cdots\le r_{\lfloor H\rfloor}\le t}
       B_{r_1}^{H-\lfloor H\rfloor}\,dr_1\cdots dr_{\lfloor H\rfloor}.
\end{equation}
For simplicity we write $B=B^H$ for a fixed $H\in(\frac{1}{2},\infty)\backslash\mN$ through the whole paper.
We consider
\begin{equation}\label{eq:fSDE}
 X_t=x_0+\int_0^t b(X_r)\,dr
       +\int_0^t\sigma(X_r)\,dB_r, \qquad x_0\in\mR^d,
 \qquad 0\le t\le1,
\end{equation}
where $b:\mR^{d}\rightarrow\mR^d$ and $\sigma:\mR^{d}\rightarrow\mR^{d\times d_0}$.
 By \cite[Theorem 2 and Definition 1]{DG}, there exists a unique strong solution $X$ of \eqref{eq:fSDE} under the following assumption 
\begin{equation}\label{ass:main}
 b\in C^\alpha\text{ with } 1-\frac{1}{2H}<\alpha<1,\quad
 \sigma\in C_b^3 \text{ and }\exists \lambda>0 \quad \text{ s.t. }\quad 
 \sigma(x)\sigma(x)^T\ge\lambda I_d\quad\forall x\in\mR^d.
\end{equation}
Therein, for $\frac{1}{2}<H<1$, the integral $\int_0^t\sigma(X_r)\,dB_r$ is understood in the Young sense and for $H>1$, it is understood in the classical sense.

Our goal is to study numerical approximations to the solution to \eqref{eq:fSDE} under \eqref{ass:main}. We consider the following two schemes. For $n\in\mN$ and $r\in[0,1]$, denote $k_n(r)=\frac{\lfloor nr\rfloor}{n}$. For deterministic $x_0^n\in\mR^d$,  consider the Euler scheme (also called the naive Euler scheme in \cite{HLN}) %
\begin{equation}\label{eq:EM-fSDE}
 X_t^n=x_0^n+\int_0^t b(X_{k_n(r)}^n)\,dr
       +\int_0^t\sigma(X_{k_n(r)}^n)\,dB_r,
 \qquad 0\le t\le1,
\end{equation}
and the Milstein scheme
\cite{Milstein, FV} 
\begin{equation}\label{eq:Mil-fSDE-1}
    Y_t^n ={}x_0^n+\int_0^t b(Y_{k_n(r)}^n)\,dr +\int_0^t\sigma(Y_{k_n(r)}^n)\,dB_r +\int_0^t\nabla\sigma(Y_{k_n(r)}^n)[\sigma(Y_{k_n(r)}^n)(B_r-B_{k_n(r)})]\,dB_r. 
\end{equation}
Here $\nabla\sigma(x)$ is understood as a linear map in
$\mathcal L(\mR^d,\mR^{d\times d_0})$ defined by
\begin{equation*}
 \bigl(\nabla\sigma(x)[v]\bigr)_{kj}
 :=\sum_{\ell=1}^d\partial_\ell\sigma_{kj}(x)v_\ell,
 \qquad v\in\mR^d,\quad 1\le k\le d,\quad 1\le j\le d_0.
\end{equation*}
Hence $$\int_0^t\nabla\sigma(Y_{k_n(r)}^n)[\sigma(Y_{k_n(r)}^n)(B_r-B_{k_n(r)})]\,dB_r=\sum_{i,j=1}^{d_0}\int_0^t\nabla\sigma_j(Y_{k_n(r)}^n)\,\sigma_i(Y_{k_n(r)}^n)(B_r^i-B^i_{k_n(r)})\,dB_r^j,$$ 
where $\sigma_j$ denotes the $j$th column of $\sigma$.

The numerical analysis of \eqref{eq:fSDE} under \eqref{ass:main} has been entirely open: to the best of our knowledge, for non-Lipschitz $b$ and non-constant $\sigma$ there is no convergence result for any scheme, and even the well-posedness was obtained only recently \cite{CD,DG,DGLL}. Moreover, as explained below, it was not even clear which rates to conjecture, since the regular setting and the additive setting point in different directions. Our main result \cref{thm:main} shows that under \eqref{ass:main} and for $x_0^n=x_0$,
\begin{align}\label{intro:rates}
 \|X-X^n\|_{C^{\frac{1}{2}}([0,1], L^p(\Omega))}\lesssim n^{-\min(2H-1,1)},\qquad
 \|X-Y^n\|_{C^{\frac{1}{2}}([0,1], L^p(\Omega))}\lesssim n^{-\min(\frac{1}{2}+\alpha H,1)}.
\end{align}
We highlight four points. (i) These are the first convergence rates for singular drift and multiplicative fractional noise, including $H>1$. (ii) {\it The singular drift costs nothing in the Euler scheme}: the Euler rate does not depend on $\alpha$ and matches the optimal rate known for regular coefficients \cite{NN, HLN} (and \cite{SLW} for $H>1$). (iii) {\it The multiplicative noise costs nothing in the Milstein scheme}: the Milstein rate is faster than the Euler rate for $\frac12<H<1$ and equals the rate known for additive noise \cite{BDG,SLW}, where the noise is not discretized, and without the $\varepsilon$-loss. As $H\downarrow\frac12$, it agrees with the Brownian Milstein rate in \cite{GLL}. For smooth coefficients it gives the rate $n^{-1}$ for $\frac12<H<1$, which is faster than the modified Euler rate $\gamma_n$ in \eqref{rate:gamma} for $\frac12<H\le\frac34$. (iv) {\it The drift error and the noise error decouple}: the bound \eqref{est:b-term} for the drift term is linear in $X-X^n$ although $b$ is only H\"older continuous, and its remainder $n^{-\min(\frac{1}{2}+\alpha H,1)}$ is faster than the rate $n^{-\min(2H-1,1)}$ of the {\it multiplicative} noise term when $\frac{1}{2}<H<1$. Hence, in the singular setting, improving the convergence of the driving noise also improves the convergence rate of the whole system.

When $\frac{1}{2}<H<1$, $b$ and $\sigma$ are bounded and Lipschitz continuous, $\sigma$ has a Lipschitz continuous derivative and $x_0^n=x_0$, Mishura \cite{MY} shows 
that for any real number $\eps>0$ there exists a random variable $C_\eps$ such that almost surely, $$\sup_{t\in[0,1]}|X_t-X_t^n|\leq C_\eps n^{1-2H+\eps}.$$ 
Moreover, the convergence rate $n^{1-2H}$ is sharp for this scheme, in the sense that $n^{2H -1}(X^n_t-X_t)$ converges to a finite limit that can be nonzero. This has been proved in the one-dimensional case by Nourdin and Neuenkirch in \cite{NN} using
the Doss representation of the solution  and by \cite{HLN} for high dimension  via Malliavin calculus. 
For $b,\sigma\in C_b^3$, \cite{DNT} shows that the piecewise linear interpolation of the Milstein-type scheme obtained by replacing L\'evy area terms by products of noise increments converges pathwise in $C^{\gamma}([0,1])$ at rate $\sqrt{\log n} n^{-H+\gamma}$ for $\frac{1}{3}<\gamma<H<1$. %
Moreover, for $b\in C_b^3$, $\sigma\in C_b^4$ and $x_0^n=x_0$, \cite{HLN} studies the modified Euler scheme
\begin{align}\label{eq:Z}
    Z_t^n ={}&x_0+\int_0^t b(Z_{k_n(r)}^n)\,dr +\int_0^t\sigma(Z_{k_n(r)}^n)\,dB_r+C\int_0^t\sum_{j=1}^{d_0}(\nabla\sigma_j\cdot\sigma_j)(Z_{k_n(r)}^n)\,(r-k_n(r))^{2H-1}\,dr,
\end{align}
where $C>0$ depends on $H, d_0$ and the particular expression of $B$.
The corresponding error $\sup_{0\le t\le1}\|X_t-Z_t^n\|_{L^p(\Omega)}$ has convergence rate $\gamma_n$, where
\begin{align}\label{rate:gamma}
\gamma_n:=\left\{
\begin{array}{cc}
   n^{-2H+\frac{1}{2}},\qquad \qquad H\in(\frac{1}{2},\frac{3}{4}), &  \\ 
 n^{-1}\sqrt{\log n}, \qquad \qquad H=\frac{3}{4},  & \\
n^{-1},  \qquad\qquad  H\in(\frac{3}{4},1). & 
\end{array}\right. 
\end{align} 
These works mainly use the tools from rough path theory \cite{Terry, FH}, which usually require at least Lipschitz regularity of the coefficients.

Since \cite{CG,  HP, GaGu}, it has become clear that the noise itself can {\it regularize } the system so that \eqref{eq:fSDE} is well-posed, even if $b$ is not Lipschitz continuous \cite{GaGe, GG, BLT}. For $H\in(0,1)$, the results in \cite{CG, GaGu} show that 
\eqref{eq:fSDE} with $\sigma\equiv I_d$, i.e. additive noise, is well-posed, mainly by means of the {\it sewing lemma}. Later \cite{GG} extends this result to $H\in(1,\infty)\backslash\mN$ via the shifted {\it stochastic sewing lemma} (SSL). 
 For numerical results, \cite{BDG,SLW}  give the Euler convergence rate $n^{-\min(\frac{1}{2}+\alpha H,1)+\varepsilon}$ for every $\varepsilon>0$ under \eqref{ass:main} with $\sigma\equiv I_d$ via the {\it (shifted) SSL}  \cite{Le}. For Lipschitz drift and additive noise, very recently \cite{MT}  shows the Euler rate $n^{-1}$ for $H\in(\frac{1}{2},1)$. 

These results do not tell us what to expect for \eqref{eq:fSDE} under \eqref{ass:main}. On the one hand, the two known rates come from different mechanisms: in the regular setting with $\frac12<H<1$, the Euler rate $n^{-(2H-1)}$ comes only from the discretization of the noise, while in the additive setting the noise is not discretized, the two schemes coincide and the rate comes only from the drift. On the other hand, for singular $b$ and multiplicative noise the two errors are coupled: the noise error enters the argument of $b$, and using $|b(x)-b(y)|\lesssim|x-y|^\alpha$ directly closes no Gronwall argument and turns $n^{-(2H-1)}$ into $n^{-\alpha(2H-1)}$ only. Whether the regularization by noise compensates this loss completely, partially (giving an $\alpha$-dependent Euler rate) or not at all cannot be inferred from either setting. The Brownian case gives no guidance either: when $H=\frac{1}{2}$, \cite{BDG,LL} give the Euler rate $n^{-\frac{1}{2}+\varepsilon}$, optimal by \cite{DGL}, but \eqref{eq:EM-fSDE} then converges to an It\^o SDE \cite{DG1, GY}, while \eqref{eq:fSDE} is a Stratonovich equation, to which \eqref{eq:EM-fSDE} does not converge in general \cite{FV, DNT}.

The main difficulties are threefold. First, in the multiplicative case, the density estimates for the noise term $\int \sigma(X)\,dB$ are less explicit than those for $B$. The second is to quantify the convergence via SSL, with estimates fine enough that the rates obtained match those in the regular setting and the additive noise case. The third is to improve the rate via a higher-order scheme.

More precisely, in the singular setting, the main difficulty is to estimate the following quantity 
\begin{align*}
   \| \int_s^t \bigl[b(X_r)-b(X_{k_n(r)}^n)\bigr]\,dr\|_{L^p(\Omega)} \text{ for } b \text{ satisfying \eqref{ass:main}}. 
\end{align*}
When $\sigma=I_d$, the way of estimating this quantity is well understood.  We can use the shifted SSL to make the following rigorous for $0\le s<t\le1$ with $s-(t-s)\ge0$,
\begin{align}\label{intro:ssl}
   &\|\int_s^t \bigl[b(X_r)-b(X_{k_n(r)}^n)\bigr]\,dr\|_{L^p(\Omega)} \nonumber\\&\approx \|\int_s^t \mE^{s-(t-s)} \big(b( \mE^{s-(t-s)} \varphi_r+B_r)-b( \mE^{s-(t-s)} \varphi^n_{k_n(r)}+B_{k_n(r)})\big)dr\|_{L^p(\Omega)} 
\end{align}
where 
\begin{align*}
    \varphi:=X-B,\quad \varphi^n:=X^n-B.
\end{align*}
By the regularizing property of $B$ (e.g. see \cite[Section 3]{BDG}) 
we know
\begin{align*}
    &\int_s^t \mE^{s-(t-s)} \big(b( \mE^{s-(t-s)} \varphi_r+B_r)-b( \mE^{s-(t-s)} \varphi^n_{k_n(r)}+B_{k_n(r)})\big)dr\\&= \int_s^t \Big((P_{c_H^\ast(r-(s-(t-s)))^{2H}}b)\big(\mE^{s-(t-s)}X_r\big)-(P_{c_H^\ast((k_n(r)-(s-(t-s)))\vee0)^{2H}}b)\big(\mE^{s-(t-s)}X^n_{k_n(r)}\big)\Big)dr.
\end{align*}
Here, $(P_t)$ represents the known heat semigroup, whose smoothing compensates the singularity of $b$ under \eqref{ass:main}. In the multiplicative setting, the crucial point is to find the proper germ, as in \cite{DG}, so that we can still smooth out the singularity via the Gaussian density of the multiplicative noise. For Gaussian density estimates, Malliavin calculus is always an option, as in \cite{BH,TCT,INA,CHLT,Got, LPS}, but it requires either high regularity of the coefficients or substantial technical expertise, which we avoid here. 

 In this work, the idea is to use the following approximation for the Euler scheme (the Milstein scheme is in a similar spirit but includes a higher-order term)%
\begin{align*}
      &\|\int_s^t \bigl[b(X_r)-b(X_{k_n(r)}^n)\bigr]\,dr\|_{L^p(\Omega)} \approx \|\int_s^t \mE^{s-(t-s)} \big(b(\cX_{s-(t-s),r})-b(\cU_{s-(t-s),k_n(r)}^n)\big)dr\|_{L^p(\Omega)}, 
\end{align*}
where (see also \eqref{def:cX} and \eqref{def:cU})
\begin{align*}
\cX_{s,r}:&=\mE^sX_r+\sigma(X_s)(B_r-\mE^sB_r);\quad 
\cU^n_{s,r}:=\mE^sX_r^n+\sigma(X_{k_n(s)}^n)(B_r-\mE^sB_r).
\end{align*} %
That is, on a small interval $[s,t]$, we can approximate the solution $X$ by a process with its diffusion coefficient frozen at time $s-(t-s)$ and its driving noise $B$ replaced by its $\cF_{s-(t-s)}$-independent part. This gives the following approximation in $L^p(\Omega)$ (see, e.g.\ \eqref{eq:p-gamma} and \eqref{us:A-gradient})
\begin{align*}
   & \int_s^t b(X_r)dr\approx  \int_s^tP_{\cQ(\sigma(X_{s-(t-s)}),r-(s-(t-s)))}b(\E^{s-(t-s)}X_r)dr,
    \\\text{where }\qquad& \cQ(\sigma(X_{s}),r):=c_H^\ast r^{2H}\sigma(X_{s})\sigma(X_{s})^T.
\end{align*}
Here we abuse the use of the notation of $(P_t)$ in the matrix sense. 
{Heuristically, we have (see \cref{lem:S1}, \cref{lem:S2}) 
\begin{align}\label{est:b-term}
 \|\int_s^t \bigl[b(X_r)-b(X_{k_n(r)}^n)\bigr]\,dr\|_{L^p(\Omega)} \lesssim \|X-X^n\|_{C^{\frac{1}{2}}([s,t],L^p(\Omega))}|t-s|^\frac{1}{2}+n^{-\min(\frac{1}{2}+\alpha H,1)}. 
\end{align}
}
Together with the estimates for the noise term, this yields \eqref{intro:rates}.
\subsection*{Other related works}
 The first analysis of numerical schemes of multiplicative fractional noise driven SDEs is to our best knowledge \cite{N} and \cite{NN} with a quantitative rate. Later \cite{NNRT} develops systematic Taylor expansions for multidimensional fractional SDEs, including drift terms, and its rooted-tree formulation is particularly useful for constructing and analyzing higher-order numerical schemes. \cite{FR} establishes convergence theory for a broad class of Gaussian drivers, not just fractional Brownian motion. It uses Gaussian rough-path estimates and continuity of the It\^o-Lyons solution map to turn quantitative driver approximations into convergence estimates for solutions. 
 Besides, \cite{BFRS} uses rough path estimates, Gaussian concentration and multilevel Monte Carlo to analyze the computational approximation of Gaussian-driven SDEs, including the fractional Brownian setting. \cite{RR} considers the implementable, derivative-free Runge-Kutta schemes. Very recently \cite{LLT} obtains the weak rate of the scheme \eqref{eq:Z} for $\frac{1}{3}<H<\frac{1}{2}$. \cite{AKLP} further studies the pathwise (p-variation norm) convergence of the Euler scheme and its variants scheme for rough SDEs driven by càdlàg paths satisfying so-called Property (RIE) from \cite{PP}.
 Note that all of these works consider only the regular coefficients.  Let us also mention another two important works \cite{PT, MTOU} which are very relevant for the ideas that we have in current paper. They consider  the well-posedness of \eqref{eq:fSDE} as well, however with a slightly different focus compared with \cite{DG, CD}: Lipschitz continuous $b$ but less regular $\sigma$. 
\subsection*{Organization of the paper} We introduce the frequently used notation and main results in \cref{sec:setting}. We state the stochastic sewing lemma and the elementary properties of fractional Brownian motion and its density in \cref{sec:tools}. We collect several fundamental estimates appearing in the proof of the main results in \cref{sec:aprior} and the final proofs are given in \cref{sec:5}. For the proofs that follow the known procedures, we present them in \cref{sec:app}.

\section{Preliminaries and main results}\label{sec:setting}
\subsection{Notation and Preliminaries}
We start by introducing function spaces.

{\it H\"older spaces.}
For a multi-index $k=(k_1,\ldots,k_d)\in\mN_0^d$, set $|k|:=k_1+\cdots+k_d$ and denote by $\partial^k f$ the corresponding weak derivative, with $\partial^0 f=f$.
The supremum norm of a weak derivative is understood as its essential supremum, and weak derivatives in H\"older seminorms are represented by their continuous versions.
We denote the space of bounded measurable functions equipped with the supremum norm $\|\cdot \|_\infty$ by ${C}^0(\mR^d)$.
For $\alpha\in(0,1)$, we set ${C}^\alpha(\mR^d)$ to be the space of continuous functions $f:\mR^d\to\mR$ such that
\begin{align*}
 \Vert f\Vert_{{C}^\alpha} :=&\|f\|_{\infty}+[f]_{C^\alpha}:=\sup_{x\in\mR^d}|f(x)|+\sup_{x,y\in\mR^d,x\neq y}\frac{|f(x)-f(y)|}{|x-y|^\alpha}<\infty.
\end{align*}
We write ${C}^\alpha$ instead of ${C}^\alpha(\mR^d)$ for simplicity.
For $\alpha\in\{1,2,\ldots\}$, we define ${C}^\alpha(\mR^d)$ as the space of continuous functions $f$ defined on $\mR^d$ having bounded derivatives $\partial^k f$ for multi-indices $k\in\mN_0^d$ with $|k|\leq\alpha$ such that
\begin{align*}
 \Vert f\Vert_{{C}^\alpha} :=&\sum_{|k|\leq\alpha}\sup_{x\in\mR^d}|\partial^k f(x)|<\infty.
\end{align*}
For $\alpha\in(0,\infty)\setminus\{1,2,\ldots\}$, we define ${C}^\alpha(\mR^d)$ as the space of continuous functions $f$ defined on $\mR^d$ having bounded derivatives $\partial^k f$ for multi-indices $k\in\mN_0^d$ with $|k|\leq\alpha$ such that
\begin{align*}
 \Vert f\Vert_{{C}^\alpha} :=&\sum_{|k|\leq\lfloor\alpha\rfloor}\sup_{x\in\mR^d}|\partial^k f(x)|+\sum_{|k|=\lfloor\alpha\rfloor}[\partial^k f]_{C^{\{\alpha\}}}<\infty,
\end{align*}
where $\{\alpha\}:=\alpha-\lfloor\alpha\rfloor$.
For $m\in\{1,2,\ldots\}$, we denote by $C_b^m(\mR^d)$ the space of functions with bounded continuous classical derivatives up to order $m$.
Note that the ${C}^\alpha$-norm always includes the supremum norm of the function.

 Let $m\ge2$, $0<\eta<1$, $0\le S<T\le1$ and $f_i\in C^\eta([S,T])$ with $f_i(S)=0$ for $i=1,\ldots,m$. By definition it is easy to see
\begin{align}\label{eq:holder-product-zero}
 \big[\prod_{i=1}^{m}f_i\big]_{C^\eta([S,T])}
 \le m(T-S)^{(m-1)\eta}
       \prod_{i=1}^{m}[f_i]_{C^\eta([S,T])}.
\end{align}
Indeed,
\begin{align*}
 \big[\prod_{i=1}^{m}f_i\big]_{C^\eta([S,T])}
 =&\sup_{S\le u<v\le T}
       \frac{\big|\sum_{j=1}^{m}
       \big(\prod_{i=1}^{j-1}f_i(v)\big)
       (f_j(v)-f_j(u))
       \big(\prod_{i=j+1}^{m}f_i(u)\big)\big|}{(v-u)^\eta}\\
 \le&\sum_{j=1}^{m}[f_j]_{C^\eta([S,T])}
       \prod_{\substack{1\le i\le m\\i\ne j}}\|f_i\|_{C^0([S,T])}
 \le m(T-S)^{(m-1)\eta}
       \prod_{i=1}^{m}[f_i]_{C^\eta([S,T])}.
\end{align*}

Moreover, we have the following estimate concerning the composition: 
    For $0<\eta<1$, $f,g\in C^\eta([s,t];\mR^d)$ with $0\le s<t\le1$ and  $\varphi\in C_b^2(\mR^d;\mR^{d\times d_0})$,
\begin{align}\label{eq:diffusion-holder-path}
 [\varphi(f)-\varphi(g)]_{C^\eta([s,t])}
 \le&\|\nabla\varphi\|_\infty[f-g]_{C^\eta([s,t])}+\|\nabla^2\varphi\|_\infty[f]_{C^\eta([s,t])}\|f-g\|_{C^0([s,t])}.
\end{align}


%




{\it  Young integral.} Let $\alpha,\beta\in(0,1)$ such that $\alpha+\beta>1$. Then for $f\in C^\alpha([0,1],\R)$, $g\in C^\beta([0,1],\R)$, the Young integral
\begin{align*}
 h_t =&\int_{0}^{t}f_r\,dg_r,\qquad 0\le t\le1,
\end{align*}
is well-defined as the limit as $m\rightarrow\infty$ of the Riemann sums
\begin{align*}
 &\sum_{i=0}^{m-1}f_{t_i^m}(g_{t_{i+1}^m\wedge t}-g_{t_i^m\wedge t})
\end{align*}
where for each integer $m\ge1$, $0=t_0^m<\cdots<t_m^m=1$ and $\max_{0\le i<m}(t_{i+1}^m-t_i^m)\to0$ as $m\to\infty$. The Young integral satisfies the following estimates: for $0\le s\le t\le1$, we have
\begin{align}
 |h_t-h_s-f_s(g_t-g_s)| \leq& \frac{2}{\alpha+\beta-1}|t-s|^{\alpha+\beta}[f]_{C^\alpha([s,t])}[g]_{C^\beta([s,t])},\label{young-le}
\end{align}
which also yields the following
\begin{align*}
 [h]_{C^\beta([s,t])} \leq& \frac{2}{\alpha+\beta-1}\Vert f\Vert_{C^\alpha([s,t])}[g]_{C^\beta([s,t])}.
\end{align*}
If $f_s=0$, then, by \eqref{young-le}, we have
\begin{align}\label{eq:young-zero-start}
 [h]_{C^\beta([s,t])}
 \le&(\|f\|_{C^0([s,t])}+\frac{2}{\alpha+\beta-1}(t-s)^\alpha[f]_{C^\alpha([s,t])})[g]_{C^\beta([s,t])}\nonumber\\
 \le&(1+\frac{2}{\alpha+\beta-1})(t-s)^\alpha[f]_{C^\alpha([s,t])}[g]_{C^\beta([s,t])}.
\end{align}


{\it Integrable function spaces.} Let $ L^p(\R^d; \R^m)$ with $p \in [1, \infty] $ denote the standard Lebesgue space.  For convenience we write simply $L^p$ when it does not cause any confusion.

For a Banach space $E$, $L^q([0, 1]; E)$ denotes the space of Bochner measurable functions with finite norm $\Vert f\Vert_{L^q([0, 1]; E)}= (\int_0^1 \Vert f(t)\Vert_{ E}^q
 d t)^{\frac 1q}$
for any $q \in [1, \infty]$ (up to the standard essential supremum convention for $q=\infty$).


{\it Probabilistic notation.} For a random variable $Z$, for $1\le q<\infty$, we write $Z\in L^q(\Omega)$ if $\|Z\|_{L^q(\Omega)}:=(\mE|Z|^q)^{1/q}$ is finite. We write $\mE^s[\cdot]:=\mE[\cdot|\cF_s]$ for
 $0\le s\le1$, and for $Z\in L^q(\Omega)$, set
\begin{equation*}
 \|Z\|_{L^q\mid\cF_s}:=\bigl(\E^s|Z|^q\bigr)^{\frac{1}{q}}.
\end{equation*}
For $m\in\mathbb N$, $q\ge2$, $0\le s\le1$ and $Z\in L^q(\Omega;\mR^m)$, we have
\begin{equation}\label{eq:conditional-contraction}
 \|\E^s Z\|_{L^q(\Omega)}\le\|Z\|_{L^q(\Omega)}.
\end{equation}
If $Y\in L^q(\Omega;\mR^m)$ is $\cF_s$-measurable, then by \eqref{eq:conditional-contraction}, we have
\begin{equation}\label{eq:conditional-centering}
 \|Z-\E^sZ\|_{L^q(\Omega)}
 =\|(Z-Y)-\E^s(Z-Y)\|_{L^q(\Omega)}
 \le2\|Z-Y\|_{L^q(\Omega)}.
\end{equation}

{\it Mixed norm spaces.}

Let $f:[0,1]\times\Omega\rightarrow \mathbb R^d$ be a measurable function adapted to the filtration $(\mathcal F_t)_{t\in[0,1]}$ and $p\ge2$. 
For $0\leq s\leq t\leq 1$, set
\begin{equation*}
 \|f\|_{C^0([s,t],L^p(\Omega))}:=\sup_{r\in[s,t]}\|f(r)\|_{L^p(\Omega)}.
\end{equation*}
For $\alpha\in(0,1]$, denote 
        \begin{align*}
[f]_{C^\alpha([s,t],L^p(\Omega))}:&=\sup_{s\leq u<v\leq t}\frac{\|f(v)-f(u)\|_{L^p(\Omega)}}{|v-u|^\alpha},\\
\|f\|_{C^\alpha([s,t],L^p(\Omega))}:&=\sup_{r\in[s,t]}\|f(r)\|_{L^p(\Omega)}+[f]_{C^\alpha([s,t],L^p(\Omega))}.
        \end{align*}
Let $2\le q<\infty$, $0<\gamma\le1$, $0<\beta<\gamma-\frac{1}{q}$ and $0\le S<T\le1$. Let $Z$ be a continuous process with values in $\mR^d$ or $\mR^{d\times d_0}$ and $[Z]_{C^\gamma([S,T];L^q)}<\infty$. By Kolmogorov's continuity theorem, for $S\le s<t\le T$, we have
\begin{equation}\label{eq:kolmogorov-holder}
 \bigl\|[Z]_{C^\beta([s,t])}\bigr\|_{L^q(\Omega)}
 \le C(t-s)^{\gamma-\beta}[Z]_{C^\gamma([s,t];L^q(\Omega))}
\end{equation}
where $C=C(q,\beta,\gamma)$.

Let $2\le q,q_1,q_2<\infty$ with $\frac{1}{q}=\frac{1}{q_1}+\frac{1}{q_2}$, $0<\theta,\eta,\gamma\le1$ with $\gamma<\theta+\eta$, $f\in C^\theta([0,1];L^{q_1})$ and $g\in C^\eta([0,1];L^{q_2})$. Then for  $0\le s<t\le1$, the following holds
\begin{align}\label{eq:discrete-young-lp}
 \Bigl\|\int_s^t f_{k_n(r)}\,dg_r\Bigr\|_{L^q}
 \le&C[g]_{C^\eta([s,t];L^{q_2})}\Bigl(
       \|f\|_{C^0([k_n(s),t];L^{q_1})}(t-s)^\eta+[f]_{C^\theta([s,t];L^{q_1})}
       (t-s)^{\theta+\eta}n^{1-\gamma}\Bigr)
\end{align}
for some $C=C(\theta,\eta,\gamma)$.  We show its detailed proof in \cref{sec:app}.

{\it Abbreviation for matrix calculus.} 
We denote
the Euclidean norm on $\mR^d$ by $|\cdot|$ and the induced norm on $\cL(\mR^d)$ by $\|\cdot\|$. Further, $\langle,\rangle$ denotes the standard inner product on $\mR^d$. 
For $x\in\mR^d$, we view $\nabla\sigma(x)$ as a linear map in
$\mathcal L(\mR^d,\mR^{d\times d_0})$ and $\nabla^2\sigma(x)$ as a bilinear map
from $\mR^d\times\mR^d$ to $\mR^{d\times d_0}$.
For $u,v\in\mR^d$, $1\le k\le d$ and $1\le j\le d_0$, we set $\big(\nabla\sigma(x)[v]\big)_{kj}=\sum_{\ell=1}^d\partial_\ell\sigma_{kj}(x)v_\ell$ and  $\big(\nabla^2\sigma(x)[u,v]\big)_{kj}:=\sum_{\ell,m=1}^d\partial_\ell\partial_m\sigma_{kj}(x)u_\ell v_m.$
 The trace of
$a := (a_{ij})_{1\leq i,j\leq d} :=\sigma\sigma^T$ satisfies $ Tr(a) = \sum_{i=1}^d\sum_{j=1}^{d_0} \sigma_{ij}^2,$ where $\sigma^T$ denotes the transpose of $\sigma$.

\subsection{Main results}
The following is our main result.
\begin{theorem}\label{thm:main}
Suppose \eqref{ass:main} holds. Let $X$, $X^n$ and $Y^n$ satisfy \eqref{eq:fSDE}, \eqref{eq:EM-fSDE} and \eqref{eq:Mil-fSDE-1} respectively. 
For every $p\ge 2$, we have
\begin{align}
 \|X-X^n\|_{C^{\frac{1}{2}}([0,1];L^p(\Omega))}
 \le& C(|x_0-x_0^n|+n^{-\big((2H-1)\wedge1\big)}),\label{main:Euler}\\
 \|X-Y^n\|_{C^{\frac{1}{2}}([0,1];L^p(\Omega))}
 \le& C(|x_0-x_0^n|+n^{-\big((\frac{1}{2}+\alpha H)\wedge1\big)}),\label{main:full}
\end{align}
where $C=C(\alpha,\allowbreak H,\allowbreak d,\allowbreak d_0,\allowbreak \lambda,\allowbreak p,\allowbreak \allowbreak \|b\|_{C^\alpha(\mR^d)},\allowbreak \|\sigma\|_{C_b^3(\mR^d)})$.
\end{theorem}
\noindent{\bf Convention:} In the whole paper   
$$\text{we fix   }  H\in(\frac{1}{2},+\infty)\backslash\mN  \text{ and assume  Assumption \eqref{ass:main} holds.  }$$
 We fix $p$, $\rho$ and $c_0$ and define $c_H^\ast$ by
\begin{equation}\label{eq:c0}
\begin{gathered}
 p\geq 2, \quad \frac{1}{2}<\rho<H\wedge1,\quad
 (\frac{1}{2}+\alpha H)\wedge1<(1+\alpha)\rho,\\
 c_0=\Big(\frac{2\rho-1}{100(1+\|b\|_\infty+\|\sigma\|_{C_b^2})}\Big)^8,
 \qquad
 c_H^\ast=\frac{1}{2H}\prod_{j=1}^{\lfloor H\rfloor}
        \bigl(H-j+\tfrac12\bigr)^{-2},
\end{gathered}
\end{equation}
unless otherwise stated.
\section{Tools and Auxiliary Estimates}\label{sec:tools}

\subsection{Stochastic sewing}

Define
\begin{equation}\label{def:simplex}
 \begin{gathered}
 [S,T]^2_0=\{(s,t):S\le s<t\le T\},\qquad
 [S,T]^2_1=\{(s,t)\in[S,T]^2_0:s-(t-s)\ge S\},\\
 \overline{[S,T]}^3_1=\{(s,u,t):(s,t)\in[S,T]^2_1,\quad
       \frac{t-s}{3}\le u-s\le\frac{2(t-s)}{3}\}.
 \end{gathered}
\end{equation}
For $(s,u,t)\in\overline{[0,1]}^3_1$, set
\begin{equation}\label{eq:points}
 s_1\coloneqq s-(t-s),\quad s_2\coloneqq u-(t-u),\quad s_3\coloneqq s-(u-s),\quad
 s_4\coloneqq s,\quad s_5\coloneqq u,\quad s_6\coloneqq t.
\end{equation}
We see that $s_3\le s_4$ and $s_2\le s_5$.
For $(s,t)\in[0,1]^2_1$, use the same definitions of $s_1,s_4,s_6$.

For a two-parameter process $A$, define $\delta A_{s,u,t}:=A_{s,t}-A_{s,u}-A_{u,t}$.

In the following we state the known shifted SSL \cite{GG} and also introduce a version of its modification. Its proof still follows the way of showing the standard SSL \cite{Le}. Hence we provide the detailed proof in \cref{sec:app}.

\begin{lemma}\label{lem:sewing-2}
Let $0\le S<T\le 1$ and $q\in[2,\infty)$. Let $(A_{s,t})_{(s,t)\in[S,T]_1^2}$ be a family of random variables in $L^q(\Omega,\mathbb R^d)$ such that $A_{s,t}$ is $\mathcal F_t$-measurable. Let $\mathcal A:[S,T]\to L^q(\Omega,\mathbb R^d)$ be an adapted $L^q$-continuous process with $\mathcal A_S=0$.
\begin{enumerate}[(i)]
\item Suppose that there exist $\varepsilon_1,\varepsilon_2,\varepsilon_3>0$, $C_1>0$ and $C_2,C_3\ge0$ such that
\begin{align}\label{sew:A}
 &   \|A_{s,t}\|_{L^q(\Omega)}\le C_1|t-s|^{1/2+\varepsilon_1},\quad \forall (s,t)\in[S,T]_1^2,\\
\label{sew:deltaA}
&    \big\|\E^{s-(t-s)}\delta A_{s,u,t}\big\|_{L^q(\Omega)}\le C_2|t-s|^{1+\varepsilon_2},  \quad \forall (s,u,t)\in\overline{[S,T]}_1^3, \\\text{and}\qquad\qquad&
\label{sew:A-A}
    \|\mathcal A_t-\mathcal A_s-A_{s,t}\|_{L^q(\Omega)}\le C_3|t-s|^{1+\varepsilon_3},\quad  \forall (s,t)\in[S,T]_1^2
\end{align}
hold. Then there exist constants $K_1,K_2<\infty$, depending only on $\varepsilon_1,\varepsilon_2,q,d$, such that
\begin{equation}\label{eq:sew:A_bound}
    \|\mathcal A_t-\mathcal A_s\|_{L^q(\Omega)}\le K_1C_1|t-s|^{1/2+\varepsilon_1}+K_2C_2|t-s|^{1+\varepsilon_2}
\end{equation}
holds for all $(s,t)\in[S,T]_0^2$.
\item Suppose that the hypotheses of \textup{(i)} hold. Let $f:[S,T]\to L^q(\Omega;\mR^d)$ be $(\mathcal F_t)$-adapted. In addition, we assume that there exist $0\le\eta<\frac{1}{2}$, $\varepsilon_4,\varepsilon_5>0$, $C_5>0$ and $C_4,C_f\ge0$ such that for $(s,t)\in[S,T]^2_0$,
\begin{equation}\label{sew:f}
 \|f_t-f_s\|_{L^q(\Omega)}\le C_f(t-s)^{\frac{1}{2}-\eta}
\end{equation}
and for $(s,t)\in[S,T]^2_1$,
\begin{equation}\label{sew:A-two-powers}
\begin{aligned}
 \|A_{s,t}-\E^{s-(t-s)}(f_t-f_s)\|_{L^q(\Omega)}
 \le&C_4(t-s)^{\frac{1}{2}+\varepsilon_4}
       +C_5(t-s)^{\frac{1}{2}-\varepsilon_5}.
\end{aligned}
\end{equation}
Then for $(s,t)\in[S,T]^2_0$, we have
\begin{align}\label{eq:sew:two-power-bound}
 \|\mathcal A_t-\mathcal A_s\|_{L^q(\Omega)}
 \le&K_1'\Bigl[
       C_1^{\frac{\varepsilon_5}{\varepsilon_1+\varepsilon_5}}
       (C_5)^{\frac{\varepsilon_1}{\varepsilon_1+\varepsilon_5}}
       +C_1^{\frac{\eta}{\varepsilon_1+\eta}}
       C_f^{\frac{\varepsilon_1}{\varepsilon_1+\eta}}\Bigr](t-s)^{\frac{1}{2}} +K_2'C_4(t-s)^{\frac{1}{2}+\varepsilon_4}
       +K_2'C_2(t-s)^{1+\varepsilon_2}
\end{align}
with $K_1'=K_1'(\varepsilon_1,\allowbreak\varepsilon_2,\allowbreak\varepsilon_4,\allowbreak\varepsilon_5,\allowbreak\eta,\allowbreak q,\allowbreak d)$ and $K_2'=K_2'(\varepsilon_1,\allowbreak\varepsilon_2,\allowbreak\varepsilon_4,\allowbreak\varepsilon_5,\allowbreak\eta,\allowbreak q,\allowbreak d)$.
\end{enumerate}
\end{lemma}

\begin{remark}
Observe that the first part of \cref{lem:sewing-2} is simply the known (shifted) SSL. It has been heavily used in the work of numerical analysis \cite{BDG, BDG-L, LL, SLW}. As a compensation of implicit $\eps$ from conditions \eqref{sew:A} and \eqref{sew:deltaA}, the obtained convergence rates usually contain an $n^\eps$ loss. Meanwhile, there is additional $\epsilon$-H\"older regularity in time that appears in the final topology of $X-X^n$, i.e. $\|X-X^n\|_{C^{\frac{1}{2}+\epsilon}([0,1],L^p(\Omega))}$. Based on this observation,  the second part modifies the first one  via interpolation so that in the end the convergence rates contain no $n^\eps$ loss, naturally also no additional $|t-s|^\eps$ regularity, that is, $\|X-X^n\|_{C^{\frac{1}{2}}([0,1],L^p(\Omega))}$. This is why we get the final convergence rates \eqref{main:Euler} and \eqref{main:full} without $\eps$ appearance.
\end{remark}

\subsection{Fractional Brownian motion}

In the following we collect all of the estimates on fBM that we use later. Recall  $c_H^\ast$  defined in \eqref{eq:c0}.
\begin{lemma}\label{lem:fBM}
Let 
$m\ge2$. The following hold:
\begin{enumerate}[(i)]
    \item For $0\le s<u\le t\le1$, there exists $C=C(H,\allowbreak m,\allowbreak d_0)$ so that 
    \begin{align}
 \|B_t-B_s\|_{L^m(\Omega)} \le& C(t-s)^{H\wedge1},\label{eq:B-increment}\\
 \|\E^{s}(B_t-B_u)\|_{L^m(\Omega)} \le& C(t-u)(u-s)^{(H\wedge1)-1}.\label{eq:A1-prediction}
\end{align}
\item  
For $0\le s<r\le1$, one has 
\begin{align}\label{eq:prediction-derivatives}
 \|\partial_r\E^sB_r\|_{L^m(\Omega)}
 \le &C\,(r-s)^{(H\wedge1)-1},
\\\label{eq:prediction-second-derivative}
 \|\partial_r^2\E^sB_r\|_{L^m(\Omega)}
 \le &C(r-s)^{(H-2)\wedge0}
\end{align}
with $C=C(H,\allowbreak m, \allowbreak d_0)$. 
\item For $0\le s<t\le1$, one has
\begin{align}\label{eq:innovation-moment}
 \|B_t-\E^sB_t\|_{L^m(\Omega)}\le& C\,(t-s)^H,
 \\\label{eq:innovation-holder-lp}[B-\E^sB]_{C^{H\wedge1}([s,t];L^m(\Omega))}
 \le &C\,(t-s)^{H-(H\wedge1)}, 
\end{align}
with $C=C(H,m,d_0)$. Moreover, there exists  $C=C(H,m,d_0, \rho)$ so that  
\begin{align}\label{eq:B-local-holder}
 \bigl\|[B]_{C^\rho([s,t])}\bigr\|_{L^m(\Omega)}
 \le& C\,(t-s)^{(H\wedge1)-\rho},
\\\label{eq:innovation-holder}
 \bigl\|[B-\E^sB]_{C^\rho([s,t])}\bigr\|_{L^m(\Omega)}
 \le& C\,(t-s)^{H-\rho}.
\end{align}

\item For $0\le s<t\le1$, we have
\begin{equation}\label{est:con}
 \sigma(B_r-\E^sB_r:s\le r\le t)\indep\cF_s,\qquad
 B_t-\E^sB_t\sim\cN\bigl(0,c_H^\ast(t-s)^{2H}I_{d_0}\bigr),
\end{equation}
and for $R\ge1$, one has
\begin{align}\label{eq:gaussian-tail}
 \mP\bigl([B]_{C^\rho([0,1])}>R\bigr)\le &C\exp(-\tilde C R^2), \\
\label{eq:prediction-local-tail}
 \mP\bigl([\E^sB]_{C^\rho([s,t])}>R\bigr)
 \le& C\exp\Bigl(-\frac{\tilde C R^2}{(t-s)^{2((H\wedge1)-\rho)}}\Bigr)
\end{align}
where $C=C(H,\allowbreak\rho,\allowbreak d_0)$ and $\tilde C=\tilde C(H,\allowbreak\rho,\allowbreak d_0)>0$.

\end{enumerate}

\end{lemma}

\begin{proof}
\textup{(i)} \cref{eq:B-increment} follows from \cite[(3.6)]{SLW}. For \cref{eq:A1-prediction}, when $\frac{1}{2}<H<1$, we have
\begin{equation}\label{eq:prediction-increment-input}
\begin{aligned}
 \|\E^s(B_t-B_u)\|_{L^m(\Omega)}
 =&\|\int_u^t\partial_r\E^sB_r\,dr\|_{L^m(\Omega)}
 \le\int_u^t\|\partial_r\E^sB_r\|_{L^m(\Omega)}\,dr.
\end{aligned}
\end{equation}
By \cref{eq:fbm<1}, for $s<r\le1$, we have
\begin{equation*}
\begin{aligned}
 \partial_r\E^sB_r
 =&\partial_r\Big(\int_{-\infty}^0\bigl((r-v)^{H-\frac{1}{2}}-(-v)^{H-\frac{1}{2}}\bigr)\,dW_v
       +\int_0^s(r-v)^{H-\frac{1}{2}}\,dW_v\Big)\\
 =&(H-\frac{1}{2})\int_{-\infty}^s(r-v)^{H-\frac{3}{2}}\,dW_v.
\end{aligned}
\end{equation*}
Then we have
\begin{equation}\label{eq:prediction-derivative-calculation}
\begin{aligned}
 \|\partial_r\E^sB_r\|_{L^m(\Omega)}
 \le& C\,\Bigl(\int_{-\infty}^s(r-v)^{2H-3}\,dv\Bigr)^{\frac{1}{2}}
 \le C\,(r-s)^{H-1}.
\end{aligned}
\end{equation}
Substituting \cref{eq:prediction-derivative-calculation} into \cref{eq:prediction-increment-input}, we obtain
\begin{equation*}
\begin{aligned}
 \|\E^s(B_t-B_u)\|_{L^m(\Omega)}
 \le& C\int_u^t(r-s)^{H-1}\,dr
 \le C\,(t-u)(u-s)^{H-1},
\end{aligned}
\end{equation*}
which proves \cref{eq:A1-prediction} when $\frac{1}{2}<H<1$. For $H>1$, \cref{eq:A1-prediction} follows from \cref{eq:conditional-contraction} and \cref{eq:B-increment}.

\textup{(ii)} 
\cref{eq:prediction-derivatives} follows from \cref{eq:prediction-derivative-calculation} when $\frac{1}{2}<H<1$. When $H>1$,   by \cref{eq:fbm>1} and \cite[Corollary 2.2.8]{GN16}, we have
\begin{equation}\label{eq:B-unconditional-derivative-moment}
\begin{aligned}
\|\partial_rB_r\|_{L^m(\Omega,C^0([0,1]))}
 =&\|B^{H-1}\|_{L^m(\Omega,C^0([0,1]))}
 \le C\,\|B^{H-1}\|_{L^m(\Omega,C^0([0,1]))}
 \le C.
\end{aligned}
\end{equation}
Together with \cref{eq:conditional-contraction}  we get \begin{align}\label{eq:B-derivative-moment}
\|\partial_r \E^s B_r\|_{L^m(\Omega,C^0([0,1]))}
 \le C
\end{align}
for some finite $C=C(H,d_0,m)$.


For \cref{eq:prediction-second-derivative}, when $\frac{1}{2}<H<2$ and $0\le s<r\le1$, by \cref{eq:fbm<1} and \cref{eq:fbm>1}, we have
\begin{align*}
 \|\partial_r^2\E^sB_r\|_{L^m(\Omega)}
 \le&C\|\int_{-\infty}^s(r-v)^{H-\frac{5}{2}}\,dW_v\|_{L^m(\Omega)}
 \le C(\int_{-\infty}^s(r-v)^{2H-5}\,dv)^{\frac{1}{2}}
 \le C(r-s)^{H-2}.
\end{align*}
When $H>2$ and $0\le s<r\le1$, by \cref{eq:fbm>1} and \cref{eq:conditional-contraction}, we have
\begin{equation*}
\begin{aligned}
 \|\partial_r^2\E^sB_r\|_{L^m(\Omega)}
 =\|\E^sB_r^{H-2}\|_{L^m(\Omega)}
 \le \|B_r^{H-2}\|_{L^m(\Omega)}
       \le Cr^{H-2}\le C.
\end{aligned}
\end{equation*}
Thus \cref{eq:prediction-second-derivative} holds.

\textup{(iii)}
\cref{eq:innovation-moment} simply follows  from \cite[Lemma 3.2]{SLW}.  For \cref{eq:innovation-holder-lp}, when $\frac{1}{2}<H<1$, by \cref{eq:conditional-contraction} and \cref{eq:B-increment}, for $s\le u<v\le t$, we have
\begin{equation*}
 \|B_v-B_u-\E^s(B_v-B_u)\|_{L^m(\Omega)}
 \le2\|B_v-B_u\|_{L^m(\Omega)}
 \le C\,(v-u)^H.
\end{equation*}
For $H>1$, by \cref{eq:fbm>1}, \cite[Lemma 3.2]{SLW} with Hurst parameter $H-1$, we have
\begin{align*}
 \|B_v-B_u-\E^s(B_v-B_u)\|_{L^m(\Omega)}
 \le&\int_u^v\|B_r^{H-1}-\E^sB_r^{H-1}\|_{L^m(\Omega)}\,dr\\
 \le &C\int_u^v(r-s)^{H-1}\,dr 
 \le C(t-s)^{H-1}(v-u).
\end{align*}
Thus \cref{eq:innovation-holder-lp} holds.
For \cref{eq:B-local-holder} and \cref{eq:innovation-holder}, choose $q\ge m\vee2$ with $\frac{1}{q}<(H\wedge1)-\rho$. By \cref{eq:kolmogorov-holder} and \cref{eq:B-increment}, we have
\begin{align*}
 \bigl\|[B]_{C^\rho([s,t])}\bigr\|_{L^m(\Omega)}
 \le \bigl\|[B]_{C^\rho([s,t])}\bigr\|_{L^q(\Omega)}
 \le C(t-s)^{(H\wedge1)-\rho}[B]_{C^{H\wedge1}([s,t];L^q(\Omega))}
 \le C(t-s)^{(H\wedge1)-\rho}.
\end{align*}
By \cref{eq:kolmogorov-holder} and \cref{eq:innovation-holder-lp}, we have
\begin{align*}
 \bigl\|[B-\E^sB]_{C^\rho([s,t])}\bigr\|_{L^m(\Omega)}
 \le&\bigl\|[B-\E^sB]_{C^\rho([s,t])}\bigr\|_{L^q(\Omega)}\\
 \le &C(t-s)^{(H\wedge1)-\rho}[B-\E^sB]_{C^{H\wedge1}([s,t];L^q(\Omega))}
 \le C(t-s)^{H-\rho}.
\end{align*}

\textup{(iv)} \cref{est:con} is known, as we can see for instance from  \cite{DG}.

For \cref{eq:gaussian-tail}, by Markov's inequality, for any $\tilde C>0$ and $R\ge1$, we have
\begin{equation}\label{eq:gaussian-tail-input}
\begin{aligned}
 \mP\bigl([B]_{C^\rho([0,1])}>R\bigr)
 \le&\exp(-\tilde C R^2)\E\exp\bigl(\tilde C [B]_{C^\rho([0,1])}^2\bigr).
\end{aligned}
\end{equation}
For $\frac{1}{2}<H<1$, by \cite[Corollary 2.2.9]{GN16} applied to the Gaussian process $\bigl(\frac{\langle B_v-B_u,e\rangle}{(v-u)^\rho}\bigr)_{0\le u<v\le1,\ e\in\mR^{d_0},\ |e|=1}$, for sufficiently small $\tilde C>0$, we have
\begin{equation}\label{eq:gaussian-tail-calculation}
 \E\exp\bigl(\tilde C [B]_{C^\rho([0,1])}^2\bigr)\le C.
\end{equation}
For $H>1$, by applying  \cite[Corollary 2.2.9]{GN16}  to $B^{H-1}$,  we get for sufficiently small $\tilde C>0$
\begin{align}\label{eq:B-derivative-exponential}
 \E\exp\bigl(\tilde C[B]_{C^\rho([0,1])}^2\bigr)
 \le&\E\exp\bigl(\tilde C\|B^{H-1}\|_{C^0([0,1])}^2\bigr)
 \le C.
\end{align}
Putting \eqref{eq:gaussian-tail-calculation} and \eqref{eq:B-derivative-exponential} together with \eqref{eq:gaussian-tail-input} 
yields \cref{eq:gaussian-tail}.
Now we prove \cref{eq:prediction-local-tail}. For $\tilde C>0$ and $R\ge1$, we have
\begin{align}\label{eq:prediction-tail-input}
 \mP\bigl([\E^sB]_{C^\rho([s,t])}>R\bigr)
 \le&\exp\Bigl(-\frac{\tilde C R^2}{(t-s)^{2((H\wedge1)-\rho)}}\Bigr)
       \E\exp\Bigl(\frac{\tilde C[\E^sB]_{C^\rho([s,t])}^2}{(t-s)^{2((H\wedge1)-\rho)}}\Bigr).
\end{align}
Since
\begin{align*}
 [\E^sB]_{C^\rho([s,t])}
 =&\sup_{s\le u<v\le t}\frac{|\E^s(B_v-B_u)|}{(v-u)^\rho}
 \le\E^s\sup_{s\le u<v\le t}\frac{|B_v-B_u|}{(v-u)^\rho}
 =\bigl\|[B]_{C^\rho([s,t])}\bigr\|_{L^1\mid\cF_s}\quad\text{a.s.},
\end{align*}
it together with the conditional Jensen inequality implies
\begin{align}
 \E\exp\big(\frac{\tilde C[\E^sB]_{C^\rho([s,t])}^2}{(t-s)^{2((H\wedge1)-\rho)}}\big)
 \le&\E\exp\big(\frac{\tilde C\big\|[B]_{C^\rho([s,t])}\bigr\|_{L^1\mid\cF_s}^2}{(t-s)^{2((H\wedge1)-\rho)}}\Big)\nonumber
 \\
\le&\E\E^s\exp\big(\frac{\tilde C[B]_{C^\rho([s,t])}^2}{(t-s)^{2((H\wedge1)-\rho)}}\big)
 =\E\exp\big(\frac{\tilde C[B]_{C^\rho([s,t])}^2}{(t-s)^{2((H\wedge1)-\rho)}}\big).\label{eq:prediction-tail-jensen}
\end{align}
For $\frac{1}{2}<H<1$, using $\bigl(B_{s+(t-s)r}-B_s\bigr)_{0\le r\le1}\stackrel{\mathrm{law}}{=}(t-s)^H(B_r)_{0\le r\le1}$ and \cref{eq:gaussian-tail-calculation}, for sufficiently small $\tilde C>0$, we have
\begin{align}\label{eq:B-fractional-local-exponential}
 \E\exp\big(\frac{\tilde C[B]_{C^\rho([s,t])}^2}{(t-s)^{2(H-\rho)}}\big)
 =\E\exp\big(\tilde C[B]_{C^\rho([0,1])}^2\big)
 \le C.
\end{align}
For $H>1$, by \cref{eq:B-derivative-exponential}, for sufficiently small $\tilde C>0$, we have
\begin{align}\label{eq:B-smooth-local-exponential}
 \E\exp\big(\frac{\tilde C[B]_{C^\rho([s,t])}^2}{(t-s)^{2(1-\rho)}}\big)
 \le&\E\exp\big(\tilde C\|\partial_rB_r\|_{C^0([s,t])}^2\big)
 \le\E\exp\big(\tilde C\|B^{H-1}\|_{C^0([0,1])}^2\big)
 \le C.
\end{align}
In the end we combine \eqref{eq:B-fractional-local-exponential}, \eqref{eq:B-smooth-local-exponential} and \eqref{eq:prediction-tail-jensen}, \eqref{eq:prediction-tail-input} then get \eqref{eq:prediction-local-tail}.

\end{proof}

\subsection{Gaussian smoothing}
For a positive definite matrix $Q\in\mR^{d\times d}$ and measurable $f$ of at most polynomial growth, define
\begin{align}
 P_Q f :=&p_Q*f\qquad \text{ where }  p_Q(x):=\frac{\exp(-\frac{x^TQ^{-1}x}{2})} {(2\pi)^{d/2}(\det Q)^{1/2}}.\label{eq:p-gamma}
\end{align}
For $\Gamma\in\mR^{d\times d_0}$ and $\theta\ge0$, define %
\begin{align}
 \cQ(\Gamma,\theta) :=&c_H^\ast\theta^{2H}\Gamma\Gamma^T.\label{def:cov}
\end{align}
For $0\le s<t\le1$, $\cF_s$-measurable random variables $\xi\in\mR^d$ and $Z\in\mR^{d\times d_0}$ with $ZZ^T>0\,\text{a.s.}$ and bounded measurable $f$, by \cref{est:con}, we have
\begin{equation}\label{eq:EYBt}
 \E^{s} f\bigl(\xi+Z(B_t-\E^{s}B_t)\bigr)
 =
 P_{\cQ(Z,t-s)}f(\xi)\quad\text{a.s.}
\end{equation}

Set $P_0f=f$. 
For $g\in C_b^2(\mR^d)$, 
we have for any $x_i\in\mR^d,i=1,\ldots,4,$ (see \cite{DG})
\begin{align}\label{eq:fourpoint-smooth}
 &|g(x_1)-g(x_2)-g(x_3)+g(x_4)|
 \le\|\nabla^2g\|_\infty|x_1-x_2|\,|x_1-x_3| +\|\nabla g\|_\infty|x_1-x_2-x_3+x_4|.
\end{align}
In the following we state  the result which combines \eqref{eq:fourpoint-smooth} and the Gaussian smoothing property from \eqref{eq:p-gamma}. We heavily use it in  \cref{sec:5.1} and \cref{sec:drift}.     It extends the known smoothing property of the heat kernel from \cite{BDG} to Gaussian kernels with matrix covariance.  To be more precise, (i) of \cref{lem:heat-comparison} extends \cite{BDG} to matrix-valued covariance setting, while the idea (ii) of \cref{lem:heat-comparison} is similar but the format  is new for verifying (ii) of \cref{lem:sewing-2}.   Its proof still follows from standard heat kernel estimates but with more algebraic matrix calculus involved. Hence we give its detailed proof  in \cref{sec:app}.

\begin{lemma}\label{lem:heat-comparison}
Let 
$0<\alpha<1$, $\ell>0$, $0<\lambda\le\Lambda$, $\Gamma_1,\Gamma_2\in\mR^{d\times d_0}$ and $\theta_1,\theta_2>0$ satisfy
\begin{align*}
 \lambda I_d\le\Gamma_i\Gamma_i^T\le\Lambda I_d,\qquad
 \frac{\ell}{6}\le\theta_i\le2\ell,\qquad i\in\{1,2\}.
\end{align*}
Then for $f\in C^\alpha(\mR^d;\mR^d)$  the following hold.
\begin{enumerate}[(i)]
    \item For $x_1,x_2,x_3,x_4\in\mR^d$, there exists $C=C(\alpha,\allowbreak H,\allowbreak d,\allowbreak d_0,\allowbreak\lambda,\allowbreak\Lambda)$ so that
\begin{align}\label{eq:2-point}
 &\big|P_{\cQ(\Gamma_1,\theta_1)}f(x_1)-P_{\cQ(\Gamma_1,\theta_2)}f(x_2)\big|
 \le C\|f\|_{C^\alpha(\mR^d)}\ell^{-(1-\alpha)H}
       \big(|x_1-x_2|+|\theta_1-\theta_2|\ell^{H-1}\big)
\end{align}
and
\begin{align}\label{eq:4-point}
 &\big|P_{\cQ(\Gamma_1,\theta_1)}f(x_1)-P_{\cQ(\Gamma_1,\theta_2)}f(x_2)
       -P_{\cQ(\Gamma_2,\theta_1)}f(x_3)+P_{\cQ(\Gamma_2,\theta_2)}f(x_4)\big|\nonumber\\
 &\le C\|f\|_{C^\alpha(\mR^d)}\ell^{-(1-\alpha)H}
       \big((|x_1-x_2|+|\theta_1-\theta_2|\ell^{H-1})
     \\
 \nonumber&\qquad\qquad\qquad \qquad\qquad\qquad(\ell^{-H}|x_1-x_3|+|\Gamma_1-\Gamma_2|) +|x_1-x_2-x_3+x_4|\big).
\end{align}
\item For $a,u,v\geq0$ satisfying $\frac{\ell}{6}\le u-a<v-a\le2\ell$ and $y\in C([u,v];\mR^d)$, there exists $C=C(\alpha,\allowbreak H,\allowbreak d,\allowbreak d_0,\allowbreak\lambda,\allowbreak\Lambda)$ so that 
\begin{align}
 &\big|\int_u^v\big(P_{\cQ(\Gamma_1,r-a)}f(y_r)
       -P_{\cQ(\Gamma_1,u-a)}f(y_u)\big)\,dr -\frac{v-u}{2}(P_{\cQ(\Gamma_1,v-a)}f(y_v)
       -P_{\cQ(\Gamma_1,u-a)}f(y_u))\big|\notag\\
 &\le C\|f\|_{C^\alpha(\mR^d)}\ell^{-(1-\alpha)H}
      \big |\int_u^v(y_r-y_u)\,dr-\frac{v-u}{2}(y_v-y_u)\big| \notag\\
 &\quad+C\|f\|_{C^\alpha(\mR^d)}\ell^{(\alpha-2)H}
       \big(\int_u^v(|y_r-y_u|+(r-u)\ell^{H-1})^2\,dr +(v-u)(|y_v-y_u|+(v-u)\ell^{H-1})^2\big).
      \label{eq:heat-quadrature}
\end{align}
\end{enumerate}

\end{lemma}



\subsection{Estimates on iterated integrals}

\begin{lemma}\label{lem:iterated-local}
Let  $q\ge2$ and $0\le s<t\le1$. The following hold. 
\begin{enumerate}[(i)]
\item For $i,j\in\{1,\ldots,d_0\}$,  there exists  $C=C(H,\allowbreak\rho,\allowbreak q,\allowbreak d_0)$ so that
\begin{equation}\label{eq:double-local}
\|\int_s^t(B_r^i-B_s^i)\,dB_r^j\|_{L^q(\Omega)}\le C(t-s)^{2(H\wedge1)}.
\end{equation}

\item If $t\le k_n(s)+\frac{1}{n}$, then for $i,j\in\{1,\ldots,d_0\}$, there exists $C=C(\rho)$ so that
\begin{equation}\label{eq:double-path-cell}
|\int_s^t(B_r^i-B_{k_n(s)}^i)\,dB_r^j|
 \le C[B]_{C^\rho([k_n(s),k_n(s)+\frac{1}{n}])}^2n^{-\rho}(t-s)^\rho\quad\text{a.s.}
\end{equation}

\item There exists $C=C(H,q,d_0)$ so that
\begin{equation}\label{eq:weighted-gaussian-increment}
\|\int_s^t(r-k_n(r))\,dB_r\|_{L^q(\Omega)}
 \le Cn^{-1}(t-s)^{H\wedge1}.
\end{equation}

\item For $i,j,\ell\in\{1,\ldots,d_0\}$, there exists $C=C(H,\allowbreak\rho,\allowbreak q,\allowbreak d_0)$ so that
\begin{equation}\label{eq:triple-increment}
\|\int_s^t\int_{k_n(r)}^r(B_u^i-B_{k_n(r)}^i)\,dB_u^j\,dB_r^\ell\|_{L^q(\Omega)}
 \le Cn^{-2(H\wedge1)}(t-s)^{\frac{1}{2}}.
\end{equation}

\end{enumerate}
\end{lemma}
\begin{proof}
\textup{(i)} By \cref{young-le}, we have
\begin{align}\label{eq:double-path}
 \big|\int_s^t(B_r^i-B_s^i)\,dB_r^j\big|
 \le&C[B^i-B_s^i]_{C^\rho([s,t])}[B^j]_{C^\rho([s,t])}(t-s)^{2\rho}
 \le C[B]_{C^\rho([s,t])}^2(t-s)^{2\rho}\,\text{a.s.}
\end{align}
By H\"older's inequality and \cref{eq:B-local-holder}, we have
\begin{equation*}
 \|\int_s^t(B_r^i-B_s^i)\,dB_r^j\|_{L^q(\Omega)}
 \le C\|[B]_{C^\rho([s,t])}\|_{L^{2q}}^2(t-s)^{2\rho}
 \le C(t-s)^{2(H\wedge1)}.
\end{equation*}
\textup{(ii)} For \cref{eq:double-path-cell}, if $t\le k_n(s)+\frac{1}{n}$, by \cref{eq:double-path}, we have
\begin{align}
 \Bigl|\int_s^t(B_r^i-B_{k_n(s)}^i)\,dB_r^j\Bigr|
 =&\Big|(B_s^i-B_{k_n(s)}^i)(B_t^j-B_s^j)
       +\int_s^t(B_r^i-B_s^i)\,dB_r^j\Big|\notag\\
 \le& |B_s^i-B_{k_n(s)}^i|\,|B_t^j-B_s^j|
       +C[B]_{C^\rho([s,t])}^2(t-s)^{2\rho}\nonumber\\
 \le&[B]_{C^\rho([k_n(s),k_n(s)+\frac{1}{n}])}^2
       \bigl((s-k_n(s))^\rho(t-s)^\rho+C(t-s)^{2\rho}\bigr)\notag\\
 \le& C[B]_{C^\rho([k_n(s),k_n(s)+\frac{1}{n}])}^2n^{-\rho}(t-s)^\rho\quad\text{a.s.}\label{eq:double-path-calculation}
\end{align}
\textup{(iii)} For $\frac{1}{2}<H<1$, we have
\begin{align}\label{eq:weighted-gaussian-input}
\|\int_s^t(r-k_n(r))\,dB_r\|_{L^q(\Omega)}
 \le&C\|\int_s^t(r-k_n(r))\,dB_r\|_{L^2(\Omega)}\nonumber\\
 =&C(\int_s^t\int_s^t(r-k_n(r))(u-k_n(u))
       \partial_r\partial_u\E\langle B_r,B_u\rangle\,du\,dr)^{\frac{1}{2}}.
\end{align}
For $r,u\in(s,t)$ with $r\ne u$, by \cref{eq:fbm<1}, we have
\begin{align}\label{eq:weighted-gaussian-covariance}
 \partial_r\partial_u\E\langle B_r,B_u\rangle
 =&\frac{\E|B_1|^2}{2}\partial_r\partial_u
       \bigl(r^{2H}+u^{2H}-|r-u|^{2H}\bigr)
 =H(2H-1)\E|B_1|^2|r-u|^{2H-2}\ge0.
\end{align}
Substituting \cref{eq:weighted-gaussian-covariance} into \cref{eq:weighted-gaussian-input}, using $0\le r-k_n(r)\le\frac{1}{n}$, we have
\begin{align*}
 \|\int_s^t(r-k_n(r))\,dB_r\|_{L^q(\Omega)}
 \le&C(\E|B_1|^2\int_s^t\int_s^t
       (r-k_n(r))(u-k_n(u))|r-u|^{2H-2}\,du\,dr)^{\frac{1}{2}}\\
 \le&Cn^{-1}(\E|B_1|^2
       \int_s^t\int_s^t|r-u|^{2H-2}\,du\,dr)^{\frac{1}{2}}
 \le Cn^{-1}(t-s)^H.
\end{align*}
For $H>1$, by \cref{eq:fbm>1}, we have
\begin{align*}
\|\int_s^t(r-k_n(r))\,dB_r\|_{L^q(\Omega)}
 =&\|\int_s^t(r-k_n(r))\partial_rB_r\,dr\|_{L^q(\Omega)}
 \le n^{-1}\int_s^t\|\partial_rB_r\|_{L^q(\Omega)}\,dr
 \\\le& Cn^{-1}(t-s).
\end{align*}

\textup{(iv)} We first show \cref{eq:triple-increment} for $\frac{1}{2}<H<1$. Note that the double integral in \cref{eq:triple-increment} belongs to the sum of the first and third Wiener chaoses. By \cite[Proposition 2.6]{NPR}, for $0\le s<t\le1$, we have
\begin{align}\label{eq:Gaussian-triple-moment}
\|\int_s^t\int_{k_n(r)}^r(B_w^i-B_{k_n(r)}^i)\,dB_w^j\,dB_r^\ell\|_{L^q(\Omega)}
 \le&C\|\int_s^t\int_{k_n(r)}^r(B_w^i-B_{k_n(r)}^i)\,dB_w^j\,dB_r^\ell\|_{L^2(\Omega)}.
\end{align}
For $0\le s<t\le1$ with $t\le k_n(s)+\frac{1}{n}$, by \cref{young-le}, we have
\begingroup
\addtolength{\mathindent}{-10pt}
\begin{align}
 &\Big|\int_s^t\int_{k_n(r)}^r(B_w^i-B_{k_n(r)}^i)\,dB_w^j\,dB_r^\ell\Big|\notag\\
 =&\Big|(\int_{k_n(s)}^s(B_w^i-B_{k_n(s)}^i)\,dB_w^j)(B_t^\ell-B_s^\ell)+\int_s^t\int_s^r(B_w^i-B_{k_n(s)}^i)\,dB_w^j\,dB_r^\ell\Big|\notag\\
 \le&\Big|\int_{k_n(s)}^s(B_w^i-B_{k_n(s)}^i)\,dB_w^j\Big|\,|B_t^\ell-B_s^\ell|+C(t-s)^{2\rho}
       \big[\int_{k_n(s)}^\cdot(B_w^i-B_{k_n(s)}^i)\,dB_w^j\big]_{C^\rho([s,t])}
       [B]_{C^\rho([s,t])}\,\text{a.s.}\label{eq:Gaussian-triple-cell-input}
\end{align}
\endgroup
By \cref{eq:double-path-cell}, we have
\begin{align}\label{eq:Gaussian-triple-cell-frozen}
 \Bigl|\int_{k_n(s)}^s(B_w^i-B_{k_n(s)}^i)\,dB_w^j\Bigr|\,|B_t^\ell-B_s^\ell|
 \le Cn^{-2\rho}(t-s)^\rho
       [B]_{C^\rho([k_n(s),k_n(s)+\frac{1}{n}])}^3\quad\text{a.s.}
\end{align}
and
\begin{align}\label{eq:Gaussian-triple-cell-holder}
 \Big[\int_{k_n(s)}^\cdot(B_w^i-B_{k_n(s)}^i)\,dB_w^j\Big]_{C^\rho([s,t])}
 \le Cn^{-\rho}[B]_{C^\rho([k_n(s),k_n(s)+\frac{1}{n}])}^2\quad\text{a.s.}
\end{align}
Substituting \cref{eq:Gaussian-triple-cell-frozen} and \cref{eq:Gaussian-triple-cell-holder} into \cref{eq:Gaussian-triple-cell-input}, by \cref{eq:B-local-holder}, using $t-s\le\frac{1}{n}$, we have
\begin{align}\label{eq:Gaussian-triple-cell}
 &\|\int_s^t\int_{k_n(r)}^r(B_w^i-B_{k_n(r)}^i)\,dB_w^j\,dB_r^\ell\|_{L^2(\Omega)}\nonumber\\
 \le&C\bigl(n^{-2\rho}(t-s)^\rho+n^{-\rho}(t-s)^{2\rho}\bigr)
       \bigl\|[B]_{C^\rho([k_n(s),k_n(s)+\frac{1}{n}])}\bigr\|_{L^6(\Omega)}^3\nonumber\\
 \le&C\bigl(n^{-2\rho}(t-s)^\rho+n^{-\rho}(t-s)^{2\rho}\bigr)n^{-3(H-\rho)}
 \le Cn^{-2H}(t-s)^{\frac{1}{2}}.
\end{align}
If $t\le k_n(s)+\frac{1}{n}$, \cref{eq:triple-increment} follows from \cref{eq:Gaussian-triple-moment} and \cref{eq:Gaussian-triple-cell}.

Now suppose $t>k_n(s)+\frac{1}{n}$. We have
\begin{align}\label{eq:Gaussian-triple-splitting}
 &\int_s^t\int_{k_n(r)}^r(B_u^i-B_{k_n(r)}^i)\,dB_u^j\,dB_r^\ell
 =\big(\int_s^{k_n(s)+\frac{1}{n}}
       +\int_{k_n(s)+\frac{1}{n}}^{k_n(t)}+\int_{k_n(t)}^t\big)
       \int_{k_n(r)}^r(B_u^i-B_{k_n(r)}^i)\,dB_u^j\,dB_r^\ell.
\end{align}
We now estimate the second term in \cref{eq:Gaussian-triple-splitting}. For $0\le u<v\le1$ with $nu,nv\in\mathbb Z$, by \cite[Proposition~12]{HLNTaylor}, we have
\begin{align}\label{eq:Gaussian-triple-unweighted}
 \|\int_u^v\int_{k_n(r)}^r(B_w^i-B_{k_n(r)}^i)\,dB_w^j\,dB_r^\ell\|_{L^2(\Omega)}
 =&\|\sum_{k=nu}^{nv-1}\int_{\frac{k}{n}}^{\frac{k+1}{n}}
       \int_{\frac{k}{n}}^r(B_w^i-B_{\frac{k}{n}}^i)\,dB_w^j\,dB_r^\ell\|_{L^2(\Omega)}\nonumber\\
 =&\|\sum_{k=nu}^{nv-1}\int_{\frac{k}{n}}^{\frac{k+1}{n}}
       \int_{\frac{k}{n}}^r\int_{\frac{k}{n}}^w dB_z^i\,dB_w^j\,dB_r^\ell\|_{L^2(\Omega)}\nonumber\\
 \le&Cn^{-2H}(v-u)^{\frac{1}{2}}.
\end{align}
Then by \cref{eq:Gaussian-triple-cell}, \cref{eq:Gaussian-triple-splitting} and \cref{eq:Gaussian-triple-unweighted}, we have
\begin{align*}
 &\|\int_s^t\int_{k_n(r)}^r(B_u^i-B_{k_n(r)}^i)\,dB_u^j\,dB_r^\ell\|_{L^2(\Omega)}\\
 \le&Cn^{-2H}\big((k_n(s)+\frac{1}{n}-s)^{\frac{1}{2}}
       +(k_n(t)-k_n(s)-\frac{1}{n})^{\frac{1}{2}}
       +(t-k_n(t))^{\frac{1}{2}}\big)
 \le Cn^{-2H}(t-s)^{\frac{1}{2}}.
\end{align*}
Thus \cref{eq:triple-increment} holds for $\frac{1}{2}<H<1$.

For $H>1$, by \cref{eq:B-unconditional-derivative-moment}, we have
\begin{align*}
 \big\|\int_s^t\int_{k_n(r)}^r(B_u^i-B_{k_n(r)}^i)\,dB_u^j\,dB_r^\ell\big\|_{L^q(\Omega)}
 \le&\frac{1}{2}\|\partial_rB_r\|_{L^{3q}(\Omega,C^0([0,1]))}^3
       \int_s^t(r-k_n(r))^2\,dr\\
 \le&Cn^{-2}(t-s)
 \le Cn^{-2}(t-s)^{\frac{1}{2}}.
\end{align*}
\end{proof}

\subsection{Gluing lemma}
\begin{lemma}\label{lem:mesh-gluing}
Let $(\cE,\|\cdot\|_\cE)$ be a normed vector space, $0\le S<T\le1$, $\eta>0$ and $I$ be a two-parameter $\cE$-valued additive map, that is, $I_{s,t}=I_{s,u}+I_{u,t}$ for $S\le s\le u\le t\le T$. Suppose that for some $C_1,C_2\ge0$ and every $S\le u<v\le T$ with $nu\in\mathbb Z$ and $v=u+\frac{1}{n}$,
\begin{align}\label{eq:mesh-gluing-complete}
 \|I_{u,v}\|_{\cE}\le C_1n^{-\eta},
\end{align}
and for every $S\le u<v\le T$ with $v\le k_n(u)+\frac{1}{n}$,
\begin{align}\label{eq:mesh-gluing-partial}
 \|I_{u,v}\|_{\cE}\le C_2n^{-\eta}.
\end{align}
Then for $S\le s<t\le T$, we have
\begin{align}\label{eq:mesh-gluing-two-bound}
 \|I_{s,t}\|_{\cE}
 \le C_1n^{1-\eta}(t-s)+2C_2n^{-\eta}.
\end{align}
\end{lemma}
\begin{proof}
Let $s=t_0<\cdots<t_N=t$ satisfy
\begin{equation*}
 \{t_0,\ldots,t_N\}=\{s,t\}\cup
      \{\frac{j}{n}:j\in\mathbb Z,\ ns<j<nt\}.
\end{equation*} 
For \cref{eq:mesh-gluing-two-bound}, by \cref{eq:mesh-gluing-complete} and \cref{eq:mesh-gluing-partial}, we have 
\begin{align*}
 \|I_{s,t}\|_{\cE}
 \le&\sum_{j=0}^{N-1}\|I_{t_j,t_{j+1}}\|_{\cE}
 \le  C_1n^{-\eta}\sum_{j=0}^{N-1}
       \bone_{\{t_{j+1}-t_j=\frac{1}{n}\}}
       +C_2n^{-\eta}\sum_{j=0}^{N-1}
       \bone_{\{t_{j+1}-t_j<\frac{1}{n}\}}
\\ \le& C_1n^{1-\eta}(t-s)+2C_2n^{-\eta}.
\end{align*}
\end{proof}

\section{A priori estimates}\label{sec:aprior}
Let $X$, $X^n$ and $Y^n$ satisfy \cref{eq:fSDE}, \eqref{eq:EM-fSDE} and \eqref{eq:Mil-fSDE-1} respectively. Fix $\iota\in\{0,1\}$. Let $U^n=X^n$ for $\iota=0$ and $U^n=Y^n$ for $\iota=1$. By \cref{eq:EM-fSDE} and \cref{eq:Mil-fSDE-1}, we can write
{\positionequationnumber{24pt}
\begin{equation}\label{eq:numerical-scheme}
\begin{aligned}
 U_t^n =&{}x_0^n+\int_0^t b(U_{k_n(r)}^n)\,dr +\int_0^t\sigma(U_{k_n(r)}^n)\,dB_r+\iota\int_0^t\nabla\sigma(U_{k_n(r)}^n) \bigl[\sigma(U_{k_n(r)}^n)(B_r-B_{k_n(r)})\bigr]\,dB_r.
\end{aligned}
\end{equation}
}
We see that in \cref{sec:5}, when we apply stochastic sewing for showing the final convergence, the following process is the one that we use inside the germ $A_{s,t}$ instead of the true $X_r$ for $0\leq s,r\leq t:$
\begin{align}\label{def:cX}
    \mathcal{X}_{s,r}:=\mE^sX_r+\sigma(X_s)(B_r-\mE^sB_r);
    \end{align}
correspondingly, the one for $U^n$ is:
\begin{align}\label{def:cU}
    \cU^n_{s,r}:=\mE^sU_r^n+\sigma(U_{k_n(s)}^n)(B_r-\mE^sB_r).
\end{align}
In this section we show several a priori estimates on $X, \cX$ and $U^n$, $\cU^n$ that we later use.
\subsection{A priori estimates for the solution $X$ and $\cX$}

\begin{lemma}\label{lem:X-priori}
Let $0\le S<T\le1$. One has
\begin{equation}\label{us:X-global}
 [X]_{C^\rho([S,T])}
 \le C(1+[B]_{C^\rho([S,T])})
       \big(1+(T-S)(1+[B]_{C^\rho([S,T])})^{\frac{1}{\rho}}\big)\quad\text{a.s.}
\end{equation}
with $C=C(\alpha,\allowbreak H,\allowbreak d,\allowbreak d_0,\allowbreak \|b\|_\infty,\allowbreak \|\sigma\|_{C_b^3(\mR^d)})$.
\end{lemma}
\begin{proof}
For $S\le s<t\le T$, by \cref{young-le}, we have
{\centerdisplaytag
\begin{align*}
 [X]_{C^\rho([s,t])}
 =&\sup_{s\le u<v\le t}\frac{1}{(v-u)^\rho}
      |\int_u^v b(X_r)\,dr+\sigma(X_u)(B_v-B_u)
       +\int_u^v(\sigma(X_r)-\sigma(X_u))\,dB_r|
 \nonumber\\\le&\|b\|_\infty(t-s)^{1-\rho}+\|\sigma\|_\infty[B]_{C^\rho([S,T])}+\frac{2\|\nabla\sigma\|_\infty}{2\rho-1}[X]_{C^\rho([s,t])}[B]_{C^\rho([S,T])}(t-s)^\rho\,\text{a.s.}
\end{align*}
}
It implies for any $[s,t]\subset[S,T]$ with $t-s\le(1+\frac{4\|\nabla\sigma\|_\infty[B]_{C^\rho([S,T])}}{2\rho-1})^{-\frac{1}{\rho}}$,  
\begin{equation}\label{us:X-short-input}
\begin{aligned}
 [X]_{C^\rho([s,t])}
 \le&\frac{1}{2}[X]_{C^\rho([s,t])}
       +\|b\|_\infty(t-s)^{1-\rho}+\|\sigma\|_\infty[B]_{C^\rho([S,T])}\quad\text{a.s.}
\end{aligned}
\end{equation}
Hence
\begin{align*}
 [X]_{C^\rho([s,t])}
 \le2\|b\|_\infty+2\|\sigma\|_\infty[B]_{C^\rho([S,T])}\quad\text{a.s.}
\end{align*}
Let $\lceil x\rceil$ denote the smallest integer which is greater than or equal to $x$. Set
$N=\big\lceil (T-S)(1+\frac{4\|\nabla\sigma\|_\infty[B]_{C^\rho([S,T])}}{2\rho-1})^{\frac{1}{\rho}}\big\rceil.$
Splitting $[S,T]$ into $N$ intervals of equal length $\frac{T-S}{N}\le(1+\frac{4\|\nabla\sigma\|_\infty[B]_{C^\rho([S,T])}}{2\rho-1})^{-\frac{1}{\rho}}\,\text{a.s.}$, we have by \eqref{us:X-short-input}
\begin{align}\label{us:X-global-explicit}
 [X]_{C^\rho([S,T])} \le&
 2(\|b\|_\infty+\|\sigma\|_\infty[B]_{C^\rho([S,T])})\big(1+(T-S)(1+\frac{4\|\nabla\sigma\|_\infty[B]_{C^\rho([S,T])}}{2\rho-1})^{\frac{1}{\rho}}\big)\,\text{a.s.},
\end{align}
which shows \eqref{us:X-global}.
\end{proof}

\begin{lemma}\label{lem:X-conditional-holder}
Let $c_0$ be as in \eqref{eq:c0}.
Then, for every $L\ge1$ and $0\le s\le t\le1$ so that $t-s\le c_0L^{-\frac{1}{\rho}}$,  we have on the set $\chi:=\{[\E^sB]_{C^\rho([s,t])}\le L\}$,
\begin{equation}\label{eq:X-conditional-path}
 \bigl\|[X]_{C^\rho([s,t])}\bigr\|_{L^2\mid\cF_s}\le CL\quad\text{a.s.}
\end{equation}
and%
\begin{align}\label{eq:X-conditional-remainder}
 \E^s[X-\cX_{s,\cdot}]_{C^\rho([s,t])}
 \le C\bigl((t-s)^{1+\alpha H-\rho}+L(t-s)^H\bigr)\quad\text{a.s.},
\end{align}
where $C=C(\alpha,\allowbreak H,\allowbreak\rho,\allowbreak d,\allowbreak d_0,\allowbreak\|b\|_{C^\alpha(\mR^d)},\allowbreak\|\sigma\|_{C_b^3(\mR^d)})$.
\end{lemma}
\begin{proof}
First, by \cref{us:X-global-explicit}, \cref{est:con} and \cref{eq:innovation-holder}, on $\chi$ we have
\begin{align*}
 \|[X]_{C^\rho([s,t])}\|_{L^2\mid\cF_s}
 \le&2\big\|\big(\|b\|_\infty+\|\sigma\|_\infty
       (L+[B-\E^sB]_{C^\rho([s,t])})\big)\notag\\*
 &\qquad\times\big(1+(t-s)(1+\frac{4\|\nabla\sigma\|_\infty
       (L+[B-\E^sB]_{C^\rho([s,t])})}{2\rho-1})^{\frac{1}{\rho}}\big)\big\|_{L^2\mid\cF_s}\notag\displaybreak[1]\\
 \le&2(\|b\|_\infty+\|\sigma\|_\infty L)
       (1+2^{\frac{1}{\rho}}(t-s)
       (1+\frac{4\|\nabla\sigma\|_\infty L}{2\rho-1})^{\frac{1}{\rho}})\notag\\*
 &\quad+C\big(1+(t-s)L^{\frac{1}{\rho}}\big)
       \|[B-\E^sB]_{C^\rho([s,t])}\|_{L^2(\Omega)}\notag\\*
 &\quad+CL(t-s)\|[B-\E^sB]_{C^\rho([s,t])}\|_{L^{\frac{2}{\rho}}(\Omega)}^{\frac{1}{\rho}}\notag\\*
 &\quad+C(t-s)\|[B-\E^sB]_{C^\rho([s,t])}\|_{L^{2+\frac{2}{\rho}}(\Omega)}^{1+\frac{1}{\rho}}\notag\\
 \le&2(\|b\|_\infty+\|\sigma\|_\infty L)
       \big(1+2^{\frac{1}{\rho}}(t-s)
       (1+\frac{4\|\nabla\sigma\|_\infty L}{2\rho-1})^{\frac{1}{\rho}}\big)\notag\\*
 &\quad+C\big(1+(t-s)L^{\frac{1}{\rho}}\big)(t-s)^{H-\rho}\notag\\*
 &\quad+CL(t-s)(t-s)^{\frac{H-\rho}{\rho}}
       +C(t-s)^{1+(H-\rho)(1+\frac{1}{\rho})}\quad\text{a.s.},
\end{align*}
where in the second inequality, we used $(a+b)^{\frac{1}{\rho}}\le2^{\frac{1}{\rho}}\bigl(a^{\frac{1}{\rho}}+b^{\frac{1}{\rho}}\bigr)$ for $a,b\ge0$.
For $t-s\le c_0L^{-\frac{1}{\rho}}$, by \cref{eq:c0}, 
we get
\begin{align}\label{eq:X-conditional-path-input}
 \bigl\|[X]_{C^\rho([s,t])}\bigr\|_{L^2\mid\cF_s}
 \le&2(\|b\|_\infty+\|\sigma\|_\infty L)
       \big(1+2^{\frac{1}{\rho}}c_0L^{-\frac{1}{\rho}}
       (1+\frac{4\|\nabla\sigma\|_\infty L}{2\rho-1})^{\frac{1}{\rho}}\big)
       +C(t-s)^{H-\rho}\notag\\
 \le&2(\|b\|_\infty+\|\sigma\|_\infty L)
       \big(1+2^{\frac{1}{\rho}}c_0
       (1+\frac{4\|\nabla\sigma\|_\infty}{2\rho-1})^{\frac{1}{\rho}}\big)
       +C(t-s)^{H-\rho}\notag\\
 \le&4(1+\|b\|_\infty+\|\sigma\|_{C_b^2})L+C(t-s)^{H-\rho}\quad\text{a.s. on }\chi,
\end{align}
which gives \cref{eq:X-conditional-path}.

Next we show \cref{eq:X-conditional-remainder}. Set
\begin{equation*}
 \mathcal R_u:=X_u-\cX_{s,u},\qquad s\le u\le t.
\end{equation*}
By \cref{eq:fSDE}, we have
\begin{align}\label{eq:X-frozen-decomposition}
 \mathcal R_u
 =&(I-\E^s)\big[\int_s^u\big(b(X_r)-b(\E^sX_r)\big)\,dr
       +\int_s^u(\sigma(X_r)-\sigma(X_s))\,dB_r\big]\nonumber\\
 =&(I-\E^s)\int_s^u\big(b(X_r)-b(\E^sX_r)\big)\,dr
 +\int_s^u(I-\E^s)\big(\sigma(X_r)-\sigma(\E^sX_r)\big)\,d(\E^sB_r)\nonumber\\
 &\quad+(I-\E^s)\int_s^u\big(\sigma(X_r)-\sigma(X_s)\big)\,d(B_r-\E^sB_r).
\end{align}
Therefore
\begin{align*}
 \E^s[\mathcal R]_{C^\rho([s,t])}
 \le&2\E^s\big[\int_s^\cdot(b(X_r)-b(\E^sX_r))\,dr\big]_{C^\rho([s,t])}\nonumber\\
 &\quad+\E^s\big[\int_s^\cdot(I-\E^s)\big(\sigma(X_r)-\sigma(\E^sX_r)\big)\,d(\E^sB_r)\big]_{C^\rho([s,t])}\nonumber\\
&\quad+2\E^s\big[\int_s^\cdot\big(\sigma(X_r)-\sigma(X_s)\big)\,d(B_r-\E^sB_r)\big]_{C^\rho([s,t])}\quad\text{a.s.}
\end{align*}
By \cref{eq:young-zero-start} and $[\sigma(X)]_{C^\rho([s,t])}\le\|\nabla\sigma\|_\infty[X]_{C^\rho([s,t])}\,\text{a.s.}$, on $\chi$ we have
\begin{align}\label{eq:X-frozen-input}
 \E^s[\mathcal R]_{C^\rho([s,t])}
 \le&2(t-s)^{1-\rho}\E^s\|b(X)-b(\E^sX)\|_{C^0([s,t])}\nonumber\\
 &\quad+(1+\frac{2}{2\rho-1})L(t-s)^\rho
       \E^s[(I-\E^s)(\sigma(X)-\sigma(\E^sX))]_{C^\rho([s,t])}\nonumber\\
 &\quad+C(t-s)^\rho\E^s([X]_{C^\rho([s,t])}[B-\E^sB]_{C^\rho([s,t])})=:\mathcal R^1+\mathcal R^2+\mathcal R^3\,\text{a.s.}
\end{align}
For $\mathcal R^1$, 
\begin{align}\label{eq:X-frozen-drift}
 \E^s\|b(X)-b(\E^sX)\|_{C^0([s,t])}
 \le&C\E^s\|X-\E^sX\|_{C^0([s,t])}^{\alpha}
 \le C(t-s)^{\alpha\rho}\E^s\bigl([X-\E^sX]_{C^\rho([s,t])}^{\alpha}\bigr)\nonumber\\
 \le&C(t-s)^{\alpha\rho}\bigl(\E^s[X-\E^sX]_{C^\rho([s,t])}\bigr)^{\alpha}\,\text{a.s.}
\end{align}
By the definition of $\mathcal R$, \cref{est:con} and \cref{eq:innovation-holder}, we have 
\begin{align}\label{eq:X-frozen-coarse}
 \E^s[X-\E^sX]_{C^\rho([s,t])}
 =&\E^s[\mathcal R+\sigma(X_s)(B-\E^sB)]_{C^\rho([s,t])}\nonumber\\
 \le&\E^s[\mathcal R]_{C^\rho([s,t])}
       +\|\sigma\|_\infty\bigl\|[B-\E^sB]_{C^\rho([s,t])}\bigr\|_{L^1(\Omega)}\nonumber\\
 \le&\E^s[\mathcal R]_{C^\rho([s,t])}+C(t-s)^{H-\rho}\quad\text{a.s.}
\end{align}
Then putting \cref{eq:X-frozen-drift} and \eqref{eq:X-frozen-coarse} together  gives
\begin{align}\label{eq:X-frozen-drift-bound}
 \mathcal R^1
 \le &C(t-s)^{1-(1-\alpha)\rho}
     \big(\E^s[\mathcal R]_{C^\rho([s,t])}+C(t-s)^{H-\rho}\big)^\alpha
      \nonumber\\\le&C(t-s)^{1-(1-\alpha)\rho}
       \big(\E^s[\mathcal R]_{C^\rho([s,t])}\big)^\alpha+C(t-s)^{1+\alpha H-\rho}
 \nonumber\\\le&\frac{1}{4}\E^s[\mathcal R]_{C^\rho([s,t])}+C(t-s)^{1+\alpha H-\rho}\quad\text{a.s.}
\end{align}
For $\mathcal R^2$, by \cref{eq:diffusion-holder-path} with $f=\E^sX$ and $g=X$, we have
\begin{align}
 \E^s[&(I-\E^s)(\sigma(X)-\sigma(\E^sX))]_{C^\rho([s,t])}
 \le2\E^s[\sigma(X)-\sigma(\E^sX)]_{C^\rho([s,t])}\notag\\
 \le&2\|\nabla\sigma\|_\infty\E^s[X-\E^sX]_{C^\rho([s,t])}
       +2\|\nabla^2\sigma\|_\infty[\E^sX]_{C^\rho([s,t])}\E^s\|X-\E^sX\|_{C^0([s,t])}\nonumber\\
 \le&2(\|\nabla\sigma\|_\infty
       +\|\nabla^2\sigma\|_\infty(t-s)^\rho[\E^sX]_{C^\rho([s,t])})
       \E^s[X-\E^sX]_{C^\rho([s,t])}\notag\\
 \le&2(\|\nabla\sigma\|_\infty
       +\|\nabla^2\sigma\|_\infty(t-s)^\rho[\E^sX]_{C^\rho([s,t])})
       (\E^s[\mathcal R]_{C^\rho([s,t])}+C(t-s)^{H-\rho})\quad\text{a.s.},
\label{eq:X-frozen-diffusion}
\end{align}
where in the last inequality, we used \cref{eq:X-frozen-coarse}. 
By \cref{eq:X-conditional-path-input} and \cref{eq:c0}, using $[\E^sX]_{C^\rho([s,t])}\le\E^s[X]_{C^\rho([s,t])}\le\bigl\|[X]_{C^\rho([s,t])}\bigr\|_{L^2\mid\cF_s}\,\text{a.s.}$, on $\chi$ we can get
\begin{align*}
 \mathcal{R}^2&
 \le2(1+\frac{2}{2\rho-1})L(t-s)^\rho
       \big(\|\nabla\sigma\|_\infty+\|\nabla^2\sigma\|_\infty(t-s)^\rho
      (4(1+\|b\|_\infty+\|\sigma\|_{C_b^2})L+C(t-s)^{H-\rho})\big)\notag\\
 &\qquad\times\big(\E^s[\mathcal R]_{C^\rho([s,t])}+C(t-s)^{H-\rho}\big)\notag\\
 \le&2(1+\frac{2}{2\rho-1})L(t-s)^\rho
       \big(\|\nabla\sigma\|_\infty
       +4(1+\|b\|_\infty+\|\sigma\|_{C_b^2})\|\nabla^2\sigma\|_\infty L(t-s)^\rho\big)\E^s[\mathcal R]_{C^\rho([s,t])}\notag\\
 &\quad+CL(t-s)^{H+\rho}\E^s[\mathcal R]_{C^\rho([s,t])}
       +CL(t-s)^H\big(1+L(t-s)^\rho+(t-s)^H\big)\notag\\
 \le&2(1+\frac{2}{2\rho-1})c_0^\rho
       \big(\|\nabla\sigma\|_\infty
       +4(1+\|b\|_\infty+\|\sigma\|_{C_b^2})\|\nabla^2\sigma\|_\infty c_0^\rho\big)\E^s[\mathcal R]_{C^\rho([s,t])}\notag\\
       &\qquad+CL(t-s)^{H+\rho}\E^s[\mathcal R]_{C^\rho([s,t])}+CL(t-s)^H\notag\\
 \le&\frac{1}{4}\E^s[\mathcal R]_{C^\rho([s,t])}
       +CL(t-s)^{H+\rho}\E^s[\mathcal R]_{C^\rho([s,t])}+CL(t-s)^H\quad\text{a.s.}
\end{align*}
For $t-s\le c_0L^{-\frac{1}{\rho}}$, by \cref{eq:X-conditional-path}, \cref{est:con}, \cref{eq:innovation-holder} and \cref{eq:c0}, on $\chi$ we have 
\begin{align}\label{eq:X-frozen-prediction-error}
 \mathcal{R}^2
 \le&\frac{1}{4}\E^s[\mathcal R]_{C^\rho([s,t])}+CL(t-s)^{H+\rho}\big(2\E^s[X]_{C^\rho([s,t])}
       +\|\sigma\|_\infty\|[B-\E^sB]_{C^\rho([s,t])}\|_{L^1(\Omega)}\big)\nonumber\\
 &\quad+CL(t-s)^H
 \le \frac{1}{4}\E^s[\mathcal R]_{C^\rho([s,t])}+C L(t-s)^H\quad\text{a.s.}
\end{align}
For  $\mathcal R^3$, by the conditional Cauchy--Schwarz inequality, \cref{est:con}, \cref{eq:X-conditional-path} and \cref{eq:innovation-holder}, we have 
\begin{equation}\label{eq:X-frozen-product}
\begin{aligned}
 \mathcal{R}^3\le&C(t-s)^\rho\bigl\|[X]_{C^\rho([s,t])}\bigr\|_{L^2\mid\cF_s}
       \bigl\|[B-\E^sB]_{C^\rho([s,t])}\bigr\|_{L^2(\Omega)}
 \le CL(t-s)^{H}\quad\text{a.s. on }\chi.
\end{aligned}
\end{equation}
By \cref{eq:X-frozen-input}, \cref{eq:X-frozen-drift-bound}, \cref{eq:X-frozen-prediction-error} and \cref{eq:X-frozen-product}, we have
\begin{equation*}
 \E^s[\mathcal R]_{C^\rho([s,t])}
 \le\frac{1}{2}\E^s[\mathcal R]_{C^\rho([s,t])}
       +C\bigl((t-s)^{1+\alpha H-\rho}+L(t-s)^H\bigr)\quad\text{a.s. on }\chi,
\end{equation*}
which implies \cref{eq:X-conditional-remainder}.
\end{proof}

\begin{remark}
Here we can see the regularization mechanism in \cref{sec:5.1} for the singular drift $\Phi_t:=\int_0^t b(X_r)\,dr$ via multiplicative noise $\Sigma_t:=\int_0^t\sigma(X_r)\,dB_r$ is as follows:
\begin{align*}
    \int_s^t b(X_r)dr=\int_s^t b(x_0+\Phi_r+\Sigma_r)dr\approx  \mE^s\int_s^t b(X_r-\cX_{s,r}+\cX_{s,r})dr.
\end{align*}
\eqref{eq:X-conditional-remainder} also indicates $\cX$ approximating $X$ is proper, since ideally we expect the difference from the drift term $|t-s|^{1+\alpha H-\rho}$ contributes equally with or at least not worse than the diffusion term $|t-s|^H$ concerning $X-\cX$, that is, the exponent in \eqref{eq:X-conditional-remainder}  
would have to satisfy
$$1+\alpha H-\rho\geq H\quad\Rightarrow\quad\rho\le1-(1-\alpha)H.$$
We already know $\rho>\frac{1}{2}$. It gives $1-(1-\alpha)H>\frac{1}{2}$, which is   the drift condition in \eqref{ass:main}. Hence we take the germ $A_{s,t}$ with $\cX$  (e.g. in \cref{lem:S1}). It has a clearer structure concerning its transition density to approximate the true $X$ whose density is rather implicit unless we apply Malliavin calculus.
\end{remark}
\subsection{A priori estimates for the numerical schemes $U^n$ and $\cU^n$}

\begin{lemma}\label{lem:3.2}
Let $q\ge2$.
Then, for $0\le s<t\le1$, one has
\begin{equation}\label{holder-x-b}
 \|U_t^n-U_s^n\|_{L^q(\Omega)}
 \le C(t-s)^{H\wedge1}
\end{equation}
with $C=C(H,\allowbreak q,\allowbreak d,\allowbreak d_0,\allowbreak \|b\|_\infty,\allowbreak \|\sigma\|_{C_b^3(\mR^d)})$.
In particular,
\begin{equation}\label{C-rho}
 \sup_{n\ge1}\|[U^n]_{C^\rho([0,1])}\|_{L^q(\Omega)}\le C
\end{equation}
with $C=C(H,\allowbreak \rho,\allowbreak q,\allowbreak d,\allowbreak d_0,\allowbreak \|b\|_\infty,\allowbreak \|\sigma\|_{C_b^3(\mR^d)})$.
\end{lemma}
\begin{proof}
We first prove \cref{holder-x-b}. By \cref{eq:numerical-scheme}, for $0\le s<t\le1$, 
\begin{align}\label{eq:apriori-increment}
 U_t^n-U_s^n
 =&\int_s^t b(U_{k_n(r)}^n)\,dr+\int_s^t\sigma(U_{k_n(r)}^n)\,dB_r\nonumber\\&+\iota\int_s^t\nabla\sigma(U_{k_n(r)}^n)
       [\sigma(U_{k_n(r)}^n)(B_r-B_{k_n(r)})]\,dB_r
       \eqqcolon I_{1,s,t}+I_{2,s,t}+\iota I_{3,s,t}.
\end{align}
Clearly, we have
\begin{equation}\label{eq:apriori-drift}
\|I_{1,s,t}\|_{L^q}\le\|b\|_\infty(t-s).
\end{equation}
For $I_{2,s,t}$, by \cref{eq:discrete-young-lp} and the regularity of $\sigma$, 
\begin{align}
 \|I_{2,s,t}\|_{L^q(\Omega)}
 \le&C[B]_{C^{H\wedge1}([s,t];L^{\frac{2(H\wedge1)q}{2(H\wedge1)-1}}(\Omega))}\big(
       \|\sigma(U^n)\|_{C^0([k_n(s),t];L^{2(H\wedge1)q}(\Omega))}(t-s)^{H\wedge1}\notag\\&\qquad\qquad\qquad\qquad\qquad\qquad+[\sigma(U^n)]_{C^{\frac{1}{2}}([s,t];L^{2(H\wedge1)q}(\Omega))}(t-s)^{(H\wedge1)+\frac{1}{2}}\big)\notag\\\le&C\big((t-s)^{(H\wedge1)}
       +(t-s)^{(H\wedge1)+\frac{1}{2}}
 [U^n]_{C^{H\wedge1}([0,1];L^q(\Omega))}^{\frac{1}{2(H\wedge1)}}\big).\label{eq:apriori-diffusion-input}
\end{align}
For $I_{3,s,t}$, if $t\leq k_n(s)+n^{-1}$,  we apply 
H\"older's inequality, \cref{eq:B-increment} and \cref{eq:double-local} to get
\begin{align*}
 \|I_{3,s,t}\|_{L^q(\Omega)} \nonumber&\leq \big\|
 \nabla\sigma(U_{k_n(s)}^n)[\sigma(U_{k_n(s)}^n)(B_s-B_{k_n(s)})](B_t-B_s)\big\|_{L^q(\Omega)}\\
 &\quad+\big\|\int_s^t\nabla\sigma(U_{k_n(s)}^n)[\sigma(U_{k_n(s)}^n)(B_r-B_s)]\,dB_r
\big\|_{L^q(\Omega)}\notag\\
 &\le C\|B_s-B_{k_n(s)}\|_{L^{2q}(\Omega)}\|B_t-B_s\|_{L^{2q}(\Omega)}
       +C\|\int_s^t(B_r-B_s)\,dB_r^T\|_{L^q(\Omega)}\notag\\
 &\le C\big((s-k_n(s))^{H\wedge1}(t-s)^{H\wedge1}+(t-s)^{2(H\wedge1)}\big).
\end{align*}
Now for general  $s<t$, let $s=t_0<\cdots<t_N=t$ satisfy $\{t_0,\ldots,t_N\}=\{s,t\}\cup
      \{\frac{j}{n}:j\in\mathbb Z,\ ns<j<nt\}$. We can write 
\begin{align}
    \|I_{3,s,t}\|_{L^q(\Omega)}
 \le&\sum_{j=0}^{N-1}\|I_{3,t_j,t_{j+1}}\|_{L^q(\Omega)}
 \le C\sum_{j=0}^{N-1}\big((t_j-k_n(t_j))^{H\wedge1}(t_{j+1}-t_j)^{H\wedge1}
       +(t_{j+1}-t_j)^{2({H\wedge1})}\big)
   \nonumber    \\\le&
 C(s-k_n(s))^{H\wedge1}(t-s)^{H\wedge1}
       +C\sum_{j=0}^{N-1}(t_{j+1}-t_j)^{2(H\wedge1)}
       \le C(t-s)^{H\wedge1}.\label{eq:apriori-area-cell}
\end{align}

By \cref{eq:apriori-drift}, \cref{eq:apriori-diffusion-input} and \cref{eq:apriori-area-cell}, 
\begin{equation}\label{eq:apriori-combined}
 \|U_t^n-U_s^n\|_{L^q(\Omega)}
 \le C(t-s)^{H\wedge1}
       +C[U^n]_{C^{H\wedge1}([0,1];L^q(\Omega))}^{\frac{1}{2(H\wedge1)}}
       (t-s)^{(H\wedge1)+\frac{1}{2}}.
\end{equation}
Dividing \cref{eq:apriori-combined} by $(t-s)^{H\wedge1}$ and taking the supremum over $0\le s<t\le1$, we have
\begin{equation}\label{eq:U-holder-absorption}
 [U^n]_{C^{H\wedge1}([0,1];L^q(\Omega))}
 \le C+C[U^n]_{C^{H\wedge1}([0,1];L^q(\Omega))}^{\frac{1}{2(H\wedge1)}}
 \le C+\frac{1}{2}[U^n]_{C^{H\wedge1}([0,1];L^q(\Omega))},
\end{equation}
which gives $[U^n]_{C^{H\wedge1}([0,1];L^q)}\le C$. 
In the end
\cref{C-rho} follows from \cref{holder-x-b} and Kolmogorov's continuity theorem.
\end{proof}
\begin{lemma}\label{lem:remainder}
Let $q\ge2$. Then, for $0\le s<t\le1$, we have
\begin{equation}\label{eq:remainder}
\begin{aligned}
 &\|U_t^n-\cU_{s,t}^n\|_{L^q(\Omega)}
 \le C(t-s)^{1+\alpha H}
       +C\bigl((t-s)^{H\wedge1}+n^{-(H\wedge1)}\bigr)(t-s)^H,
\end{aligned}
\end{equation}
where $C=C(\alpha,\allowbreak H,\allowbreak\rho,\allowbreak q,\allowbreak d,\allowbreak d_0,\allowbreak\|b\|_{C^\alpha(\mR^d)},\allowbreak\|\sigma\|_{C_b^3(\mR^d)})$; moreover
\begin{equation}\label{eq:smooth-centered-increments}
 \|U_t^n-\E^sU_t^n\|_{L^q(\Omega)}
 \le C(t-s)^H.
\end{equation}

\end{lemma}
\begin{proof}
Denote 
\begin{equation}\label{eq:smooth-diffusion-integrand}
 F_r:=\sigma(U_{k_n(r)}^n)-\sigma(U_{k_n(s)}^n)
       +\iota\nabla\sigma(U_{k_n(r)}^n)[\sigma(U_{k_n(r)}^n)(B_r-B_{k_n(r)})].
\end{equation}
By \cref{eq:numerical-scheme}, we have
\begin{align}\label{eq:remainder-decomposition}
U_t^n-\cU_{s,t}^n
 =&\int_s^t\bigl(b(U_{k_n(r)}^n)-\E^sb(U_{k_n(r)}^n)\bigr)\,dr
 +\int_s^t(F_r-\E^sF_r)\,d\E^sB_r \nonumber  \\   &+(I-\E^s)\int_s^t F_r\,d(B_r-\E^sB_r)=:\cK_1+\cK_2+\cK_3.
\end{align}
First 
by \cref{eq:conditional-centering}, using the inequality $x^\alpha\le1+x$ for $x\ge0$, we can obtain
\begin{align} 
 \|\cK_1\|_{L^q(\Omega)}
 \le&2\int_s^t\|b(U_{k_n(r)}^n)-b(\E^sU_{k_n(r)}^n)\|_{L^q(\Omega)}\,dr\notag\\
 \le&C\int_s^t\|U_{k_n(r)}^n-\E^sU_{k_n(r)}^n\|_{L^q(\Omega)}^{\alpha}\,dr
 =C\int_s^t(r-s)^{\alpha H}
       \big(\frac{\|U_{k_n(r)}^n-\E^sU_{k_n(r)}^n\|_{L^q(\Omega)}}{(r-s)^H} \big)^\alpha\,dr\notag\\
 \le&C\int_s^t(r-s)^{-(1-\alpha)H}
       \bigl(\|U_{k_n(r)}^n-\E^sU_{k_n(r)}^n\|_{L^q(\Omega)}+(r-s)^H\bigr)\,dr.\label{eq:smooth-bootstrap-drift}
       \end{align}
Besides, by H\"older's inequality, \cref{eq:conditional-centering}, \cref{eq:B-increment}, \cref{eq:innovation-moment} and \cref{eq:prediction-derivatives}, we have
\begin{align}
 \|\cK_2\|_{L^q(\Omega)} \le&\int_s^t\|F_r-\E^sF_r\|_{L^{2q}(\Omega)}\|\partial_r\E^sB_r\|_{L^{2q}(\Omega)}\,dr
 \notag\\
 \le& 2\int_s^t\big\|F_r-\sigma(\E^sU_{k_n(r)}^n)+\sigma(U_{k_n(s)}^n)-\iota\nabla\sigma(\E^sU_{k_n(r)}^n)
     \notag\\&\quad\qquad\qquad\qquad  [\sigma(\E^sU_{k_n(r)}^n)\E^s(B_r-B_{k_n(r)})]\big\|_{L^{2q}(\Omega)}
       \|\partial_r\E^sB_r\|_{L^{2q}(\Omega)}\,dr\notag\\
 \le&C\int_s^t\Bigl[\bigl(1+\|B_r-B_{k_n(r)}\|_{L^{4q}(\Omega)}\bigr)
       \|U_{k_n(r)}^n-\E^sU_{k_n(r)}^n\|_{L^{4q}(\Omega)}\notag\\
 &\qquad+\|B_r-B_{k_n(r)}-\E^s(B_r-B_{k_n(r)})\|_{L^{2q}(\Omega)}\Bigr](r-s)^{(H\wedge1)-1}\,dr\notag\\
 \le&C\int_s^t(r-s)^{(H\wedge1)-1}
       \bigl(\|U_{k_n(r)}^n-\E^sU_{k_n(r)}^n\|_{L^{4q}(\Omega)}+(r-s)^H\bigr)\,dr.
\label{eq:smooth-bootstrap-prediction}
\end{align}
For $\cK_3$, by \cref{eq:smooth-diffusion-integrand}, we can write
\begin{equation}\label{eq:smooth-innovation-input}
\begin{aligned}
 \int_s^t F_r\,d(B_r-\E^sB_r)
 =&\int_s^t\bigl(\sigma(U_{k_n(r)}^n)-\sigma(U_{k_n(s)}^n)\bigr)\,d(B_r-\E^sB_r)\\
 &+\iota\int_s^t\nabla\sigma(U_{k_n(r)}^n)
       [\sigma(U_{k_n(r)}^n)(B_r-B_{k_n(r)})]\,d(B_r-\E^sB_r)\\
 \eqqcolon&\cJ_1+\iota \cJ_2.
\end{aligned}
\end{equation}
From \cref{eq:discrete-young-lp} together with \cref{eq:innovation-holder-lp} and \cref{holder-x-b}, we have
\begin{align}
 \|\cJ_1\|_{L^q(\Omega)}
 \le&C[B-\E^sB]_{C^{H\wedge1}([s,t];L^{2q}(\Omega))}\big(
       \|\sigma(U^n)-\sigma(U_{k_n(s)}^n)\|_{C^0([k_n(s),t];L^{2q}(\Omega))}(t-s)^{H\wedge1}\nonumber\\
 &\qquad+[\sigma(U^n)]_{C^{H\wedge1}([s,t];L^{2q}(\Omega))}(t-s)^{2(H\wedge1)}\big)\nonumber\\
 \le&C(t-s)^{H-(H\wedge1)}\big(
       (t-k_n(s))^{H\wedge1}[U^n]_{C^{H\wedge1}([k_n(s),t];L^{2q})}(t-s)^{H\wedge1}\notag\\
 &\qquad+[U^n]_{C^{H\wedge1}([s,t];L^{2q}(\Omega))}(t-s)^{2(H\wedge1)}\big)\notag\\
 \le&C\big((t-s+\frac{1}{n})^{H\wedge1}+(t-s)^{H\wedge1}\big)(t-s)^H\notag\\
 \le&C\big((t-s)^{H\wedge1}+n^{-(H\wedge1)}\big)(t-s)^H.\label{eq:smooth-innovation-first-estimate}
\end{align}
For $\cJ_2$, 
by applying \cref{young-le} and H\"older's inequality, \cref{eq:innovation-holder}, \cref{eq:B-increment} and \cref{eq:B-local-holder}, we first have for $s\le u<v\le t$ with $v\le k_n(u)+\frac{1}{n}$,
\begin{align*}
 &\|\int_u^v\nabla\sigma(U_{k_n(r)}^n)
       [\sigma(U_{k_n(r)}^n)(B_r-B_{k_n(r)})]\,d(B_r-\E^sB_r)\|_{L^q(\Omega)}\notag\\
& \le\|\nabla\sigma(U_{k_n(u)}^n)[\sigma(U_{k_n(u)}^n)(B_u-B_{k_n(u)})]
       \big(B_v-B_u-\E^s(B_v-B_u)\big)\|_{L^q(\Omega)}\notag\\
 &\quad+\|\int_u^v\nabla\sigma(U_{k_n(u)}^n)
       [\sigma(U_{k_n(u)}^n)(B_r-B_u)]\,d(B_r-\E^sB_r)\|_{L^q(\Omega)}\notag\\
& \le C\|[B-\E^sB]_{C^\rho([s,t])}\|_{L^{2q}(\Omega)}(
       \|B_u-B_{k_n(u)}\|_{L^{2q}(\Omega)}(v-u)^\rho+\|[B]_{C^\rho([u,v])}\|_{L^{2q}(\Omega)}(v-u)^{2\rho})\notag\\
& \le C(t-s)^{H-\rho}\big((u-k_n(u))^{H\wedge1}(v-u)^\rho
       +(v-u)^{(H\wedge1)+\rho}\big).
\end{align*}
By \cref{lem:mesh-gluing} on $[s,t]$ with $\eta=1$, $C_1=C(t-s)^{H+(H\wedge1)-1}$ and $C_2=Cn^{1-(H\wedge1)}(t-s)^H$, we have
\begin{align}
 \|\int_s^t\nabla\sigma(U_{k_n(r)}^n)
       [\sigma(U_{k_n(r)}^n)&(B_r-B_{k_n(r)})]\,d(B_r-\E^sB_r)\|_{L^q(\Omega)}\le C\big((t-s)^{H\wedge1}+n^{-(H\wedge1)}\big)(t-s)^H.
\label{eq:smooth-innovation-second-estimate}
\end{align}
Plugging \cref{eq:smooth-innovation-first-estimate} and \cref{eq:smooth-innovation-second-estimate} into \cref{eq:smooth-innovation-input}, using \cref{eq:conditional-contraction}, we have
\begin{align}\label{eq:smooth-innovation-bound}
 \|\cK_3\|_{L^q(\Omega)}
 \le&C\bigl((t-s)^{H\wedge1}+n^{-(H\wedge1)}\bigr)(t-s)^H.
\end{align}
Substituting \cref{eq:smooth-bootstrap-drift}, \cref{eq:smooth-bootstrap-prediction} and \cref{eq:smooth-innovation-bound} into \cref{eq:remainder-decomposition}, 
we obtain
\begin{align}
 \|U_t^n-&\E^sU_t^n-\sigma(U_{k_n(s)}^n)(B_t-\E^sB_t)\|_{L^q(\Omega)}\nonumber\\
 \le&C(t-s)^{1+\alpha H}
       +C\bigl((t-s)^{H\wedge1}+n^{-(H\wedge1)}\bigr)(t-s)^H\nonumber\\
 &\quad+C\int_s^t\bigl((r-s)^{-(1-\alpha)H}+(r-s)^{(H\wedge1)-1}\bigr)
       \|U_{k_n(r)}^n-\E^sU_{k_n(r)}^n\|_{L^{4q}(\Omega)}\,dr
 \notag\\
 \le&C(t-s)^{1+\alpha H}
       +C\bigl((t-s)^{H\wedge1}+n^{-(H\wedge1)}\bigr)(t-s)^H\notag\\
 &\quad+C\int_s^t\bigl((r-s)^{-(1-\alpha)H}+(r-s)^{(H\wedge1)-1}\bigr)\Bigl(
       \|\sigma\|_\infty\|B_{k_n(r)}-\E^sB_{k_n(r)}\|_{L^{4q}(\Omega)}\notag\\
 &\qquad+\|U_{k_n(r)}^n-\E^sU_{k_n(r)}^n
       -\sigma(U_{k_n(s)}^n)(B_{k_n(r)}-\E^sB_{k_n(r)})\|_{L^{4q}(\Omega)}\Bigr)\,dr\nonumber\\
 \le&C(t-s)^{1+\alpha H}
       +C\bigl((t-s)^{H\wedge1}+n^{-(H\wedge1)}\bigr)(t-s)^H\notag\\
 &\quad+C\int_s^t\bigl((r-s)^{-(1-\alpha)H}+(r-s)^{(H\wedge1)-1}\bigr)\notag\\
 &\qquad\qquad\times\|U_{k_n(r)}^n-\E^sU_{k_n(r)}^n
       -\sigma(U_{k_n(s)}^n)(B_{k_n(r)}-\E^sB_{k_n(r)})\|_{L^{4q}(\Omega)}\,dr.
\label{eq:smooth-remainder-linear}
\end{align}
We have applied \eqref{eq:innovation-moment} in getting the last inequality.
Next, we prove by induction on the integer $j\ge0$ that, for every $q\ge2$, there exists a constant $C_j(q)>0$ such that, for all $n\ge1$ and $0\le s<t\le1$,
\begin{equation}\label{eq:smooth-remainder-iteration}
\begin{aligned}
 &\|U_t^n-\E^sU_t^n-\sigma(U_{k_n(s)}^n)(B_t-\E^sB_t)\|_{L^q(\Omega)}\\
 &\le C_j(q)\Bigl((t-s)^{1+\alpha H}
       +\bigl((t-s)^{H\wedge1}+n^{-(H\wedge1)}\bigr)(t-s)^H
       +(t-s)^{(H\wedge1)+\frac{j}{2}}\Bigr).
\end{aligned}
\end{equation}
First for $j=0$, by \cref{eq:conditional-centering}, \cref{holder-x-b} and \cref{eq:innovation-moment}, we have
\begin{align}\label{eq:smooth-remainder-initial}
 &\|U_t^n-\E^sU_t^n-\sigma(U_{k_n(s)}^n)(B_t-\E^sB_t)\|_{L^q(\Omega)}
 \nonumber\\&\le 2\|U_t^n-U_s^n\|_{L^q(\Omega)}+\|\sigma\|_\infty\|B_t-\E^sB_t\|_{L^q(\Omega)}
       \le C(t-s)^{H\wedge1}.
\end{align}
Thus \cref{eq:smooth-remainder-iteration} holds for $j=0$.
Fix an integer $j\ge0$ and assume that \cref{eq:smooth-remainder-iteration} holds for every $q\ge2$. Substituting \cref{eq:smooth-remainder-iteration} into \cref{eq:smooth-remainder-linear}, using $(1-\alpha)H<\frac{1}{2}<H\wedge1$, we have
\begin{align*}
 \|U_t^n&-\E^sU_t^n-\sigma(U_{k_n(s)}^n)(B_t-\E^sB_t)\|_{L^q(\Omega)}\\
 \le&C(t-s)^{1+\alpha H}
       +C\big((t-s)^{H\wedge1}+n^{-(H\wedge1)}\big)(t-s)^H\\
 &\quad+CC_j(4q)\int_s^t\big((r-s)^{-(1-\alpha)H}+(r-s)^{(H\wedge1)-1}\big)\\
 &\qquad\qquad\qquad\Big(
       (r-s)^{1+\alpha H}+\big((r-s)^{H\wedge1}+n^{-(H\wedge1)}\big)(r-s)^H
       +(r-s)^{(H\wedge1)+\frac{j}{2}}\Big)\,dr\\
 \le&C(t-s)^{1+\alpha H}
       +C\big((t-s)^{H\wedge1}+n^{-(H\wedge1)}\big)(t-s)^H\\
 &\quad+CC_j(4q)\big((t-s)^{1-(1-\alpha)H}+(t-s)^{H\wedge1}\big)\Big(
       (t-s)^{1+\alpha H}\\
 &\qquad+\big((t-s)^{H\wedge1}+n^{-(H\wedge1)}\big)(t-s)^H
       +(t-s)^{(H\wedge1)+\frac{j}{2}}\Big)\\
 \le&C_{j+1}(q)\Big((t-s)^{1+\alpha H}
       +\big((t-s)^{H\wedge1}+n^{-(H\wedge1)}\big)(t-s)^H
       +(t-s)^{(H\wedge1)+\frac{j+1}{2}}\Big).
\end{align*}
Thus \cref{eq:smooth-remainder-iteration} holds for $j+1$, which completes the induction. Taking an integer $j\ge2H$ in \cref{eq:smooth-remainder-iteration} gives \cref{eq:remainder}. 

For \cref{eq:smooth-centered-increments}, by the definition in \eqref{def:cU}, we have
\begin{align*}
    \cU_{s,t}^n-\mE^sU_t^n=\sigma(U^n_{k_n(s)})(B_t-\mE^sB_t).
\end{align*}
This identity, together with the triangle inequality and \eqref{eq:innovation-moment}, yields
\begin{align*}
 \|U_t^n-\E^sU_t^n\|_{L^q(\Omega)}
 \le&\|\sigma\|_\infty\|B_t-\E^sB_t\|_{L^q(\Omega)}
       +\|U_t^n-\cU^n_{s,t}
       \|_{L^q(\Omega)}\\
 \le&C(t-s)^{1+\alpha H}
       +C\bigl(1+(t-s)^{H\wedge1}+n^{-(H\wedge1)}\bigr)(t-s)^H
       \le C(t-s)^H.
\end{align*}
\end{proof}
\begin{lemma}\label{lem:conditional-mesh-reduction}
Let $q\ge2$ and $0\le s\le u<t\le1$ with $k_n(t)-u\ge\frac{1}{n}$. Then we have
\begin{equation}\label{eq:conditional-mesh-reduction}
\begin{aligned}
 \Bigl\|&\E^u\bigl[U_t^n-U_{k_n(t)}^n-(t-k_n(t))b(U_{k_n(t)}^n)
       -\sigma(U_{k_n(s)}^n)(B_t-B_{k_n(t)})\bigr]\Bigr\|_{L^q(\Omega)}\\
 \le&C(t-k_n(t))(k_n(t)-s)^{H\wedge1}(k_n(t)-u)^{(H\wedge1)-1},
\end{aligned}
\end{equation}
with $C=C(H,\allowbreak q,\allowbreak d,\allowbreak d_0,\allowbreak\|b\|_\infty,\allowbreak\|\sigma\|_{C_b^3(\mR^d)})$.
\end{lemma}
\begin{proof}
We can write 
\begin{align}\label{eq:conditional-mesh-expansion}
\mE^u &\big(U_t^n-U_{k_n(t)}^n-(t-k_n(t))b(U_{k_n(t)}^n)
       -\sigma(U_{k_n(s)}^n)(B_t-B_{k_n(t)})\big)\notag\\
 =&\mE^u\big((\sigma(U_{k_n(t)}^n)-\sigma(U_{k_n(s)}^n))(B_t-B_{k_n(t)})\big) +\iota\mE^u\int_{k_n(t)}^t\nabla\sigma(U_{k_n(t)}^n)
       [\sigma(U_{k_n(t)}^n)(B_v-B_{k_n(t)})]\,dB_v
        \notag     \\=&(\sigma(U_u^n)-\sigma(U_{k_n(s)}^n))\E^u(B_t-B_{k_n(t)}) +\E^u[(\sigma(U_{k_n(t)}^n)-\sigma(U_u^n))(B_t-B_{k_n(t)})]\notag\\&+\iota\mE^u\int_{k_n(t)}^t\nabla\sigma(U_{k_n(t)}^n)
       [\sigma(U_{k_n(t)}^n)(B_v-B_{k_n(t)})]\,dB_v
  \notag     \\=:&\cI_1(u)+\cI_2(u)+\cI_3(u).
\end{align}
By H\"older's inequality, \cref{holder-x-b} and \cref{eq:A1-prediction}, we have
\begin{align}
\|\cI_1(u)\|_{L^q(\Omega)}&\le\|\nabla\sigma\|_\infty\|U_u^n-U_{k_n(s)}^n\|_{L^{2q}(\Omega)}
 \|\E^u(B_t-B_{k_n(t)})\|_{L^{2q}(\Omega)}\notag\\
 &\le C(t-k_n(t))(u-k_n(s))^{H\wedge1}(k_n(t)-u)^{(H\wedge1)-1}\nonumber\\
 &\le C(t-k_n(t))(k_n(t)-s)^{H\wedge1}(k_n(t)-u)^{(H\wedge1)-1}\label{eq:conditional-mesh-product-first}
\end{align}
since $u-k_n(s)\le u-s+\frac1n\le k_n(t)-s$.

For $\cI_2$, 
 let $w=\frac{v+k_n(t)}2$ for $u\le v<k_n(t)$. Then
\begin{equation}\label{eq:conditional-mesh-midpoint}
 k_n(t)-v=2(k_n(t)-w),\qquad u\le w<k_n(t).
\end{equation}
By \cref{eq:conditional-contraction}, H\"older's inequality, \cref{holder-x-b} and \cref{eq:A1-prediction}, we have
\begingroup
\thickmuskip=2mu
\medmuskip=3mu
\begin{align}
&\|\cI_2(v)\|_{L^q(\Omega)}\nonumber\\ &=\big\|\E^v[(\sigma(U_w^n)-\sigma(U_v^n))
       \E^w(B_t-B_{k_n(t)})] +\E^v\E^w[(\sigma(U_{k_n(t)}^n)-\sigma(U_w^n))
       (B_t-B_{k_n(t)})]\big\|_{L^q{(\Omega)}}\notag\\
 &\le \|\sigma(U_w^n)-\sigma(U_v^n)\|_{L^{2q}{(\Omega)}}
       \|\E^w(B_t-B_{k_n(t)})\|_{L^{2q}(\Omega)}+\|\cI_2(w)\|_{L^q(\Omega)}\nonumber\\
 &\le C(t-k_n(t))(w-v)^{H\wedge1}(k_n(t)-w)^{(H\wedge1)-1}+\|\cI_2(w)\|_{L^q(\Omega)}\notag\\&=C2^{1-2(H\wedge1)}(t-k_n(t))(k_n(t)-v)^{2(H\wedge1)-1}+\|\cI_2(w)\|_{L^q(\Omega)}.
\label{eq:conditional-mesh-telescope}
\end{align}
\endgroup
Therefore
\begin{equation*}
 \sup_{u\le v<k_n(t)}
 \frac{\|\cI_2(v)\|_{L^q(\Omega)}}{(k_n(t)-v)^{2(H\wedge1)-1}}
 \le C(t-k_n(t))
 +2^{1-2(H\wedge1)}
 \sup_{u\le v<k_n(t)}
 \frac{\|\cI_2(v)\|_{L^q(\Omega)}}{(k_n(t)-v)^{2(H\wedge1)-1}}.
\end{equation*}
By \cref{holder-x-b} and \cref{eq:B-increment}, we have $\sup_{u\le v<k_n(t)}\frac{\|\cI_2(v)\|_{L^q(\Omega)}}{(k_n(t)-v)^{2(H\wedge1)-1}}<\infty$.
Since $2^{1-2(H\wedge1)}<1$, we obtain
\begin{align*}
\|\cI_2(u)\|_{L^q(\Omega)}\le C(t-k_n(t))(k_n(t)-u)^{2(H\wedge1)-1}
 \le C(t-k_n(t))(k_n(t)-s)^{H\wedge1}(k_n(t)-u)^{(H\wedge1)-1}.
\end{align*}
By \cref{eq:conditional-contraction} 
and \cref{eq:double-local}, using $t-k_n(t)\le\frac{1}{n}\le k_n(t)-u\le k_n(t)-s$, we have
\begin{align*}
  \|\cI_3(u)\|_{L^q(\Omega)}\le C  (t-k_n(t))^{2(H\wedge1)}.
\end{align*}
In the end we get
\begin{align*}
 \Bigl\|&\E^u\bigl[U_t^n-U_{k_n(t)}^n-(t-k_n(t))b(U_{k_n(t)}^n)
       -\sigma(U_{k_n(s)}^n)(B_t-B_{k_n(t)})\bigr]\Bigr\|_{L^q(\Omega)}\\
 \le&
    C(t-k_n(t))(k_n(t)-s)^{H\wedge1}(k_n(t)-u)^{(H\wedge1)-1}   +C(t-k_n(t))^{2(H\wedge1)}\\
 \le&C(t-k_n(t))(k_n(t)-s)^{H\wedge1}(k_n(t)-u)^{(H\wedge1)-1}.
\end{align*}
\end{proof}

\begin{lemma}\label{lem:conditional-increment}
Let 
$q\ge2$ and $0\le s\le u<t\le1$ with $k_n(t)-u\ge\frac{1}{n}$. Then
\begin{align}\label{eq:conditional-frozen-mesh-increment}
 &\|\E^s(U_t^n-U_{k_n(t)}^n)
       +\sigma(U_{k_n(s)}^n)(\E^u-\E^s)(B_t-B_{k_n(t)})\|_{L^q(\Omega)}
 \le C(t-k_n(t))(k_n(t)-u)^{(H\wedge1)-1},
\end{align}
with $C=C(H,\allowbreak q,\allowbreak d,\allowbreak d_0,\allowbreak\|b\|_\infty,\allowbreak\|\sigma\|_{C_b^3(\mR^d)})$, and
\begin{align}
\|( &\E^s-\E^u)[U_t^n-U_{k_n(t)}^n
       -\sigma(U_{k_n(s)}^n)(B_t-B_{k_n(t)})]\|_{L^q(\Omega)}\nonumber\\
 \le& C(t-k_n(t))[(k_n(t)-s)^{\alpha H}
       +(k_n(t)-s)^{H\wedge1}(k_n(t)-u)^{(H\wedge1)-1}],\label{eq:conditional-mesh-remainder}
\end{align}
with $C=C(\alpha,\allowbreak H,\allowbreak q,\allowbreak d,\allowbreak d_0,\allowbreak\|b\|_{C^\alpha(\mR^d)},\allowbreak\|\sigma\|_{C_b^3(\mR^d)})$.
Moreover, for $a\in[0,1]$ with $na\in\mathbb Z$, $a-u\ge\frac{1}{n}$ and $a\le t\le(a+\frac{1}{n})\wedge1$, we have
\begin{equation}\label{eq:conditional-mesh-increment}
 \|\E^u(U_t^n-U_a^n)\|_{L^q(\Omega)}
 \le C(t-a)(a-u)^{(H\wedge1)-1},
\end{equation}
with $C=C(H,\allowbreak q,\allowbreak d,\allowbreak d_0,\allowbreak\|b\|_\infty,\allowbreak\|\sigma\|_{C_b^3(\mR^d)})$.
\end{lemma}
\begin{proof}
For \cref{eq:conditional-frozen-mesh-increment}, by \cref{eq:conditional-contraction}, \cref{eq:A1-prediction} and \cref{lem:conditional-mesh-reduction}, we have
\begin{align*}
 &\|\E^s(U_t^n-U_{k_n(t)}^n)
       +\sigma(U_{k_n(s)}^n)(\E^u-\E^s)(B_t-B_{k_n(t)})\|_{L^q (\Omega)}\\
 =&\|(t-k_n(t))\E^sb(U_{k_n(t)}^n)+\sigma(U_{k_n(s)}^n)\E^u(B_t-B_{k_n(t)})\\
 &\qquad+\E^s\E^u[U_t^n-U_{k_n(t)}^n-(t-k_n(t))b(U_{k_n(t)}^n)
       -\sigma(U_{k_n(s)}^n)(B_t-B_{k_n(t)})]\|_{L^q(\Omega)}\\
 \le&(t-k_n(t))\|b\|_\infty
       +\|\sigma\|_\infty\|\E^u(B_t-B_{k_n(t)})\|_{L^q(\Omega)}\\
 &+\|\E^u[U_t^n-U_{k_n(t)}^n-(t-k_n(t))b(U_{k_n(t)}^n)
       -\sigma(U_{k_n(s)}^n)(B_t-B_{k_n(t)})]\|_{L^q(\Omega)}\\
 \le&C(t-k_n(t))\big(1+(k_n(t)-u)^{(H\wedge1)-1}
       +(k_n(t)-s)^{H\wedge1}(k_n(t)-u)^{(H\wedge1)-1}\big)\\
 \le&C(t-k_n(t))(k_n(t)-u)^{(H\wedge1)-1}.
\end{align*}
For \cref{eq:conditional-mesh-remainder}, by \cref{eq:conditional-contraction}, \cref{eq:smooth-centered-increments} and \cref{lem:conditional-mesh-reduction}, we have
\begin{align*}
\|( &\E^s-\E^u)[U_t^n-U_{k_n(t)}^n
       -\sigma(U_{k_n(s)}^n)(B_t-B_{k_n(t)})]\|_{L^q(\Omega)}\\
 =&\|(\E^s-\E^u)[(t-k_n(t))\big(b(U_{k_n(t)}^n)-b(\E^sU_{k_n(t)}^n)\big)\\
 &\qquad+U_t^n-U_{k_n(t)}^n-(t-k_n(t))b(U_{k_n(t)}^n)
       -\sigma(U_{k_n(s)}^n)(B_t-B_{k_n(t)})]\|_{L^q(\Omega)}\\
 \le&2(t-k_n(t))\|b(U_{k_n(t)}^n)-b(\E^sU_{k_n(t)}^n)\|_{L^q(\Omega)}\\
 &+2\|\E^u\bigl[U_t^n-U_{k_n(t)}^n-(t-k_n(t))b(U_{k_n(t)}^n)
       -\sigma(U_{k_n(s)}^n)(B_t-B_{k_n(t)})\bigr]\|_{L^q(\Omega)}\\
 \le&C(t-k_n(t))[(k_n(t)-s)^{\alpha H}
       +(k_n(t)-s)^{H\wedge1}(k_n(t)-u)^{(H\wedge1)-1}].
\end{align*}
Finally, if $a\le t<a+\frac{1}{n}$, by \cref{eq:conditional-frozen-mesh-increment}, we have
\begin{align*}
 \|\E^u(U_t^n-U_a^n)\|_{L^q (\Omega)}
 =&\|\E^u(U_t^n-U_{k_n(t)}^n)\|_{L^q(\Omega)}
 \le C(t-a)(a-u)^{(H\wedge1)-1}.
\end{align*}
If $t=a+\frac{1}{n}\le1$, we have
\begin{align*}
 \|\E^u(U_t^n-U_a^n)\|_{L^q(\Omega)}
 =&\lim_{r\uparrow t}\|\E^u(U_r^n-U_a^n)\|_{L^q(\Omega)} 
 \le C(t-a)(a-u)^{(H\wedge1)-1}.
\end{align*}
Thus \cref{eq:conditional-mesh-increment} holds.
\end{proof}



%

\begin{lemma}\label{lem:Milstein-remainder}
Let $q\ge2$ 
and let $Y^n$ satisfy \cref{eq:Mil-fSDE-1}. For $0\le s\le r\le1$, define
\begin{equation*}
 R_{s,r} =\sigma(Y_r^n)-\sigma(Y_s^n) -\nabla\sigma(Y_s^n)[Y_r^n-Y_s^n]-\frac{1}{2}\nabla^2\sigma(Y_s^n)[\sigma(Y_s^n)(B_r-B_s),\sigma(Y_s^n)(B_r-B_s)].
\end{equation*}
Then for $0\le s<1$ with $ns\in\mathbb Z$, we have
\begin{align}\label{eq:S4-remainder-holder}
 \big\|[R_{s,\cdot}]_{C^\rho([s,s+\frac{1}{n}])}\big\|_{L^q(\Omega)}
 \le Cn^{-1}
\end{align}
with $C=C(H,\allowbreak\rho,\allowbreak q,\allowbreak d,\allowbreak d_0,\allowbreak\|b\|_\infty,\allowbreak\|\sigma\|_{C_b^3(\mR^d)})$.
\end{lemma}
\begin{proof}
For $0\le s\le r\le1$, by  Taylor's formula, we have
\begin{align} R_{s,r}
 =&\int_0^1(1-\theta)\nabla^2\sigma(Y_s^n+\theta(Y_r^n-Y_s^n))
       [Y_r^n-Y_s^n,Y_r^n-Y_s^n]\,d\theta\notag\\
 &\quad-\frac{1}{2}\nabla^2\sigma(Y_s^n)
       [\sigma(Y_s^n)(B_r-B_s),\sigma(Y_s^n)(B_r-B_s)]\notag\\
 =&\int_0^1(1-\theta)\bigl(\nabla^2\sigma(Y_s^n+\theta(Y_r^n-Y_s^n))-\nabla^2\sigma(Y_s^n)\bigr)
       [Y_r^n-Y_s^n,Y_r^n-Y_s^n]\,d\theta\nonumber\\
 &\quad+\frac{1}{2}\nabla^2\sigma(Y_s^n)[Y_r^n-Y_s^n,Y_r^n-Y_s^n] -\frac{1}{2}\nabla^2\sigma(Y_s^n)
       [\sigma(Y_s^n)(B_r-B_s),\sigma(Y_s^n)(B_r-B_s)]\notag\\
 =&\int_0^1(1-\theta)\bigl(\nabla^2\sigma(Y_s^n+\theta(Y_r^n-Y_s^n))-\nabla^2\sigma(Y_s^n)\bigr)
       [Y_r^n-Y_s^n,Y_r^n-Y_s^n]\,d\theta\notag\\
 &\quad+\frac{1}{2}\nabla^2\sigma(Y_s^n)
       [Y_r^n-Y_s^n-\sigma(Y_s^n)(B_r-B_s),Y_r^n-Y_s^n+\sigma(Y_s^n)(B_r-B_s)].\label{eq:S4-remainder-taylor}
\end{align}
For $0\le s<1$ with $ns\in\mathbb Z$, by \eqref{eq:holder-product-zero} and H\"older's inequality, we have
\begin{align}
\|[R_{s,\cdot}]_{C^\rho([s,s+\frac{1}{n}])}\|_{L^q(\Omega)}
\le& Cn^{-2\rho}\big\|[Y^n]_{C^\rho([s,s+\frac{1}{n}])}\big\|_{L^{3q}(\Omega)}^2  \notag\\&\int_0^1(1-\theta)
       \|[\nabla^2\sigma(Y_s^n+\theta(Y_\cdot^n-Y_s^n))-\nabla^2\sigma(Y_s^n)]_{C^\rho([s,s+\frac{1}{n}])}\|_{L^{3q}(\Omega)}\,d\theta\nonumber\\
 &+Cn^{-\rho}\|[Y_\cdot^n-Y_s^n-\sigma(Y_s^n)(B_\cdot-B_s)]_{C^\rho([s,s+\frac{1}{n}])}\|_{L^{2q}(\Omega)}\nonumber\\
 &\quad\|[Y_\cdot^n-Y_s^n+\sigma(Y_s^n)(B_\cdot-B_s)]_{C^\rho([s,s+\frac{1}{n}])}\|_{L^{2q}(\Omega)}.\label{eq:S4-remainder-path-input}
\end{align}
For the first term in \cref{eq:S4-remainder-path-input} and $0\le\theta\le1$, we have
\begin{align*}
 &\|[\nabla^2\sigma(Y_s^n+\theta(Y_\cdot^n-Y_s^n))-\nabla^2\sigma(Y_s^n)]_{C^\rho([s,s+\frac{1}{n}])}\|_{L^{3q}(\Omega)}
 \le \theta\|\nabla^3\sigma\|_\infty
       \|[Y^n]_{C^\rho([s,s+\frac{1}{n}])}\|_{L^{3q}(\Omega)}.
\end{align*}
For the second term in \cref{eq:S4-remainder-path-input}, by \cref{eq:Mil-fSDE-1}, for $s\le r\le s+\frac{1}{n}$, 
\begin{align*}
 Y_r^n-Y_s^n-\sigma(Y_s^n)(B_r-B_s)
 =&(r-s)b(Y_s^n)
       +\int_s^r\nabla\sigma(Y_s^n)[\sigma(Y_s^n)(B_u-B_s)]\,dB_u.
\end{align*}
By  \cref{eq:double-path-cell} and \cref{eq:B-local-holder}, we have
\begin{align*}
 &\big\|[Y_\cdot^n-Y_s^n-\sigma(Y_s^n)(B_\cdot-B_s)]_{C^\rho([s,s+\frac{1}{n}])}\big\|_{L^{2q}(\Omega)}
\nonumber \\&\le \|b\|_\infty n^{\rho-1}
       +C\|\nabla\sigma\|_\infty\|\sigma\|_\infty n^{-\rho}
       \big\|[B]_{C^\rho([s,s+\frac{1}{n}])}\big\|_{L^{4q}(\Omega)}^2
 \le Cn^{\rho-1}.
\end{align*}
Meanwhile 
since $\rho<1$ clearly we have
\begin{align*}
& \big\|[Y_\cdot^n-Y_s^n+\sigma(Y_s^n)(B_\cdot-B_s)]_{C^\rho([s,s+\frac{1}{n}])}\big\|_{L^{2q}(\Omega)}
 \le C.
\end{align*}
Plugging above terms into \eqref{eq:S4-remainder-path-input} and   using \cref{C-rho}, we obtain \cref{eq:S4-remainder-holder}. 
\end{proof}

\section{Strong convergence}\label{sec:5}
For $0\le s\le t\le1$, denote
 \begin{align}\label{eq:error-terms}
 S^1_{s,t}=\int_s^t\bigl(b(X_r)-b(U_r^n)\bigr)\,dr,
 S^2_{s,t}=\int_s^t\bigl(b(U_r^n)-b(U_{k_n(r)}^n)\bigr)\,dr,
 S^3_{s,t}=\int_s^t\bigl(\sigma(X_r)-\sigma(U_r^n)\bigr)\,dB_r,
 \end{align}
and
\begin{equation}\label{eq:numerical-diffusion-residual}
 S^4_{s,t}=\int_s^t\Bigl(\sigma(U_r^n)-\sigma(U_{k_n(r)}^n)
       -\iota \nabla\sigma(U_{k_n(r)}^n)\bigl[\sigma(U_{k_n(r)}^n)(B_r-B_{k_n(r)})\bigr]\Bigr)\,dB_r.
\end{equation}
By \cref{eq:fSDE} and \cref{eq:numerical-scheme}, we have
\begin{equation}\label{us:error-identity}
 (X_t-X_s)-(U_t^n-U_s^n)=S^1_{s,t}+S^2_{s,t}+S^3_{s,t}+S^4_{s,t}\quad\text{a.s.}
\end{equation}
In the following subsections we estimate these four terms individually. The main and common tool for $S^1$ and $S^2$ is the stochastic sewing lemma \cref{lem:sewing-2}. We use $s_1,\ldots,s_6$ as defined in \cref{eq:points} in the following proofs. 

\subsection{Estimate of \texorpdfstring{$S^1$}{S1}}
\label{sec:5.1}

\begin{proposition}\label{lem:S1}
Let $q_0\ge2$. There exist $c_1,c_2>0$ such that, for every $q_0\le p_1<p_2\le q_0+1$, $L\ge1$ and $0\le S<T\le1$ with $T-S\le c_0L^{-\frac{1}{\rho}}$, we have
\begin{align}\label{us:drift-target}
 \big[S^1_{0,\cdot}\big]_{C^{\frac{1}{2}}([S,T];L^{p_1}(\Omega))}
 \le& C(T-S)^{\frac{1}{2}-(1-\alpha)H}\big(\|X_S-U_S^n\|_{L^{p_1}(\Omega)}
       +(T-S)^{\frac{1}{2}}[X-U^n]_{C^{\frac{1}{2}}([S,T];L^{p_1}(\Omega))}\big)\nonumber\\
 &\quad+C(p_2-p_1)^{-c_1}e^{-c_2(p_2-p_1)L^2}
       \|X-U^n\|_{C^{\frac{1}{2}}([0,1];L^{p_2}(\Omega))}
\end{align}
with $C,c_1,c_2>0$ depending only on $\alpha,\allowbreak H,\allowbreak\rho,\allowbreak q_0,\allowbreak d,\allowbreak d_0,\allowbreak\lambda,\allowbreak\|b\|_{C^\alpha(\mR^d)},\allowbreak\|\sigma\|_{C_b^3(\mR^d)}$.
\end{proposition}
\begin{proof}
We apply \cref{lem:sewing-2}(i). Recall the definition of $\cX$ from \cref{sec:aprior}. For $0\le S<T\le1$ with $T-S\le c_0L^{-\frac{1}{\rho}}$, set $\cA_t=S^1_{S,t}$ for $S\le t\le T$.
Let $(s,t)\in[S,T]^2_1$ and define
\begin{align*}
 A_{s,t} =&{}\E^{s_1}\int_s^t b\big(\E^{s_1}X_r+\sigma(X_{s_1})(B_r-\E^{s_1}B_r)\big)\,dr -\E^{s_1}\int_s^t b\big(\E^{s_1}U_r^n+\sigma(X_{s_1})(B_r-\E^{s_1}B_r)\big)\,dr
 .
\end{align*}
Let's start with verifying \eqref{sew:A}. By \cref{eq:EYBt}, we have
\begin{align}\label{us:A-gradient}
 A_{s,t}
 =&\int_s^t\big[
       P_{\cQ(\sigma(X_{s_1}),r-s_1)}b(\E^{s_1}X_r)
       -P_{\cQ(\sigma(X_{s_1}),r-s_1)}b(\E^{s_1}U_r^n)\big]\,dr.
\end{align}
Applying \cref{eq:2-point} with taking $\Gamma_1=\sigma(X_{s_1})$, $\ell=\theta_1=\theta_2=r-s_1$, $x_1=\E^{s_1}X_r$ and $x_2=\E^{s_1}U_r^n$ and \cref{eq:conditional-contraction} gives
\begin{align*}
 \|A_{s,t}\|_{L^{p_1}(\Omega)}
 \le& C\int_s^t(r-s_1)^{-(1-\alpha)H}
       \big\|\E^{s_1}(X_r-U_r^n)\big\|_{L^{p_1}(\Omega)}\,dr\nonumber\\
 \le& C\|X-U^n\|_{C^0([S,T];L^{p_1}(\Omega))}(t-s)^{1-(1-\alpha)H}.
\end{align*}
Thus \cref{sew:A} holds with $\varepsilon_1=\frac{1}{2}-(1-\alpha)H>0$ and $C_1=C\|X-U^n\|_{C^0([S,T];L^{p_1})}$.

Next we verify \cref{sew:deltaA}.
For $(s,u,t)\in\overline{[S,T]}^3_1$, by \cref{eq:EYBt}, we have
\begin{align}
 \E^{s_1}\delta A_{s,u,t} 
 =&\E^{s_1}\int_{s_4}^{s_5}\Big(P_{\cQ(\sigma(X_{s_1}),r-s_3)} b(\E^{s_1}X_r+\sigma(X_{s_1})(\E^{s_3}B_r-\E^{s_1}B_r))\notag\\
 &\quad\qquad\quad-P_{\cQ(\sigma(X_{s_1}),r-s_3)} b(\E^{s_1}U_r^n+\sigma(X_{s_1})(\E^{s_3}B_r-\E^{s_1}B_r))\notag\\
 &\quad\qquad\quad-P_{\cQ(\sigma(X_{s_3}),r-s_3)} b(\E^{s_3}X_r) +P_{\cQ(\sigma(X_{s_3}),r-s_3)} b(\E^{s_3}U_r^n)\Big)\,dr\notag\\
 &+\E^{s_1}\int_{s_5}^{s_6}\Big( P_{\cQ(\sigma(X_{s_1}),r-s_2)} b(\E^{s_1}X_r+\sigma(X_{s_1})(\E^{s_2}B_r-\E^{s_1}B_r))\notag\\
 &\quad\qquad\quad-P_{\cQ(\sigma(X_{s_1}),r-s_2)} b(\E^{s_1}U_r^n+\sigma(X_{s_1})(\E^{s_2}B_r-\E^{s_1}B_r))\notag\\
 &\quad\qquad\quad-P_{\cQ(\sigma(X_{s_2}),r-s_2)} b(\E^{s_2}X_r) +P_{\cQ(\sigma(X_{s_2}),r-s_2)} b(\E^{s_2}U_r^n)\Big)\,dr \eqqcolon I_1+I_2.\label{us:conditional-defect}
\end{align}
The two terms are treated in exactly the same way, so we only detail $I_1$. Let
\begin{equation*}
 \chi:=\{[\E^{s_1}B]_{C^\rho([s_1,t])}\le L\}\in\cF_{s_1}.
\end{equation*}
Then we can write
\begin{align*}
    I_1=I_1\bone_{\chi}+I_1\bone_{\chi^c}=:II_1+II_2.
\end{align*}
For $II_1$, by \cref{eq:4-point} with taking $\ell=t-s$, $\theta_1=\theta_2=r-s_3$, $\Gamma_1=\sigma(X_{s_1})$, $\Gamma_2=\sigma(X_{s_3})$ and
\begin{align*}
 x_1=\E^{s_1}X_r+\sigma(X_{s_1})(\E^{s_3}-\E^{s_1})B_r,&\qquad
 x_2=\E^{s_1}U_r^n+\sigma(X_{s_1})(\E^{s_3}-\E^{s_1})B_r,\\
 x_3=\E^{s_3}X_r,& \qquad x_4=\E^{s_3}U_r^n,
\end{align*}
we have
\begin{align*}
 |II_1|
 \le& C(t-s)^{-(1-\alpha)H}\bone_{\chi}
       \E^{s_1}\int_{s_4}^{s_5}\big(|\E^{s_1}(X_r-U_r^n)|\nonumber\\
 &\quad\times\big[(t-s)^{-H}
       \big|\E^{s_1}X_r+\sigma(X_{s_1})(\E^{s_3}-\E^{s_1})B_r-\E^{s_3}X_r\big|+|\sigma(X_{s_1})-\sigma(X_{s_3})|\big]
   \nonumber   \\
 &\quad +|(\E^{s_1}-\E^{s_3})(X_r-U_r^n)|\big)\,dr\quad\text{a.s.}
\end{align*}
 \cref{eq:conditional-contraction} implies
\begin{align}
 \|II_1\|_{L^{p_1}(\Omega)}
 \le& C(t-s)^{-(1-\alpha)H}\int_{s_4}^{s_5}\big\|
      \bone_{\chi}|\E^{s_1}(X_r-U_r^n)|\notag\\
 &\qquad\times\big[(t-s)^{-H}\E^{s_1}
       \big|\E^{s_1}X_r+\sigma(X_{s_1})(\E^{s_3}-\E^{s_1})B_r-\E^{s_3}X_r\big|\notag\\
 &\qquad\quad+\E^{s_1}|\sigma(X_{s_1})-\sigma(X_{s_3})|\big]\big\|_{L^{p_1}(\Omega)}\,dr\notag\\
 &\quad+C(t-s)^{-(1-\alpha)H}\int_{s_4}^{s_5}
       \|(\E^{s_1}-\E^{s_3})(X_r-U_r^n)\|_{L^{p_1}(\Omega)}\,dr.
\label{us:II1-input}
\end{align}
By \cref{eq:X-conditional-remainder} and \cref{eq:X-conditional-path}, we have 
\begin{align}
\bone_{\chi} & \big[
       (t-s)^{-H}\E^{s_1}\bigl|\E^{s_1}X_r+\sigma(X_{s_1})(\E^{s_3}-\E^{s_1})B_r-\E^{s_3}X_r\bigr|+\E^{s_1}|\sigma(X_{s_1})-\sigma(X_{s_3})|\big]\notag\\
 \le&
  \bone_{\chi}\big[
       (t-s)^{-H}\E^{s_1}|X_r-\E^{s_1}X_r-\sigma(X_{s_1})(B_r-\E^{s_1}B_r)|+\|\nabla\sigma\|_\infty(s_3-s_1)^\rho
       \E^{s_1}[X]_{C^\rho([s_1,t])}\big]\notag\\
 \le& C
       \big[(t-s)^{-H}\big((t-s_1)^{1+\alpha H}+L(t-s_1)^{H+\rho}\big)
       +L(s_3-s_1)^\rho\big]\notag\\
 \le& C
       \big((t-s)^{1-(1-\alpha)H}+L(t-s)^\rho\big)\quad\text{a.s.}
\label{us:II1-remainder}
\end{align}
By \cref{eq:conditional-contraction}, we have
\begin{align}\label{us:II1-centered-increment}
& \|(\E^{s_1}-\E^{s_3})(X_r-U_r^n)\|_{L^{p_1}(\Omega)}
 =\|(\E^{s_1}-\E^{s_3})(X_r-U_r^n-X_{s_1}+U_{s_1}^n)\|_{L^{p_1}(\Omega)}\nonumber\\
 \le&2\|X_r-U_r^n-X_{s_1}+U_{s_1}^n\|_{L^{p_1}(\Omega)}
 \le2[X-U^n]_{C^{\frac{1}{2}}([S,T];L^{p_1}(\Omega))}(r-s_1)^{\frac{1}{2}}.
\end{align}
Plugging \cref{us:II1-remainder} and \cref{us:II1-centered-increment} into \cref{us:II1-input} and applying \cref{eq:conditional-contraction} again give us
\begin{align}
 \|II_1\|_{L^{p_1}(\Omega)}
 \le& C(t-s)^{-(1-\alpha)H}\int_{s_4}^{s_5}\Big[
       \big((t-s)^{1-(1-\alpha)H}+L(t-s)^\rho\big)\|\E^{s_1}(X_r-U_r^n)\|_{L^{p_1}(\Omega)}\notag\\
 &\qquad+[X-U^n]_{C^{\frac{1}{2}}([S,T];L^{p_1}(\Omega))}(t-s)^{\frac{1}{2}}\Big]\,dr\notag\\
 \le& C\|X-U^n\|_{C^0([S,T];L^{p_1}(\Omega))}
       \big((t-s)^{2-2(1-\alpha)H}+L(t-s)^{1+\rho-(1-\alpha)H}\big)\notag\\
 &\quad+C[X-U^n]_{C^{\frac{1}{2}}([S,T];L^{p_1}(\Omega))}(t-s)^{\frac{3}{2}-(1-\alpha)H}.\label{us:II1-estimate}
\end{align}
For $II_2$, by \cref{eq:2-point} with $\ell=\theta_1=\theta_2=r-s_3$, \cref{eq:conditional-contraction} and H\"older's inequality, we have
\begin{align}
 \|II_2\|_{L^{p_1}(\Omega)}
 \le& C\int_{s_4}^{s_5}(r-s_3)^{-(1-\alpha)H}
       \big\|\bone_{\chi^c}\big(|\E^{s_1}(X_r-U_r^n)|+|\E^{s_3}(X_r-U_r^n)|\big)\big\|_{L^{p_1}(\Omega)}\,dr\notag\\
 \le& C\mP(\chi^c)^{\frac{p_2-p_1}{p_1p_2}}\int_{s_4}^{s_5}(r-s_3)^{-(1-\alpha)H}
       \big(\|\E^{s_1}(X_r-U_r^n)\|_{L^{p_2}(\Omega)}+\|\E^{s_3}(X_r-U_r^n)\|_{L^{p_2}(\Omega)}\big)\,dr\notag\\
 \le& C\mP(\chi^c)^{\frac{p_2-p_1}{p_1p_2}}(t-s)^{1-(1-\alpha)H}
       \|X-U^n\|_{C^0([S,T];L^{p_2}(\Omega))}.\label{eq:S1-bad-input}
\end{align}
By \cref{eq:prediction-local-tail}, using $L\ge1$ and $p_1p_2\le(q_0+1)^2$, there exist $c_1,c_2>0$ such that
\begin{align}\label{us:II2-estimate}
 \|II_2\|_{L^{p_1}(\Omega)}
 \le& C(t-s)^{1-(1-\alpha)H}
       \exp\big(-\frac{2c_2(p_2-p_1)L^2}{(t-s)^{2((H\wedge1)-\rho)}}\big)
       \|X-U^n\|_{C^0([S,T];L^{p_2}(\Omega))}\nonumber\\
 \le& Ce^{-c_2(p_2-p_1)L^2}(t-s)^{1-(1-\alpha)H}
       \exp\big(-\frac{c_2(p_2-p_1)}{(t-s)^{2((H\wedge1)-\rho)}}\big)
       \|X-U^n\|_{C^0([S,T];L^{p_2}(\Omega))}\nonumber\\
 \le& C(p_2-p_1)^{-c_1}e^{-c_2(p_2-p_1)L^2}
       (t-s)^{\frac{3}{2}-(1-\alpha)H}\|X-U^n\|_{C^0([S,T];L^{p_2}(\Omega))}.
\end{align}
Combining \cref{us:II1-estimate} and \cref{us:II2-estimate} together shows
\begin{align}\label{us:I1-estimate}
 \|I_1\|_{L^{p_1}(\Omega)}
 \le& C\|X-U^n\|_{C^0([S,T];L^{p_1}(\Omega))}
       \big((t-s)^{2-2(1-\alpha)H}+L(t-s)^{1+\rho-(1-\alpha)H}\big)\nonumber\\
 &\quad+C[X-U^n]_{C^{\frac{1}{2}}([S,T];L^{p_1})}(t-s)^{\frac{3}{2}-(1-\alpha)H}\nonumber\\
 &\quad+C(p_2-p_1)^{-c_1}e^{-c_2(p_2-p_1)L^2}
       \|X-U^n\|_{C^0([S,T];L^{p_2}(\Omega))}(t-s)^{\frac{3}{2}-(1-\alpha)H}.
\end{align}
The above analysis also implies the same bound  on $I_2$.

Therefore, \cref{sew:deltaA} holds with $\varepsilon_2=\frac{1}{2}-(1-\alpha)H>0$ and
\begin{equation*}
\begin{aligned}
 C_2=&C\|X-U^n\|_{C^0([S,T];L^{p_1}(\Omega))}
       \big((T-S)^{\frac{1}{2}-(1-\alpha)H}+L(T-S)^{\rho-\frac{1}{2}}\big)
+C[X-U^n]_{C^{\frac{1}{2}}([S,T];L^{p_1}(\Omega))}\\
 &\quad+C(p_2-p_1)^{-c_1}e^{-c_2(p_2-p_1)L^2}\|X-U^n\|_{C^0([S,T];L^{p_2}(\Omega))}.
\end{aligned}
\end{equation*}

Finally, we verify \cref{sew:A-A}.
We can write
\begin{align*}
 S^1_{s,t}-A_{s,t} =&\int_s^t\big(b(X_r)-b(X_{s_1})-b(U_r^n)+b(U_{s_1}^n)\big)\,dr\\
 &-\E^{s_1}\int_s^t\big[ b\big(\E^{s_1}X_r+\sigma(X_{s_1})(B_r-\E^{s_1}B_r)\big)-b(X_{s_1})\\
 &\quad\quad\quad\quad\quad-b\big(\E^{s_1}U_r^n +\sigma(X_{s_1})(B_r-\E^{s_1}B_r)\big)+b(U_{s_1}^n)\big]\,dr.
\end{align*}
By \cref{eq:conditional-contraction}, \cref{us:X-global}, \cref{C-rho} and \cref{eq:B-local-holder}, we have
\begin{align}
 \|S^1_{s,t}-A_{s,t}\|_{L^{p_1}(\Omega)}
 \le&\|b\|_{C^\alpha(\mR^d)}\int_s^t\big(
       \|X_r-X_{s_1}\|_{L^{p_1}(\Omega)}^\alpha+\|U_r^n-U_{s_1}^n\|_{L^{p_1}(\Omega)}^\alpha\notag\\
 &\qquad\qquad\qquad+\big\|\E^{s_1}(X_r-X_{s_1})+\sigma(X_{s_1})(B_r-\E^{s_1}B_r)\big\|_{L^{p_1}(\Omega)}^\alpha\notag\\
 &\qquad\qquad\qquad+\big\|\E^{s_1}(U_r^n-U_{s_1}^n)+\sigma(X_{s_1})(B_r-\E^{s_1}B_r)\big\|_{L^{p_1}}^\alpha\big)\,dr\notag\\
 \le& C\int_s^t\big(\|X_r-X_{s_1}\|_{L^{p_1}(\Omega)}^\alpha
       +\|U_r^n-U_{s_1}^n\|_{L^{p_1}(\Omega)}^\alpha+\|B_r-B_{s_1}\|_{L^{p_1}(\Omega)}^\alpha\big)\,dr\notag\\
 \le& C\int_s^t(r-s_1)^{\alpha\rho}\,dr
 \le C(t-s)^{1+\alpha\rho}.
\label{us:identification}
\end{align}
Thus \cref{sew:A-A} holds with $\varepsilon_3=\alpha\rho>0$.

For $T-S\le c_0L^{-\frac{1}{\rho}}$, by \cref{lem:sewing-2}, we have
\begin{align*}
 \big[S^1_{0,\cdot}\big]_{C^{\frac{1}{2}}([S,T];L^{p_1}(\Omega))}
 \le& C\|X-U^n\|_{C^0([S,T];L^{p_1}(\Omega))}(T-S)^{\frac{1}{2}-(1-\alpha)H}\notag\\
 &\quad\times\big(1+(T-S)^{1-(1-\alpha)H}+L(T-S)^\rho\big)\notag\\
 &\quad+C[X-U^n]_{C^{\frac{1}{2}}([S,T];L^{p_1}(\Omega))}(T-S)^{1-(1-\alpha)H}\notag\\
 &\quad+C(p_2-p_1)^{-c_1}e^{-c_2(p_2-p_1)L^2}
       \|X-U^n\|_{C^0([S,T];L^{p_2}(\Omega))}(T-S)^{1-(1-\alpha)H}\notag\\
 \le& C(T-S)^{\frac{1}{2}-(1-\alpha)H}(\|X_S-U_S^n\|_{L^{p_1}(\Omega)}
       +(T-S)^{\frac{1}{2}}[X-U^n]_{C^{\frac{1}{2}}([S,T];L^{p_1}(\Omega))})\notag\\
 &\quad+C(p_2-p_1)^{-c_1}e^{-c_2(p_2-p_1)L^2}
       \|X-U^n\|_{C^{\frac{1}{2}}([0,1];L^{p_2}(\Omega))}.
\end{align*}
Hence  \eqref{us:drift-target} holds.
\end{proof}
\subsection{Estimate of \texorpdfstring{$S^2$}
{S2}}\label{sec:drift}
$S^2$ in the end determines the convergence rate of the drift term. We first give two estimates which are used to verify \eqref{sew:A-two-powers}. These are new compared with usual steps to apply SSL. 

\begin{lemma}\label{lem:weak-comparison}
Let $q\ge2$. Then, for $0\le s< t\le1$,%
\begin{align}\label{eq:weak-comparison}
 &\|\E^s b(U_t^n)-P_{\cQ(\sigma(U_{k_n(s)}^n),t-s)}b(\E^sU_t^n)\|_{L^q(\Omega)}
 \le C\big((t-s)^{1-(1-\alpha)H}
       +(t-s)^{H\wedge1}+n^{-(H\wedge1)}\big)(t-s)^{\alpha H}
\end{align}
with $C=C(\alpha,\allowbreak H,\allowbreak q,\allowbreak d,\allowbreak d_0,\allowbreak\lambda,\allowbreak\|b\|_{C^\alpha(\mR^d)},\allowbreak\|\sigma\|_{C_b^3(\mR^d)})$.
\end{lemma}
\begin{proof}
Set
\begin{equation}\label{eq:weak-comparison-A-definition}
 A_u=\E^sP_{\cQ(\sigma(U_{k_n(s)}^n),t-u)}b(\E^uU_t^n),
 \qquad s\le u\le t.
\end{equation}
Then we have
\begin{align*}
 &\|\E^sb(U_t^n)-P_{\cQ(\sigma(U_{k_n(s)}^n),t-s)}b(\E^sU_t^n)\|_{L^q(\Omega)}\\
 =&\|\E^sP_0b(\E^tU_t^n)-P_{\cQ(\sigma(U_{k_n(s)}^n),t-s)}b(\E^sU_t^n)\|_{L^q(\Omega)}
 =\|A_t-A_s\|_{L^q(\Omega)}.
\end{align*}
For $N\ge1$ and $s=u_0<\cdots<u_N<t$, we write
\begin{align}\label{eq:weak-comparison-reduction}
 \|A_t-A_s\|_{L^q(\Omega)}
 =&\|A_t-A_{u_N}+\sum_{j=0}^{N-1}(A_{u_{j+1}}-A_{u_j})\|_{L^q(\Omega)}
\nonumber\\& \le\|A_t-A_{u_N}\|_{L^q(\Omega)}
       +\sum_{j=0}^{N-1}\|A_{u_{j+1}}-A_{u_j}\|_{L^q(\Omega)}.
\end{align}
By \cref{eq:EYBt} and \cref{eq:conditional-contraction}, we have
\begin{align}
 \|A_t-A_{u_N}\|_{L^q(\Omega)}
 =&\|\E^sb(U_t^n)
       -\E^sP_{\cQ(\sigma(U_{k_n(s)}^n),t-u_N)}b(\E^{u_N}U_t^n)\|_{L^q(\Omega)}\notag\\
 =&\|\E^sb(U_t^n)
       -\E^s\E^{u_N} b\big(\E^{u_N}U_t^n+\sigma(U_{k_n(s)}^n)(B_t-\E^{u_N}B_t)\big)\|_{L^q(\Omega)}\notag\\
 =&\|\E^s[b(U_t^n)
       -b(\E^{u_N}U_t^n+\sigma(U_{k_n(s)}^n)(B_t-\E^{u_N}B_t))]\|_{L^q(\Omega)}\notag\\
 \le&C\|U_t^n-\E^{u_N}U_t^n-\sigma(U_{k_n(s)}^n)(B_t-\E^{u_N}B_t)\|_{L^q(\Omega)}^{\alpha}.
\label{eq:weak-comparison-endpoint-input}
\end{align}
By H\"older's inequality, \cref{eq:remainder}, \cref{holder-x-b} and \cref{eq:innovation-moment}, we have
\begin{align}
\|U_t^n &-\E^{u_N}U_t^n-\sigma(U_{k_n(s)}^n)(B_t-\E^{u_N}B_t)\|_{L^q(\Omega)}\notag\\
 \le&\|U_t^n-\E^{u_N}U_t^n-\sigma(U_{k_n(u_N)}^n)(B_t-\E^{u_N}B_t)\|_{L^q(\Omega)} \notag\\&\qquad\qquad\qquad\qquad+\|\sigma(U_{k_n(u_N)}^n)-\sigma(U_{k_n(s)}^n)\|_{L^{2q}(\Omega)}
       \|B_t-\E^{u_N}B_t\|_{L^{2q}(\Omega)}\notag\\
 \le&C(t-u_N)^{1+\alpha H}
       +C\big((t-u_N)^{H\wedge1}+n^{-(H\wedge1)}
       +(u_N-s+\frac1n)^{H\wedge1}\big)(t-u_N)^H\notag\\
 \le&C\big((t-s)^{1-(1-\alpha)H}+(t-s)^{H\wedge1}+n^{-(H\wedge1)}\big)(t-u_N)^H.
\label{eq:weak-comparison-approximation}
\end{align}
Substituting \cref{eq:weak-comparison-approximation} into \cref{eq:weak-comparison-endpoint-input}, we have
\begin{equation}\label{eq:weak-comparison-endpoint}
 \|A_t-A_{u_N}\|_{L^q(\Omega)}
 \le C\big((t-s)^{1-(1-\alpha)H}+(t-s)^{H\wedge1}+n^{-(H\wedge1)}\big)^\alpha(t-u_N)^{\alpha H}.
\end{equation}
For the second term in \cref{eq:weak-comparison-reduction}, by \cref{eq:EYBt}, we have
\begin{align*}
 A_{u_{j+1}}-A_{u_j}
 =&\E^sP_{\cQ(\sigma(U_{k_n(s)}^n),t-u_{j+1})}b(\E^{u_{j+1}}U_t^n)
       -\E^sb\bigl(\E^{u_j}U_t^n+\sigma(U_{k_n(s)}^n)(B_t-\E^{u_j}B_t)\bigr)\\
 =&\E^s\Bigl[P_{\cQ(\sigma(U_{k_n(s)}^n),t-u_{j+1})}b(\E^{u_{j+1}}U_t^n)\\
 &\qquad-P_{\cQ(\sigma(U_{k_n(s)}^n),t-u_{j+1})}
       b\bigl(\E^{u_j}U_t^n+\sigma(U_{k_n(s)}^n)(\E^{u_{j+1}}B_t-\E^{u_j}B_t)\bigr)\Bigr].
\end{align*}
By \cref{eq:2-point} with $\Gamma_1=\sigma(U_{k_n(s)}^n)$ and $\ell=\theta_1=\theta_2=t-u_{j+1}$, \cref{eq:conditional-contraction} and \cref{eq:weak-comparison-approximation} with $u_N$ replaced by $u_j$, we obtain
\begin{align}
 \|A_{u_{j+1}}-A_{u_j}\|_{L^q(\Omega)}
 \le&C(t-u_{j+1})^{-(1-\alpha)H}
       \|\E^{u_{j+1}}U_t^n-\E^{u_j}U_t^n-\sigma(U_{k_n(s)}^n)(\E^{u_{j+1}}B_t-\E^{u_j}B_t)\|_{L^q(\Omega)}\notag\\
 =&C(t-u_{j+1})^{-(1-\alpha)H}
       \|\E^{u_{j+1}}[U_t^n-\E^{u_j}U_t^n-\sigma(U_{k_n(s)}^n)(B_t-\E^{u_j}B_t)]\|_{L^q(\Omega)}\notag\\
 \le&C(t-u_{j+1})^{-(1-\alpha)H}
       \|U_t^n-\E^{u_j}U_t^n-\sigma(U_{k_n(s)}^n)(B_t-\E^{u_j}B_t)\|_{L^q(\Omega)}\notag\\
 \le&C\big((t-s)^{1-(1-\alpha)H}+(t-s)^{H\wedge1}+n^{-(H\wedge1)}\big)(t-u_{j+1})^{-(1-\alpha)H}(t-u_j)^H.
\label{eq:weak-comparison-step}
\end{align}
It implies
\begin{equation*}
 \sum_{j=0}^{N-1}\|A_{u_{j+1}}-A_{u_j}\|_{L^q(\Omega)}
 \le C\big((t-s)^{1-(1-\alpha)H}+(t-s)^{H\wedge1}+n^{-(H\wedge1)}\big)
       \sum_{j=0}^{N-1}(t-u_{j+1})^{-(1-\alpha)H}(t-u_j)^H.
\end{equation*}
Choosing $u_j=t-\frac{t-s}{2^j}$ for $j\ge0$, we then get
\begin{equation*}
 \sum_{j=0}^{N-1}(t-u_{j+1})^{-(1-\alpha)H}(t-u_j)^H
 =2^{(1-\alpha)H}(t-s)^{\alpha H}\sum_{j=0}^{N-1}2^{-j\alpha H}
 \le\frac{2^{(1-\alpha)H}}{1-2^{-\alpha H}}(t-s)^{\alpha H}.
\end{equation*}
Therefore
\begin{equation}\label{eq:weak-comparison-sum-bound}
 \sum_{j=0}^{N-1}\|A_{u_{j+1}}-A_{u_j}\|_{L^q(\Omega)}
 \le C\bigl((t-s)^{1-(1-\alpha)H}+(t-s)^{H\wedge1}+n^{-(H\wedge1)}\bigr)(t-s)^{\alpha H}.
\end{equation}
Substituting \cref{eq:weak-comparison-sum-bound} and \cref{eq:weak-comparison-endpoint} into \cref{eq:weak-comparison-reduction}, we obtain
\begin{align*}
 \|A_t-A_s\|_{L^q(\Omega)}
 \le&C\big((t-s)^{1-(1-\alpha)H}+(t-s)^{H\wedge1}+n^{-(H\wedge1)}\big)^\alpha(t-u_N)^{\alpha H}\\
 &\quad+C\big((t-s)^{1-(1-\alpha)H}+(t-s)^{H\wedge1}+n^{-(H\wedge1)}\big)(t-s)^{\alpha H}.
\end{align*}
Letting $N\to\infty$ finally gives \cref{eq:weak-comparison}.
\end{proof}
\begin{lemma}
For $(s,t)\in[0,1]^2_1$ with $t-s>\frac{12}{n}$ and for $s\le u\le v\le t$, set %
\begin{align*}
 I_{u,v}
 =&\int_u^v\big[
       P_{\cQ(\sigma(U_{k_n(s_1)}^n),r-s_1)}b(\E^{s_1}U_r^n) -P_{\cQ(\sigma(U_{k_n(s_1)}^n),k_n(r)-s_1)}b(\E^{s_1}U_{k_n(r)}^n)\big]\,dr\\
 &\quad-\frac{1}{2n}\big[
       P_{\cQ(\sigma(U_{k_n(s_1)}^n),v-s_1)}b(\E^{s_1}U_v^n) -P_{\cQ(\sigma(U_{k_n(s_1)}^n),u-s_1)}b(\E^{s_1}U_u^n)\big].
\end{align*}
Then for $q\ge2$, we have
\begin{align}\label{est:quadrature}
 \|I_{s,t}\|_{L^q(\Omega)}
 \le Cn^{-1}(t-s)^{1-(1-\alpha)H}
       +Cn^{-2}(t-s)^{\alpha(H\wedge1)-1}
\end{align}
with $C=C(\alpha,\allowbreak H,\allowbreak q,\allowbreak d,\allowbreak d_0,\allowbreak\lambda,\allowbreak\|b\|_{C^\alpha(\mR^d)},\allowbreak\|\sigma\|_{C_b^3(\mR^d)})$.
\end{lemma}
\begin{proof}
 We apply \cref{lem:mesh-gluing} for $\frac{1}{2}<H<1$.   For $nu\in\mathbb Z$ and $v=u+\frac{1}{n}$, applying \cref{eq:heat-quadrature} with $\Gamma_1=\sigma(U_{k_n(s_1)}^n)$, $\ell=t-s$, $a=s_1$ and $y_r=\E^{s_1}U_r^n$, we have
\begin{align}
 |I_{u,v}|
 \le&C(t-s)^{-(1-\alpha)H}
       \Bigl|\int_u^v\E^{s_1}(U_r^n-U_u^n)\,dr
       -\frac{v-u}{2}\E^{s_1}(U_v^n-U_u^n)\Bigr|\notag\\
 &\quad+C(t-s)^{(\alpha-2)H}\int_u^v\Bigl(
       (r-u)(t-s)^{H-1}+|\E^{s_1}(U_r^n-U_u^n)|\Bigr)^2\,dr\nonumber\\
 &\quad+\frac{C}{n}(t-s)^{(\alpha-2)H}\Bigl(
       (v-u)(t-s)^{H-1}+|\E^{s_1}(U_v^n-U_u^n)|\Bigr)^2\quad\text{a.s.}\label{eq:conditional-quadrature-path-bound}
\end{align}
Denote $M_{s_1,u,v}:=\int_u^v\E^{s_1}(U_r^n-U_u^n)\,dr
       -\frac{v-u}{2}\E^{s_1}(U_v^n-U_u^n)$. 
By \cref{eq:conditional-mesh-reduction}, 
\begin{align*} \|M_{s_1,u,v}\|_{L^q(\Omega)}
 =&\Big\|\E^{s_1}\big[\int_u^v\big(U_r^n-U_u^n-(r-u)b(U_u^n)\big)\,dr -\frac{v-u}{2}\big(U_v^n-U_u^n-(v-u)b(U_u^n)\big)\big]\Big\|_{L^q(\Omega)}\notag\\
 \le&\int_u^v\Big\|\E^{s_1}\big[U_r^n-U_u^n-(r-u)b(U_u^n)
       -\sigma(U_{k_n({s_1})}^n)(B_r-B_u)\big]\Big\|_{L^q(\Omega)}\,dr\notag\\
 &\quad+\frac{v-u}{2}\lim_{r\uparrow v}\Big\|\E^{s_1}\big[U_r^n-U_u^n-(r-u)b(U_u^n)
       -\sigma(U_{k_n({s_1})}^n)(B_r-B_u)\big]\Big\|_{L^q(\Omega)}\nonumber\\
 &\quad+\|\sigma\|_\infty\Big\|\E^{s_1}\big[\int_u^v(B_r-B_u)\,dr-\frac{v-u}{2}(B_v-B_u)\big]\Big\|_{L^q(\Omega)}\notag\\
 \le&Cn^{-2}(u-s_1)^{2(H\wedge1)-1} +C\Big\|\E^{s_1}\big[\int_u^v(B_r-B_u)\,dr-\frac{v-u}{2}(B_v-B_u)\big]\Big\|_{L^q(\Omega)}.
\end{align*}
Applying \cref{eq:prediction-second-derivative}  gives
\begin{align*} &\Big\|\E^{s_1}\big(\int_u^v(B_r-B_u)\,dr-\frac{v-u}{2}(B_v-B_u)\big)\Big\|_{L^q(\Omega)}\notag\\
 =&\Big\|\int_u^v\int_u^r(r-\gamma)\partial_\gamma^2\E^{s_1}B_\gamma\,d\gamma\,dr
       -\frac{v-u}{2}\int_u^v(v-\gamma)\partial_\gamma^2\E^{s_1}B_\gamma\,d\gamma\Big\|_{L^q(\Omega)}\notag\\
 =&\frac{1}{2}\Big\|\int_u^v(\gamma-u)(v-\gamma)\partial_\gamma^2\E^{s_1}B_\gamma\,d\gamma\Big\|_{L^q(\Omega)}
 \le\frac{1}{2}\int_u^v(\gamma-u)(v-\gamma)\|\partial_\gamma^2\E^{s_1}B_\gamma\|_{L^q(\Omega)}\,d\gamma\notag\\
 \le&C\int_u^v(\gamma-u)(v-\gamma)(\gamma-{s_1})^{(H-2)\wedge0}\,d\gamma
 \le C(v-u)^3(u-{s_1})^{(H-2)\wedge0}=Cn^{-3}(u-s_1)^{(H-2)\wedge0}.
\end{align*}
Hence 
\begin{align}\label{eq:conditional-quadrature-correction}
 \|M_{s_1,u,v}\|_{L^q(\Omega)}
 \le Cn^{-2}(u-s_1)^{2(H\wedge1)-1}+Cn^{-3}(u-s_1)^{(H-2)\wedge0}.
\end{align}
Taking $L^q$-norms in \cref{eq:conditional-quadrature-path-bound} then applying \cref{eq:conditional-mesh-increment} and \cref{eq:conditional-quadrature-correction}, using $t-s\le u-s_1\le2(t-s)$ and $v-u=\frac{1}{n}$, we have  
\begin{align}
 \|I_{u,v}\|_{L^q(\Omega)}
\le&C(t-s)^{-(1-\alpha)H}
       \|M_{s_1,u,v}\|_{L^q(\Omega)} +C(t-s)^{(\alpha-2)H}\int_u^v\big(
       (r-u)(t-s)^{H-1}\big)^2\,dr\notag\\
 &\quad+Cn^{-1}(t-s)^{(\alpha-2)H}\big(
       (v-u)(t-s)^{H-1}\big)^2\nonumber\\
 \le&C(t-s)^{-(1-\alpha)H}
       \big(n^{-2}(u-s_1)^{2H-1}+n^{-3}(u-s_1)^{H-2}\big)\notag\\
 &\quad+C(t-s)^{\alpha H-2}\big((v-u)^3+n^{-1}(v-u)^2\big)\notag\\
 \le&C\big((t-s)^{-(1-\alpha)H}+n^{-1}(t-s)^{\alpha H-2}\big)n^{-2}.
\label{eq:conditional-quadrature-taylor-bound}
\end{align}
Thus \cref{eq:mesh-gluing-complete} holds with $\eta=2$ and $C_1=C\bigl((t-s)^{-(1-\alpha)H}+n^{-1}(t-s)^{\alpha H-2}\bigr)$.
For $s\le u<v\le t$ with $v\le k_n(u)+\frac{1}{n}$, we have
\begin{align}
 \|I_{u,v}\|_{L^q(\Omega)}
 \le&\int_u^v\big\|
       P_{\cQ(\sigma(U_{k_n(s_1)}^n),r-s_1)}b(\E^{s_1}U_r^n)
       -P_{\cQ(\sigma(U_{k_n(s_1)}^n),k_n(u)-s_1)}b(\E^{s_1}U_{k_n(u)}^n)\big\|_{L^q(\Omega)}\,dr\notag\\
 &\quad+\frac{1}{2n}\big\|
       P_{\cQ(\sigma(U_{k_n(s_1)}^n),v-s_1)}b(\E^{s_1}U_v^n)
       -P_{\cQ(\sigma(U_{k_n(s_1)}^n),k_n(u)-s_1)}b(\E^{s_1}U_{k_n(u)}^n)\big\|_{L^q(\Omega)}\nonumber\\
 &\quad+\frac{1}{2n}\big\|
       P_{\cQ(\sigma(U_{k_n(s_1)}^n),u-s_1)}b(\E^{s_1}U_u^n)
       -P_{\cQ(\sigma(U_{k_n(s_1)}^n),k_n(u)-s_1)}b(\E^{s_1}U_{k_n(u)}^n)\big\|_{L^q(\Omega)}.\label{eq:conditional-quadrature-boundary-input}
\end{align}
For $k_n(u)\le r\le v$, by \cref{eq:2-point} and \cref{eq:conditional-mesh-increment}, we have
\begin{align*}
 &\Bigl\|
       P_{\cQ(\sigma(U_{k_n(s_1)}^n),r-s_1)}b(\E^{s_1}U_r^n)
       -P_{\cQ(\sigma(U_{k_n(s_1)}^n),k_n(u)-s_1)}b(\E^{s_1}U_{k_n(u)}^n)\Bigr\|_{L^q(\Omega)}\notag\\*
 \le&C(t-s)^{-(1-\alpha)H}\Bigl(
       \|\E^{s_1}(U_r^n-U_{k_n(u)}^n)\|_{L^q(\Omega)}+(r-k_n(u))(t-s)^{H-1}\Bigr)
       \\
 \le&C(t-s)^{-(1-\alpha)H}\Bigl(
       (r-k_n(u))(k_n(u)-s_1)^{H-1}+(r-k_n(u))(t-s)^{H-1}\Bigr)\notag\\
 \le&C(r-k_n(u))(t-s)^{\alpha H-1}.
       \notag
\end{align*}
Plugging in \cref{eq:conditional-quadrature-boundary-input}, we have
\begin{align*}
 \|I_{u,v}\|_{L^q(\Omega)}
 \le&C(t-s)^{\alpha H-1}\Bigl(\int_u^v(r-k_n(u))\,dr+\frac{u+v-2k_n(u)}{2n}\Bigr) \le Cn^{-2}(t-s)^{\alpha H-1}.
\end{align*}
Thus \cref{eq:mesh-gluing-partial} holds with $C_2=C(t-s)^{\alpha H-1}$. By \cref{eq:mesh-gluing-two-bound}, for $\frac{1}{2}<H<1$, we have
\begin{align}\label{eq:conditional-quadrature-cell-bound}
 \|I_{s,t}\|_{L^q(\Omega)}
 \le&Cn^{-1}(t-s)\bigl((t-s)^{-(1-\alpha)H}+n^{-1}(t-s)^{\alpha H-2}\bigr)
       +2Cn^{-2}(t-s)^{\alpha H-1}\nonumber\\
 \le&Cn^{-1}(t-s)^{1-(1-\alpha)H}+Cn^{-2}(t-s)^{\alpha H-1}.
\end{align}
If $H>1$, by \cref{eq:2-point}, \cref{eq:conditional-mesh-increment}, \cref{eq:conditional-contraction} and \cref{holder-x-b}, using $k_n(r)-s_1\ge t-s-\frac1n>\frac{11}{12}(t-s)$, we have
\begin{align}
 \|I_{s,t}\|_{L^q(\Omega)}
 \le&C(t-s)^{-(1-\alpha)H}\int_s^t\Bigl(
       \|\E^{s_1}(U_r^n-U_{k_n(r)}^n)\|_{L^q}
       +(r-k_n(r))(t-s)^{H-1}\Bigr)\,dr\notag\\
 &\quad+Cn^{-1}(t-s)^{-(1-\alpha)H}
       \Bigl(\|\E^{s_1}(U_t^n-U_s^n)\|_{L^q}+(t-s)^H\Bigr)\notag\\
 \le&C(t-s)^{-(1-\alpha)H}\int_s^t\Bigl(
       (r-k_n(r))(k_n(r)-s_1)^{(H\wedge1)-1}
       +(r-k_n(r))(t-s)^{H-1}\Bigr)\,dr\notag\\
 &\quad+Cn^{-1}(t-s)^{-(1-\alpha)H}
       \Bigl(\|U_t^n-U_s^n\|_{L^q}+(t-s)^H\Bigr)\notag\\
 \le&Cn^{-1}(t-s)^{-(1-\alpha)H}\bigl((t-s)+(t-s)^H\bigr)\notag\\
 \le&Cn^{-1}(t-s)^{1-(1-\alpha)H}.
\label{eq:gaussian-quadrature-smooth}
\end{align}
Hence \cref{eq:conditional-quadrature-cell-bound} together with \cref{eq:gaussian-quadrature-smooth} implies \eqref{est:quadrature}.
\end{proof}


\begin{proposition}\label{lem:S2}
Let $q\ge2$. Then, for $0\le s<t\le1$,
\begin{align}\label{est:S-2}
 \|S^2_{s,t}\|_{L^q(\Omega)}
 \le Cn^{-\big((\frac{1}{2}+\alpha H)\wedge1\big)}(t-s)^{\frac{1}{2}}
\end{align}
with $C=C(\alpha,\allowbreak H,\allowbreak q,\allowbreak d,\allowbreak d_0,\allowbreak\lambda,\allowbreak\|b\|_{C^\alpha(\mR^d)},\allowbreak\|\sigma\|_{C_b^3(\mR^d)})$.
\end{proposition}

\begin{proof}
We apply \cref{lem:sewing-2}\textup{(ii)}.
Fix $0\le S<T\le1$.
Set $\cA_t=S^2_{S,t}$ for $S\le t\le T$. Let $(s,t)\in[S,T]^2_1$ and define
\begin{align} A_{s,t}=&{}\E^{s_1}\int_s^t b\bigl(\cU_{s_1,r}^n\bigr)\,dr-\E^{s_1}\int_s^t b\bigl(\cU_{s_1,k_n(r)}^n\bigr)\,dr\notag\\=&{}\E^{s_1}\int_s^t b\bigl(\E^{s_1}U_r^n+ \sigma(U_{k_n(s_1)}^n)(B_r-\E^{s_1}B_r)\bigr)\,dr\notag\\
 &\quad-\E^{s_1}\int_s^t b\bigl(\E^{s_1}U_{k_n(r)}^n+ \sigma(U_{k_n(s_1)}^n) (B_{k_n(r)}-\E^{s_1}B_{k_n(r)})\bigr)\,dr.\label{eq:S2-A-definition}
\end{align}
Set $
 f_r=\frac{1}{2n}b(U_r^n)$. For verifying the conditions from  \cref{lem:sewing-2}\textup{(ii)}, we divide the proof into the following steps.

 \textbf{ Step 1. Verify \cref{sew:A}}.
 By \cref{eq:conditional-contraction}, \cref{holder-x-b} and \cref{eq:B-increment}, we have
\begin{align} \label{eq:S2-A-near-size}\|A_{s,t}\|_{L^q(\Omega)}
 &\le C\int_s^t\Bigl(\|U_r^n-U_{k_n(r)}^n\|_{L^q(\Omega)}^{\alpha}
       +\|B_r-B_{k_n(r)}\|_{L^q(\Omega)}^{\alpha}\Bigr)\,dr
 \le C\int_s^t(r-k_n(r))^{\alpha(H\wedge1)}\,dr\nonumber\\
 &\le Cn^{-\alpha(H\wedge1)}(t-s).
\end{align}
Thus \cref{sew:A} holds with $\varepsilon_1=\frac{1}{2}$ and $C_1=Cn^{-\alpha(H\wedge1)}$.

 \textbf{ Step 2. Verify \cref{sew:deltaA}}.
For $(s,u,t)\in\overline{[S,T]}^3_1$, we can write
\begin{align}
 &\E^{s_1}\delta A_{s,u,t} 
\notag\\=&\E^{s_1}\int_{s_4}^{s_5}\Big(b\big(\E^{s_1}U_r^n+\sigma(U_{k_n(s_1)}^n)(B_r-\E^{s_1}B_r)\big) -b\big(\E^{s_1}U_{k_n(r)}^n+\sigma(U_{k_n(s_1)}^n)(B_{k_n(r)}-\E^{s_1}B_{k_n(r)})\big)\notag\\
 &\quad-b\big(\E^{s_3}U_r^n+\sigma(U_{k_n(s_3)}^n)(B_r-\E^{s_3}B_r)\big) +b\big(\E^{s_3}U_{k_n(r)}^n+\sigma(U_{k_n(s_3)}^n)(B_{k_n(r)}-\E^{s_3}B_{k_n(r)})\big)\Big)\,dr\nonumber\\
 &+\E^{s_1}\int_{s_5}^{s_6}\Big( b\bigl(\E^{s_1}U_r^n+\sigma(U_{k_n(s_1)}^n)(B_r-\E^{s_1}B_r)\bigr) -b\bigl(\E^{s_1}U_{k_n(r)}^n+\sigma(U_{k_n(s_1)}^n)(B_{k_n(r)}-\E^{s_1}B_{k_n(r)})\big)\notag\\
 &\quad-b\bigl(\E^{s_2}U_r^n+\sigma(U_{k_n(s_2)}^n)(B_r-\E^{s_2}B_r)\bigr) +b\bigl(\E^{s_2}U_{k_n(r)}^n+\sigma(U_{k_n(s_2)}^n)(B_{k_n(r)}-\E^{s_2}B_{k_n(r)})\bigr)\Big)\,dr \notag\\\eqqcolon &\cJ_1+\cJ_2.\label{eq:S2-conditional-defect}
\end{align}
The two terms are treated exactly the same way, so we only detail $\cJ_1$.

If $t-s\le\frac{6}{n}$, applying \cref{eq:EYBt} and  $\E^{s_1}b\big(\E^{s_3}U_r^n+\sigma(U_{k_n(s_3)}^n)(B_r-\E^{s_3}B_r)\big)=\E^{s_1}\E^{s_3}b\big(\E^{s_3}U_r^n+\sigma(U_{k_n(s_3)}^n)(B_r-\E^{s_3}B_r)\big)$, we have
{
\begin{align}
 \cJ_1 
 =&\int_{s_4}^{s_5}\Big( P_{\cQ(\sigma(U_{k_n(s_1)}^n),r-s_1)}b(\E^{s_1}U_r^n) -\E^{s_1}P_{\cQ(\sigma(U_{k_n(s_3)}^n),r-s_3)}b(\E^{s_3}U_r^n)\notag\\
 &\quad\quad-P_{\cQ(\sigma(U_{k_n(s_1)}^n),(k_n(r)-s_1)\vee0)}b(\E^{s_1}U_{k_n(r)}^n) +\E^{s_1}P_{\cQ(\sigma(U_{k_n(s_3)}^n),(k_n(r)-s_3)\vee0)}b(\E^{s_3}U_{k_n(r)}^n)\Big)\,dr\nonumber\\
 =&\int_{s_4}^{s_5}\Big( [P_{\cQ(\sigma(U_{k_n(s_1)}^n),r-s_1)}b(\E^{s_1}U_r^n)-\E^{s_1}b(U_r^n)] \notag\\
 &\qquad\qquad\qquad-[P_{\cQ(\sigma(U_{k_n(s_1)}^n),(k_n(r)-s_1)\vee0)}b(\E^{s_1}U_{k_n(r)}^n)-\E^{s_1}b(U_{k_n(r)}^n)]\notag\\
 &\quad-\E^{s_1}[P_{\cQ(\sigma(U_{k_n(s_3)}^n),r-s_3)}b(\E^{s_3}U_r^n)-\E^{s_3}b(U_r^n)] \notag\\
 &\qquad\qquad\qquad+\E^{s_1}[P_{\cQ(\sigma(U_{k_n(s_3)}^n),(k_n(r)-s_3)\vee0)}b(\E^{s_3}U_{k_n(r)}^n)-\E^{s_3}b(U_{k_n(r)}^n)]\Big)\,dr.\label{eq:S2-near-reduction}
\end{align}
}
Taking the $L^q(\Omega)$-norms in \cref{eq:S2-near-reduction}, by \cref{eq:weak-comparison} and \cref{eq:conditional-contraction} and the fact $\E^sb(U_t^n)-P_0b(\E^sU_t^n)=b(U_t^n)-b(U_t^n)=0$ if $t\le s$, then  using $n(t-s)\le6$, we get the following
\begin{align}
 \|\cJ_1\|_{L^q(\Omega)}
 \le& C\big((t-s)^{1-(1-\alpha)H}+(t-s)^{H\wedge1}+n^{-(H\wedge1)}\big)(t-s)^{1+\alpha H}\notag\\
 \le& Cn^{-\big((H\wedge1)\wedge(1-(1-\alpha)H)\big)}(t-s)^{1+\alpha H}\notag\\
 \le& Cn^{-\big((\frac{1}{2}+\alpha H)\wedge1\big)}(t-s)^{\frac{1}{2}+\big((H\wedge1)\wedge(1-(1-\alpha)H)\big)}.
 \label{eq:S2-near-comparison}
\end{align}

If $t-s>\frac{6}{n}$, again by \cref{eq:EYBt}, we have
\begin{align*}
 \cJ_1 =&\E^{s_1}\E^{s_3}\int_{s_4}^{s_5}\Big( b\bigl(\E^{s_1}U_r^n+\sigma(U_{k_n(s_1)}^n)(B_r-\E^{s_1}B_r)\bigr)\\
 &\quad \quad -b\bigl(\E^{s_1}U_{k_n(r)}^n+\sigma(U_{k_n(s_1)}^n)(B_{k_n(r)}-\E^{s_1}B_{k_n(r)})\bigr)-b\bigl(\E^{s_3}U_r^n+\sigma(U_{k_n(s_3)}^n)(B_r-\E^{s_3}B_r)\bigr) \\
 &\quad\quad +b\bigl(\E^{s_3}U_{k_n(r)}^n+\sigma(U_{k_n(s_3)}^n)(B_{k_n(r)}-\E^{s_3}B_{k_n(r)})\bigr)\Big)\,dr\\
 =&\E^{s_1}\int_{s_4}^{s_5}\Big(P_{\cQ(\sigma(U_{k_n(s_1)}^n),r-s_3)} b\bigl(\E^{s_1}U_r^n+\sigma(U_{k_n(s_1)}^n)(\E^{s_3}B_r-\E^{s_1}B_r)\bigr)\\
 &\quad\quad\quad  -P_{\cQ(\sigma(U_{k_n(s_1)}^n),k_n(r)-s_3)} b\bigl(\E^{s_1}U_{k_n(r)}^n+\sigma(U_{k_n(s_1)}^n)(\E^{s_3}B_{k_n(r)}-\E^{s_1}B_{k_n(r)})\bigr)\\
 &\quad\quad\quad  -P_{\cQ(\sigma(U_{k_n(s_3)}^n),r-s_3)}b(\E^{s_3}U_r^n) +P_{\cQ(\sigma(U_{k_n(s_3)}^n),k_n(r)-s_3)}b(\E^{s_3}U_{k_n(r)}^n)\Big)\,dr.
\end{align*}
For $s_4\le r\le s_5$, since $t-s>\frac{6}{n}$, by \cref{eq:points}, we have
\begin{equation}\label{eq:S2-far-grid-separation}
 k_n(r)-s_3\ge\frac{t-s}{3}-\frac{1}{n}>\frac{t-s}{6},\qquad
 k_n(r)-s_3\le r-s_3\le2(t-s).
\end{equation}
By \cref{eq:4-point} with $\ell=t-s$, $\theta_1=r-s_3$, $\theta_2=k_n(r)-s_3$, $\Gamma_1=\sigma(U_{k_n(s_1)}^n)$, $\Gamma_2=\sigma(U_{k_n(s_3)}^n)$ and
\begin{align*}
 x_1=\E^{s_1}U_r^n+\sigma(U_{k_n(s_1)}^n)(\E^{s_3}-\E^{s_1})B_r,&\qquad
 x_2=\E^{s_1}U_{k_n(r)}^n+\sigma(U_{k_n(s_1)}^n)(\E^{s_3}-\E^{s_1})B_{k_n(r)},\\
 x_3=\E^{s_3}U_r^n,&\qquad x_4=\E^{s_3}U_{k_n(r)}^n,
\end{align*}
we get
\begin{align}
 |\cJ_1|
 \le& C(t-s)^{-(1-\alpha)H}\E^{s_1}\int_{s_4}^{s_5}\Big(
       \big[\big|\E^{s_1}(U_r^n-U_{k_n(r)}^n)+\sigma(U_{k_n(s_1)}^n)(\E^{s_3}-\E^{s_1})(B_r-B_{k_n(r)})\big|\notag\\
 &\qquad\qquad\qquad\qquad\qquad\qquad
       +(r-k_n(r))(t-s)^{H-1}\big]\notag\\
 &\quad\times\big[(t-s)^{-H}\big|\E^{s_1}U_r^n
       +\sigma(U_{k_n(s_1)}^n)(\E^{s_3}-\E^{s_1})B_r-\E^{s_3}U_r^n\big|
+|\sigma(U_{k_n(s_1)}^n)-\sigma(U_{k_n(s_3)}^n)|\big]\notag\\
 &\qquad\qquad+\big|(\E^{s_1}-\E^{s_3})\big[U_r^n-U_{k_n(r)}^n
       -\sigma(U_{k_n(s_1)}^n)(B_r-B_{k_n(r)})\big]\big|\Big)\,dr\quad\text{a.s.}
\label{eq:S2-four-point-input}
\end{align}
By \cref{eq:conditional-contraction} and H\"older's inequality, we have
\begin{align}
 \|\cJ_1\|_{L^q(\Omega)}
 \le& C(t-s)^{-(1-\alpha)H}\int_{s_4}^{s_5}\Big(
       \big[\|\E^{s_1}(U_r^n-U_{k_n(r)}^n)\notag\\
 &\qquad+\sigma(U_{k_n(s_1)}^n)(\E^{s_3}-\E^{s_1})(B_r-B_{k_n(r)})\|_{L^{2q}(\Omega)}
       +(r-k_n(r))(t-s)^{H-1}\big]\notag\\
 &\quad\times\big[(t-s)^{-H}\|\E^{s_1}U_r^n
       +\sigma(U_{k_n(s_1)}^n)(\E^{s_3}-\E^{s_1})B_r-\E^{s_3}U_r^n\|_{L^{2q}(\Omega)}\label{eq:S2-III1-heat}\\
 &\qquad+\|\sigma(U_{k_n(s_1)}^n)-\sigma(U_{k_n(s_3)}^n)\|_{L^{2q}(\Omega)}\big]\notag\\
 &\quad+\|(\E^{s_1}-\E^{s_3})[U_r^n-U_{k_n(r)}^n
       -\sigma(U_{k_n(s_1)}^n)(B_r-B_{k_n(r)})]\|_{L^q(\Omega)}\Big)\,dr.
\notag
\end{align}
From  \cref{holder-x-b} and $t-s>\frac{6}{n}$, we see
\begin{align}\label{eq:S2-far-covariance}
 \|\sigma(U_{k_n(s_1)}^n)-\sigma(U_{k_n(s_3)}^n)\|_{L^{2q}(\Omega)}
 \le&\|\nabla\sigma\|_\infty\|U_{k_n(s_3)}^n-U_{k_n(s_1)}^n\|_{L^{2q}(\Omega)}\notag\\
 \le& C(k_n(s_3)-k_n(s_1))^{H\wedge1}
 \le C(t-s)^{H\wedge1}.
\end{align}
By \cref{eq:conditional-contraction} and \cref{eq:remainder}
\begin{align}
 &\big\|\E^{s_1}U_r^n+\sigma(U_{k_n(s_1)}^n)(\E^{s_3}-\E^{s_1})B_r-\E^{s_3}U_r^n\big\|_{L^{2q}(\Omega)}\notag\\
 =&\|\E^{s_3}[U_r^n-\E^{s_1}U_r^n
       -\sigma(U_{k_n(s_1)}^n)(B_r-\E^{s_1}B_r)]\|_{L^{2q}(\Omega)}\notag\\
 \le&\|U_r^n-\E^{s_1}U_r^n
       -\sigma(U_{k_n(s_1)}^n)(B_r-\E^{s_1}B_r)\|_{L^{2q}(\Omega)}\notag\\
 \le& C(r-s_1)^{1+\alpha H}
       +C\big((r-s_1)^{H\wedge1}+n^{-(H\wedge1)}\big)(r-s_1)^H.\label{eq:conditional-freezing-identity}
\end{align}
Plugging \cref{eq:conditional-frozen-mesh-increment}, \cref{eq:conditional-mesh-remainder}, \cref{eq:conditional-freezing-identity} and \cref{eq:S2-far-covariance} into \cref{eq:S2-III1-heat}, we obtain
\begin{align}
 \|\cJ_1\|_{L^q(\Omega)}
 \le& C(t-s)^{-(1-\alpha)H}\int_{s_4}^{s_5}\Big[
       \big((r-k_n(r))(t-s)^{(H\wedge1)-1}+(r-k_n(r))(t-s)^{H-1}\big)\notag\\
 &\qquad\times\big((t-s)^{1-(1-\alpha)H}+(t-s)^{H\wedge1}\big)
       +(r-k_n(r))\big((t-s)^{\alpha H}+(t-s)^{2(H\wedge1)-1}\big)\Big]\,dr\notag\\
 \le& Cn^{-1}(t-s)^{(H\wedge1)-(1-\alpha)H}
       \big((t-s)^{1-(1-\alpha)H}+(t-s)^{H\wedge1}\big)\notag\\
 \le& Cn^{-\big((\frac{1}{2}+\alpha H)\wedge1\big)}(t-s)^{\frac{1}{2}+\big((H\wedge1)\wedge(1-(1-\alpha)H)\big)}.\label{eq:S2-far-comparison}
\end{align}
The above analysis also implies the same bound on $\cJ_2$.
Combining the cases $t-s\le\frac{6}{n}$ and $t-s>\frac{6}{n}$, putting \cref{eq:S2-near-comparison} and \cref{eq:S2-far-comparison} together gives us
\begin{equation}\label{eq:S2-A-defect}
 \|\E^{s_1}\delta A_{s,u,t}\|_{L^q(\Omega)}
 \le\|\cJ_1\|_{L^q(\Omega)}+\|\cJ_2\|_{L^q(\Omega)}
 \le Cn^{-\big((\frac{1}{2}+\alpha H)\wedge1\big)}(t-s)^{\frac{1}{2}+\big((H\wedge1)\wedge(1-(1-\alpha)H)\big)}.
\end{equation}

Thus \cref{sew:deltaA} holds with $\varepsilon_2=\bigl((H\wedge1)\wedge(1-(1-\alpha)H)\bigr)-\frac{1}{2}>0$ and $C_2=Cn^{-\bigl((\frac{1}{2}+\alpha H)\wedge1\bigr)}$.

 \textbf{ Step 3. Verify \cref{sew:A-A}}.
First write
\begin{align*}
 S^2_{s,t}-A_{s,t}
 =&\int_s^t\big(b(U_r^n)-b(\E^{s_1}U_r^n)-b(U_{k_n(r)}^n)+b(\E^{s_1}U_{k_n(r)}^n)\big)\,dr\\
 &\quad-\E^{s_1}\int_s^t\Big(b\big(\E^{s_1}U_r^n+\sigma(U_{k_n(s_1)}^n)(B_r-\E^{s_1}B_r)\big)-b(\E^{s_1}U_r^n)\\
 &\qquad-b\big(\E^{s_1}U_{k_n(r)}^n+\sigma(U_{k_n(s_1)}^n)(B_{k_n(r)}-\E^{s_1}B_{k_n(r)})\big)+b(\E^{s_1}U_{k_n(r)}^n)\Big)\,dr.
\end{align*}
By \cref{eq:conditional-contraction}, \cref{eq:smooth-centered-increments} and \cref{eq:innovation-moment}, we have
\begin{align}
 \|S^2_{s,t}-A_{s,t}\|_{L^q(\Omega)}
 \le&\|b\|_{C^\alpha(\mR^d)}\int_s^t\Big(
       \|U_r^n-\E^{s_1}U_r^n\|_{L^q(\Omega)}^\alpha
       +\|U_{k_n(r)}^n-\E^{s_1}U_{k_n(r)}^n\|_{L^q(\Omega)}^\alpha\notag\\
 &\qquad+\|\sigma\|_\infty^\alpha\big(\|B_r-\E^{s_1}B_r\|_{L^q(\Omega)}^\alpha
       +\|B_{k_n(r)}-\E^{s_1}B_{k_n(r)}\|_{L^q(\Omega)}^\alpha\big)\Big)\,dr\notag\\
 \le& C\int_s^t\Big((r-s_1)^{\alpha H}
       +\big((k_n(r)-s_1)\vee0\big)^{\alpha H}\Big)\,dr
 \le C(t-s)^{1+\alpha H}.
\label{eq:S2-identification}
\end{align}
Then \cref{sew:A-A} holds with $\varepsilon_3=\alpha H>0$.

 \textbf{ Step 4. Verify \cref{sew:f}}.
Recall that $f_r=\frac{1}{2n}b(U_r^n)$. By \cref{holder-x-b}, for $S\le s<t\le T$, we have
\begin{equation}\label{eq:S2-endpoint-regularity}
 \|f_t-f_s\|_{L^q(\Omega)}\le Cn^{-1}(t-s)^{\alpha(H\wedge1)}.
\end{equation}
Thus \cref{sew:f} holds with $\eta=\bigl(\frac{1}{2}-\alpha(H\wedge1)\bigr)\vee0$ and $C_f=Cn^{-1}$.

 \textbf{ Step 5. Verify \cref{sew:A-two-powers}}. If $t-s\le\frac{12}{n}$, by \cref{eq:S2-A-near-size}, \cref{eq:conditional-contraction} and \cref{eq:S2-endpoint-regularity}, we have
\begin{equation}\label{eq:gaussian-quadrature-short}
 \|A_{s,t}-\E^{s_1}(f_t-f_s)\|_{L^q(\Omega)}
 \le Cn^{-\alpha(H\wedge1)}(t-s)+Cn^{-1}(t-s)^{\alpha(H\wedge1)} \le Cn^{-2}(t-s)^{\alpha(H\wedge1)-1}.
\end{equation}
Suppose that $t-s>\frac{12}{n}$. By \cref{eq:EYBt}, we have %
\begin{align}
 A_{s,t}-\E^{s_1}(f_t-f_s)
 =&\int_s^t\big[P_{\cQ(\sigma(U_{k_n(s_1)}^n),r-s_1)}b(\E^{s_1}U_r^n)
       -P_{\cQ(\sigma(U_{k_n(s_1)}^n),k_n(r)-s_1)}b(\E^{s_1}U_{k_n(r)}^n)\big]\,dr\notag\\
 &\quad-\frac{1}{2n}\E^{s_1}[b(U_t^n)-b(U_s^n)]\notag\\
 =&\Big(\int_s^t\big[P_{\cQ(\sigma(U_{k_n(s_1)}^n),r-s_1)}b(\E^{s_1}U_r^n)
       -P_{\cQ(\sigma(U_{k_n(s_1)}^n),k_n(r)-s_1)}b(\E^{s_1}U_{k_n(r)}^n)\big]\,dr\notag\\*
 &\qquad-\frac{1}{2n}\big[
       P_{\cQ(\sigma(U_{k_n(s_1)}^n),t-s_1)}b(\E^{s_1}U_t^n) -P_{\cQ(\sigma(U_{k_n(s_1)}^n),s-s_1)}b(\E^{s_1}U_s^n)\big]\Big)\notag\\
 &\quad+\frac{1}{2n}\big[
       P_{\cQ(\sigma(U_{k_n(s_1)}^n),t-s_1)}b(\E^{s_1}U_t^n) -P_{\cQ(\sigma(U_{k_n(s_1)}^n),s-s_1)}b(\E^{s_1}U_s^n)\notag\\*
 &\qquad-\E^{s_1}[b(U_t^n)-b(U_s^n)]\big]\notag\\*
 \eqqcolon&\cK_{1,s,t}+\frac{1}{2n}\cK_2.\label{eq:S2-endpoint-decomposition}
\end{align}
By \eqref{est:quadrature} we have
\begin{equation}\label{eq:conditional-quadrature-I1-bound}
 \|\cK_{1,s,t}\|_{L^q(\Omega)}
 \le Cn^{-1}(t-s)^{1-(1-\alpha)H}
       +Cn^{-2}(t-s)^{\alpha(H\wedge1)-1}.
\end{equation}
Clearly for $\cK_2$, by \cref{eq:weak-comparison}, we have
\begin{align}
& \|\cK_2\|_{L^q(\Omega)}\label{eq:conditional-quadrature-endpoints}
\nonumber\\& \le\big\|P_{\cQ(\sigma(U_{k_n(s_1)}^n),t-s_1)}b(\E^{s_1}U_t^n)
       -\E^{s_1}b(U_t^n)\big\|_{L^q(\Omega)}+\big\|P_{\cQ(\sigma(U_{k_n(s_1)}^n),s-s_1)}b(\E^{s_1}U_s^n)
       -\E^{s_1}b(U_s^n)\big\|_{L^q(\Omega)}\nonumber\\
 &\le C\big((t-s)^{1-(1-\alpha)H}+(t-s)^{H\wedge1}+n^{-(H\wedge1)}\big)(t-s)^{\alpha H}.
\end{align}

Combining \cref{eq:conditional-quadrature-I1-bound},  \cref{eq:conditional-quadrature-endpoints} and \cref{eq:S2-endpoint-decomposition}, for $t-s>\frac{12}{n}$, we have
\begin{align}\label{eq:conditional-quadrature-integral-bound}
 \|A_{s,t}-\E^{s_1}(f_t-f_s)\|_{L^q(\Omega)}
 \le&\|\cK_{1,s,t}\|_{L^q(\Omega)}+\frac{1}{2n}\|\cK_2\|_{L^q(\Omega)}\nonumber\\
 \le&Cn^{-1}(t-s)^{1-(1-\alpha)H}+Cn^{-2}(t-s)^{\alpha(H\wedge1)-1}.
\end{align}
By \cref{eq:gaussian-quadrature-short} and \cref{eq:conditional-quadrature-integral-bound}, \cref{sew:A-two-powers} holds with
\begin{equation*}
 \varepsilon_4=\frac{1}{2}-(1-\alpha)H>0,\qquad
 \varepsilon_5=\frac{3}{2}-\alpha(H\wedge1)>0,\qquad
 C_4=Cn^{-1},\qquad C_5=Cn^{-2}.
\end{equation*}
In the end  \cref{lem:sewing-2}\textup{(ii)} implies
\begin{align*}
 \|S^2_{s,t}\|_{L^q(\Omega)}
 \le&C\bigl(n^{-\frac{1}{2}-\alpha(H\wedge1)}
       +n^{-\bigl((\frac{1}{2}+\alpha(H\wedge1))\wedge1\bigr)}\bigr)(t-s)^{\frac{1}{2}}\\
 &\quad+Cn^{-1}(t-s)^{1-(1-\alpha)H}
       +Cn^{-\bigl((\frac{1}{2}+\alpha H)\wedge1\bigr)}(t-s)^{1+\varepsilon_2}
 \le Cn^{-\bigl((\frac{1}{2}+\alpha H)\wedge1\bigr)}(t-s)^{\frac{1}{2}}.
\notag
\end{align*}
\end{proof}
\begin{remark}
 When we verify \cref{sew:f} and \eqref{sew:A-two-powers}, we take $f_r=\frac{1}{2n}b(U_r^n)$
based on the observation of the values of $\eps_1$, $\eta$ and $C_f, C_1$. The prefactor $\frac{1}{2n}$ prevents the loss in rate concluded from \eqref{eq:sew:A_bound} compared with $C_1$ and $C_2$ from \eqref{sew:A} and \eqref{sew:deltaA}.
\end{remark}
\subsection{Estimate of \texorpdfstring{$S^3$}{S3}}
\begin{proposition}\label{lem:S3}
 Let $q_0>\frac{4}{2\rho-1}$. There exist $c_1,c_2>0$ such that, for every $q_0\le p_1<p_2\le q_0+1$, $L\ge1$ and $0\le S<T\le1$ with $T-S\le c_0L^{-\frac{1}{\rho}}$, the following holds:
\begin{align}\label{us:S-holder}
[S^3_{0,\cdot}]_{C^{\frac{1}{2}}([S,T];L^{p_1}(\Omega))}
 \le& CL(T-S)^{\rho-\frac{1}{2}}\big(\|X_S-U_S^n\|_{L^{p_1}(\Omega)}
       +(T-S)^{\frac{1}{2}}[X-U^n]_{C^{\frac{1}{2}}([S,T];L^{p_1}(\Omega))}\big)\nonumber\\
 &\quad+C(p_2-p_1)^{-c_1}e^{-c_2(p_2-p_1)L^2}
       \|X-U^n\|_{C^{\frac{1}{2}}([0,1];L^{p_2}(\Omega))}
\end{align}
where $C,c_1,c_2>0$ depend only on $H,\allowbreak\rho,\allowbreak q_0,\allowbreak d,\allowbreak d_0,\allowbreak\|b\|_\infty,\allowbreak\|\sigma\|_{C_b^3(\mR^d)}$.
\end{proposition}
\begin{proof}
Introduce $\chi:=\{[B]_{C^\rho([0,1])}\le L\}\subset\Omega$. For $S\le s<t\le T$ with $T-S\le c_0L^{-\frac{1}{\rho}}$, by \cref{eq:error-terms}, we have
\begin{align}\label{us:S-decomposition}
 S^3_{s,t}
 =&\bone_{\chi}(\sigma(X_s)-\sigma(U_s^n))(B_t-B_s)+\bone_{\chi}\int_s^t(\sigma(X_r)-\sigma(U_r^n)-\sigma(X_s)+\sigma(U_s^n))\,dB_r\nonumber\\
 &\quad+\bone_{\chi^c}\int_s^t(\sigma(X_r)-\sigma(U_r^n))\,dB_r
 \eqqcolon \cL_1+\cL_2+\cL_3.
\end{align}
For $\cL_1$, we have
\begin{align}\label{us:S-good}
 \|\cL_1\|_{L^{p_1}(\Omega)}
 \le&\|\nabla\sigma\|_\infty L(t-s)^\rho\|X_s-U_s^n\|_{L^{p_1}(\Omega)}\nonumber\\
 \le&CL(t-s)^\rho\big(\|X_S-U_S^n\|_{L^{p_1}(\Omega)}
       +(s-S)^{\frac{1}{2}}[X-U^n]_{C^{\frac{1}{2}}([S,T];L^{p_1}(\Omega))}\big).
\end{align}
 For $\cL_2$, by \cref{young-le} and \cref{eq:diffusion-holder-path}, we have
\begin{align} \|&\cL_2\|_{L^{p_1}(\Omega)}
\notag\\ \le& CL(t-s)^{\rho+\frac{1}{2}-\frac{2}{p_1}}\big\|\bone_{\chi}[\sigma(X)-\sigma(U^n)]_{C^{\frac{1}{2}-\frac{2}{p_1}}([s,t])}\big\|_{L^{p_1}(\Omega)}\notag\\
 \le& CL(t-s)^{\rho+\frac{1}{2}-\frac{2}{p_1}}\big(
       \big\|\bone_{\chi}[X-U^n]_{C^{\frac{1}{2}-\frac{2}{p_1}}([s,t])}\big\|_{L^{p_1}(\Omega)}+\big\|\bone_{\chi}[X]_{C^{\frac{1}{2}-\frac{2}{p_1}}([s,t])}\|X-U^n\|_{C^0([s,t])}\big\|_{L^{p_1}(\Omega)}\big)\notag\\
 \eqqcolon& CL(t-s)^{\rho+\frac{1}{2}-\frac{2}{p_1}}(II_1+II_2).\label{eq:S3-I2-input}
\end{align}
By \cref{eq:kolmogorov-holder}, we have
\begin{equation}\label{eq:S3-I2-path-bound}
 II_1\le C(t-s)^{\frac{2}{p_1}}[X-U^n]_{C^{\frac{1}{2}}([s,t];L^{p_1}(\Omega))}.
\end{equation}
For $T-S\le c_0L^{-\frac{1}{\rho}}$ and $[s,t]\subset[S,T]$, by \cref{us:X-global} and \cref{eq:kolmogorov-holder}, we have
\begin{align}
 II_2
 \le&(t-s)^{\rho-\frac{1}{2}+\frac{2}{p_1}}\big\|\bone_{\chi}[X]_{C^\rho([s,t])}\big(|X_S-U_S^n|+(T-S)^{\frac{1}{2}-\frac{2}{p_1}}[X-U^n]_{C^{\frac{1}{2}-\frac{2}{p_1}}([S,T])}\big)\big\|_{L^{p_1}(\Omega)}\notag\\
 \le& CL(t-s)^{\rho-\frac{1}{2}+\frac{2}{p_1}}\big(\|X_S-U_S^n\|_{L^{p_1}(\Omega)}+(T-S)^{\frac{1}{2}-\frac{2}{p_1}}\big\|\bone_{\chi}[X-U^n]_{C^{\frac{1}{2}-\frac{2}{p_1}}([S,T])}\big\|_{L^{p_1}(\Omega)}\big)\notag\\
 \le& CL(t-s)^{\rho-\frac{1}{2}+\frac{2}{p_1}}\big(\|X_S-U_S^n\|_{L^{p_1}(\Omega)}
       +(T-S)^{\frac{1}{2}}[X-U^n]_{C^{\frac{1}{2}}([S,T];L^{p_1}(\Omega))}\big).\label{eq:diffusion-holder-local}
\end{align}
Substituting \cref{eq:S3-I2-path-bound} and \cref{eq:diffusion-holder-local} into \cref{eq:S3-I2-input}, we have
\begin{align}\label{us:sigma-four-point}
 \|\cL_2\|_{L^{p_1}(\Omega)}
 \le& CL(t-s)^{\rho+\frac{1}{2}}[X-U^n]_{C^{\frac{1}{2}}([S,T];L^{p_1}(\Omega))}\nonumber\\
 &\quad+CL^2(t-s)^{2\rho}\big(\|X_S-U_S^n\|_{L^{p_1}(\Omega)}
       +(T-S)^{\frac{1}{2}}[X-U^n]_{C^{\frac{1}{2}}([S,T];L^{p_1}(\Omega))}\big).
\end{align}
For $\cL_3$, by \cref{young-le} and \cref{eq:diffusion-holder-path}, we have
\begin{align}
 \|&\cL_3\|_{L^{p_1}(\Omega)}
 \nonumber\\
 \le&C(t-s)^\rho\big\|\bone_{\chi^c}|\sigma(X_s)-\sigma(U_s^n)|[B]_{C^\rho([s,t])}\big\|_{L^{p_1}(\Omega)}\notag\\
 &\quad+C(t-s)^{\rho+\frac{1}{2}-\frac{2}{p_1}}\big\|\bone_{\chi^c}
       [\sigma(X)-\sigma(U^n)]_{C^{\frac{1}{2}-\frac{2}{p_1}}([s,t])}[B]_{C^\rho([s,t])}\big\|_{L^{p_1}(\Omega)}\notag\\
 \le&C\big\|\bone_{\chi^c}[B]_{C^\rho([s,t])}\big(
       (t-s)^\rho|X_s-U_s^n|\notag\\
 &\qquad+(t-s)^{\rho+\frac{1}{2}-\frac{2}{p_1}}[X-U^n]_{C^{\frac{1}{2}-\frac{2}{p_1}}([s,t])}
       +(t-s)^{2\rho}[X]_{C^\rho([s,t])}\|X-U^n\|_{C^0([s,t])}\big)\big\|_{L^{p_1}(\Omega)},\label{eq:S3-bad-input}
\end{align}
where we used $[X]_{C^{\frac{1}{2}-\frac{2}{p_1}}([s,t])}\le(t-s)^{\rho-\frac{1}{2}+\frac{2}{p_1}}[X]_{C^\rho([s,t])}\,\text{a.s.}$.
By \cref{us:X-global} and H\"older's inequality, we have
\begin{align}\label{eq:S3-bad-reduction}
 \|\cL_3\|_{L^{p_1}(\Omega)}
 \le&C\big\|\bone_{\chi^c}
       (1+[B]_{C^\rho([0,1])})^{2+\frac{1}{\rho}}\big\|_{L^{\frac{p_1p_2}{p_2-p_1}}(\Omega)}\nonumber\\
 &\quad\times\big((t-s)^\rho\|X_s-U_s^n\|_{L^{p_2}(\Omega)}
       +(t-s)^{\rho+\frac{1}{2}-\frac{2}{p_1}}
       \big\|[X-U^n]_{C^{\frac{1}{2}-\frac{2}{p_1}}([s,t])}\big\|_{L^{p_2}(\Omega)}\nonumber\\
 &\qquad+(t-s)^{2\rho}\big\|\|X-U^n\|_{C^0([s,t])}\big\|_{L^{p_2}(\Omega)}\big).
\end{align}
By H\"older's inequality, \cref{eq:B-local-holder} and \cref{eq:gaussian-tail}, using $p_1p_2\le(q_0+1)^2$, there exist $c_1,c_2>0$ such that
\begin{align}\label{eq:S3-bad-product}
 \big\|\bone_{\chi^c}
       (1+[B]_{C^\rho([0,1])})^{2+\frac{1}{\rho}}\big\|_{L^{\frac{p_1p_2}{p_2-p_1}}(\Omega)}
 \le&\mP(\chi^c)^{\frac{p_2-p_1}{2p_1p_2}}
       \big\|1+[B]_{C^\rho([0,1])}\big\|_{L^{(4+\frac{2}{\rho})\frac{p_1p_2}{p_2-p_1}}(\Omega)}^{2+\frac{1}{\rho}}\nonumber\\
 \le&C(p_2-p_1)^{-c_1}e^{-c_2(p_2-p_1)L^2}.
\end{align}
By \cref{eq:kolmogorov-holder}, we have
\begin{equation}\label{eq:S3-bad-error-holder}
 \big\|[X-U^n]_{C^{\frac{1}{2}-\frac{2}{p_1}}([s,t])}\big\|_{L^{p_2}(\Omega)}
 \le C(t-s)^{\frac{2}{p_1}}[X-U^n]_{C^{\frac{1}{2}}([s,t];L^{p_2}(\Omega))}.
\end{equation}
By \cref{eq:S3-bad-error-holder}, we have
\begin{align}
 \big\|\|X-U^n\|_{C^0([s,t])}\big\|_{L^{p_2}(\Omega)}
 \le&\|X_s-U_s^n\|_{L^{p_2}(\Omega)}
       +(t-s)^{\frac{1}{2}-\frac{2}{p_1}}\big\|[X-U^n]_{C^{\frac{1}{2}-\frac{2}{p_1}}([s,t])}\big\|_{L^{p_2}(\Omega)}\nonumber\\
 \le&\|X_s-U_s^n\|_{L^{p_2}(\Omega)}
       +C(t-s)^{\frac{1}{2}}[X-U^n]_{C^{\frac{1}{2}}([s,t];L^{p_2}(\Omega))}.\label{eq:S3-bad-error-supremum}
\end{align}
Substituting \cref{eq:S3-bad-product}, \cref{eq:S3-bad-error-holder} and \cref{eq:S3-bad-error-supremum} into \cref{eq:S3-bad-reduction}, we have
\begin{align} \|\cL_3\|_{L^{p_1}(\Omega)}
 \le&C(p_2-p_1)^{-c_1}e^{-c_2(p_2-p_1)L^2}\notag\\
 &\quad\times\Big((t-s)^\rho\|X_s-U_s^n\|_{L^{p_2}(\Omega)}
       +(t-s)^{\rho+\frac{1}{2}}[X-U^n]_{C^{\frac{1}{2}}([s,t];L^{p_2}(\Omega))}\notag\\
 &\qquad\qquad+(t-s)^{2\rho}\big(\|X_s-U_s^n\|_{L^{p_2}(\Omega)}
       +(t-s)^{\frac{1}{2}}[X-U^n]_{C^{\frac{1}{2}}([s,t];L^{p_2}(\Omega))}\big)\Big)\notag\\
 \le&C(p_2-p_1)^{-c_1}e^{-c_2(p_2-p_1)L^2}(t-s)^\rho
       \|X-U^n\|_{C^{\frac{1}{2}}([0,1];L^{p_2}(\Omega))}.\label{us:S-bad}
\end{align}
For $T-S\le c_0L^{-\frac{1}{\rho}}$ and $[s,t]\subset[S,T]$, by \cref{us:S-decomposition}, \cref{us:S-good}, \cref{us:sigma-four-point} and \cref{us:S-bad}, we have
\begin{align*}
 \frac{\|S^3_{s,t}\|_{L^{p_1}(\Omega)}}{(t-s)^{\frac{1}{2}}}
 \le&\frac{1}{(t-s)^{\frac{1}{2}}}\Big[
       CL(t-s)^\rho\big(\|X_S-U_S^n\|_{L^{p_1}(\Omega)}
       +(s-S)^{\frac{1}{2}}[X-U^n]_{C^{\frac{1}{2}}([S,T];L^{p_1}(\Omega))}\big)\notag\\
 &\qquad\qquad+CL(t-s)^{\rho+\frac{1}{2}}[X-U^n]_{C^{\frac{1}{2}}([S,T];L^{p_1}(\Omega))}\notag\\
 &\qquad\qquad+CL^2(t-s)^{2\rho}\big(\|X_S-U_S^n\|_{L^{p_1}}
       +(T-S)^{\frac{1}{2}}[X-U^n]_{C^{\frac{1}{2}}([S,T];L^{p_1})}\big)\\
 &\qquad\qquad+C(p_2-p_1)^{-c_1}e^{-c_2(p_2-p_1)L^2}(t-s)^\rho
       \|X-U^n\|_{C^{\frac{1}{2}}([0,1];L^{p_2}(\Omega))}\big]\notag\\
 \le& CL(T-S)^{\rho-\frac{1}{2}}\big(\|X_S-U_S^n\|_{L^{p_1}(\Omega)}
       +(T-S)^{\frac{1}{2}}[X-U^n]_{C^{\frac{1}{2}}([S,T];L^{p_1}(\Omega))}\big)\notag\\
 &\quad+C(p_2-p_1)^{-c_1}e^{-c_2(p_2-p_1)L^2}
       \|X-U^n\|_{C^{\frac{1}{2}}([0,1];L^{p_2}(\Omega))},
 \notag
\end{align*}
which in the end gives \cref{us:S-holder}.
\end{proof}

\subsection{Estimate of \texorpdfstring{$S^4$}{S4}}\label{sec:diffusion}
\begin{proposition}\label{lem:S4}
 Let $\iota\in\{0,1\}$ in \cref{eq:numerical-diffusion-residual} and $q\ge2$. Let $\varepsilon\in(0,\frac{1}{2})$. Then
\begin{equation}\label{est:S-4}
 \sup_{0\le s<t\le1}\frac{\|S^4_{s,t}\|_{L^q(\Omega)}}{(t-s)^{\frac{1}{2}}}
 \le C\Big((1-\iota)n^{-\big((2H-1)\wedge1\big)}+\iota n^{-\big(((1+\alpha)(H\wedge1)-\varepsilon)\wedge1\big)}\Big)
\end{equation}
with $C=C(\alpha,\allowbreak H,\allowbreak\rho,\allowbreak\varepsilon,\allowbreak q,\allowbreak d,\allowbreak d_0,\allowbreak\|b\|_{C^\alpha(\mR^d)},\allowbreak\|\sigma\|_{C_b^3(\mR^d)})$.
\end{proposition}
\begin{proof}
For $0\le s<t\le1$, by \cref{eq:numerical-diffusion-residual}, we have
\begin{align} S^4_{s,t} =&(1-\iota)\int_s^t\big(\sigma(U_r^n)-\sigma(U_{k_n(r)}^n)\big)\,dB_r\notag\\
 &\quad+\iota\int_s^t\Big(\sigma(U_r^n)-\sigma(U_{k_n(r)}^n) -\nabla\sigma(U_{k_n(r)}^n)[\sigma(U_{k_n(r)}^n)(B_r-B_{k_n(r)})]\Big)\,dB_r\notag\\
  \eqqcolon&(1-\iota)\cH_{1,s,t}+\iota \cH_{2,s,t}.\label{eq:S4-split}
\end{align}
It suffices to prove
\begin{align}
 \sup_{0\le s<t\le1}\frac{\|\cH_{1,s,t}\|_{L^q(\Omega)}}{(t-s)^{\frac{1}{2}}}
 &\le Cn^{-\bigl((2H-1)\wedge1\bigr)}\qquad(\iota=0) \qquad\qquad\text{ and }
 \label{eq:S4-first-estimate}\\
 \sup_{0\le s<t\le1}\frac{\|\cH_{2,s,t}\|_{L^q(\Omega)}}{(t-s)^{\frac{1}{2}}}
 &\le Cn^{-\big(((1+\alpha)(H\wedge1)-\varepsilon)\wedge1\big)}\qquad(\iota=1).
 \label{eq:S4-second-estimate}
\end{align}

For \cref{eq:S4-first-estimate}, we apply \cref{lem:mesh-gluing}. For $0\le u<v\le1$ with $v\le k_n(u)+\frac{1}{n}$, by H\"older's inequality, \cref{young-le}, \cref{holder-x-b} and \cref{eq:B-increment}, we have
\begin{align} \|&\cH_{1,u,v}\|_{L^q(\Omega)}
 \notag\\
 \le&\big\|(\sigma(U_u^n)-\sigma(U_{k_n(u)}^n))(B_v-B_u)\big\|_{L^q(\Omega)}+\big\|\int_u^v(\sigma(U_r^n)-\sigma(U_u^n))\,dB_r\big\|_{L^q(\Omega)}\notag\\
 \le&\|\sigma(U_u^n)-\sigma(U_{k_n(u)}^n)\|_{L^{2q}(\Omega)}\|B_v-B_u\|_{L^{2q}(\Omega)}+C(v-u)^{2\rho}
       \big\|[\sigma(U^n)]_{C^\rho([u,v])}[B]_{C^\rho([u,v])}\big\|_{L^q(\Omega)}\notag\\
 \le&\|\nabla\sigma\|_\infty\|U_u^n-U_{k_n(u)}^n\|_{L^{2q}(\Omega)}\|B_v-B_u\|_{L^{2q}(\Omega)}+C\|\nabla\sigma\|_\infty(v-u)^{2\rho}
       \big\|[U^n]_{C^\rho([u,v])}[B]_{C^\rho([u,v])}\big\|_{L^q(\Omega)}\notag\\
 \le& C(u-k_n(u))^{H\wedge1}(v-u)^{H\wedge1}
       +C(v-u)^{2\rho}
       \big\|[U^n]_{C^\rho([u,v])}[B]_{C^\rho([u,v])}\big\|_{L^q(\Omega)}.\label{eq:S4-first-cell-input}
\end{align}
By \cref{eq:B-local-holder}, we have
\begin{align} \big\|&[U^n]_{C^\rho([u,v])}[B]_{C^\rho([u,v])}\big\|_{L^q(\Omega)} \notag\\=&\big\|[b(U_{k_n(u)}^n)(\cdot-u)+\sigma(U_{k_n(u)}^n)(B_\cdot-B_u)]_{C^\rho([u,v])} [B]_{C^\rho([u,v])}\big\|_{L^q(\Omega)}\notag\\
 \le& C\Big((v-u)^{1-\rho}\big\|[B]_{C^\rho([u,v])}\big\|_{L^q(\Omega)} +\big\|[B]_{C^\rho([u,v])}\big\|_{L^{2q}(\Omega)}^2\Big)\notag\\
 \le& C\big((v-u)^{1+(H\wedge1)-2\rho}+(v-u)^{2(H\wedge1)-2\rho}\big).\label{eq:S4-first-cell-holder}
\end{align}
Substituting \cref{eq:S4-first-cell-holder} into \cref{eq:S4-first-cell-input}, we obtain
\begin{align} \label{eq:S4-first-cell}\|\cH_{1,u,v}\|_{L^q(\Omega)}
 \le& C\big((u-k_n(u))^{H\wedge1}(v-u)^{H\wedge1}
       +(v-u)^{1+(H\wedge1)}+(v-u)^{2(H\wedge1)}\big)\notag\\
 \le& C\big((u-k_n(u))^{H\wedge1}(v-u)^{H\wedge1}
       +(v-u)^{2(H\wedge1)}\big).
\end{align}
By \cref{lem:mesh-gluing}, we have
\begin{align}\label{eq:S4-first-calculation}
 \|\cH_{1,s,t}\|_{L^q(\Omega)}
 \le C\bigl(n^{-(H\wedge1)}(t-s)^{H\wedge1}+n^{1-2(H\wedge1)}(t-s)\bigr)
 \le Cn^{-\bigl((2H-1)\wedge1\bigr)}(t-s)^{\frac{1}{2}},
\end{align}
which gives \cref{eq:S4-first-estimate}.

Now we prove \cref{eq:S4-second-estimate}. If $\iota=1$, then $Y^n=U^n$.  We can write
\begin{align}
 \cH_{2,s,t}
 =&\int_s^t\nabla\sigma(Y_{k_n(r)}^n)
       [Y_r^n-Y_{k_n(r)}^n-\sigma(Y_{k_n(r)}^n)(B_r-B_{k_n(r)})]\,dB_r\notag\\*
 &\quad+\frac{1}{2}\int_s^t\nabla^2\sigma(Y_{k_n(r)}^n)
       [\sigma(Y_{k_n(r)}^n)(B_r-B_{k_n(r)}),\sigma(Y_{k_n(r)}^n)(B_r-B_{k_n(r)})]\,dB_r\notag\\*
 &\quad+\int_s^t R_{k_n(r),r}\,dB_r\notag\\
 =&\int_s^t\nabla\sigma(Y_{k_n(r)}^n)[b(Y_{k_n(r)}^n)](r-k_n(r))\,dB_r\nonumber\\
 &\qquad+\Big(\int_s^t\nabla\sigma(Y_{k_n(r)}^n)\Bigl[
       \int_{k_n(r)}^r\nabla\sigma(Y_{k_n(r)}^n)
       [\sigma(Y_{k_n(r)}^n)(B_u-B_{k_n(r)})]\,dB_u\Bigr]\,dB_r\notag\\
 &\qquad+\frac{1}{2}\int_s^t\nabla^2\sigma(Y_{k_n(r)}^n)
       [\sigma(Y_{k_n(r)}^n)(B_r-B_{k_n(r)}),\sigma(Y_{k_n(r)}^n)(B_r-B_{k_n(r)})]\,dB_r\Big)\notag\\
 &\quad+\int_s^t R_{k_n(r),r}\,dB_r
       \eqqcolon J_{s,t}+ N_{s,t}+K_{s,t}.\label{eq:S4-decomposition}
\end{align}
For $J_{s,t}$, we first apply \cref{eq:discrete-young-lp} with accordingly taking $
 f_r=\nabla\sigma(Y_r^n)[b(Y_r^n)],
 g_r=\int_0^r(v-k_n(v))\,dB_v$ and  \cref{holder-x-b}. Notice  
\begin{equation}\label{eq:Gaussian-mixed-coefficient}
 \|f\|_{C^{\alpha(H\wedge1)}([0,1];L^{2q}(\Omega))}
 \le C\bigl(1+[Y^n]_{C^{H\wedge1}([0,1];L^{2q}(\Omega))}^\alpha\bigr)
 \le C.
\end{equation}
 \cref{eq:weighted-gaussian-increment} shows
\begin{equation}\label{eq:Gaussian-mixed-increment}
 [g]_{C^{H\wedge1}([0,1];L^{2q}(\Omega))}\le Cn^{-1}.
\end{equation}
By \cref{eq:discrete-young-lp}, \cref{eq:Gaussian-mixed-coefficient} and \cref{eq:Gaussian-mixed-increment}, we have
\begin{align*} \big\|&J_{s,t}\big\|_{L^q(\Omega)}
 =\big\|\int_s^t f_{k_n(r)}\,dg_r\big\|_{L^q(\Omega)}\notag\\
 \le&Cn^{-1}\big((t-s)^{H\wedge1}
       +n^{1-\big(((1+\alpha)(H\wedge1)-\varepsilon)\wedge1\big)}(t-s)^{(1+\alpha)(H\wedge1)}\big)
 \le Cn^{-\bigl(((1+\alpha)(H\wedge1)-\varepsilon)\wedge1\bigr)}(t-s)^{H\wedge1}.
\end{align*}
By expanding $N_{s,t}$ componentwise, we have
\begin{align} N_{s,t}
 =&\sum_{i,j,\ell=1}^{d_0}\int_s^t\Big(
       \big(\nabla\sigma_\ell\,\nabla\sigma_j\,\sigma_i\big)(Y_{k_n(r)}^n)
       \int_{k_n(r)}^r(B_u^i-B_{k_n(r)}^i)\,dB_u^j\notag\\
 &\qquad+\frac{1}{2}\big(\nabla^2\sigma_\ell[\sigma_i,\sigma_j]\big)(Y_{k_n(r)}^n)
       (B_r^i-B_{k_n(r)}^i)(B_r^j-B_{k_n(r)}^j)\Big)\,dB_r^\ell\notag\\
 =&\sum_{i,j,\ell=1}^{d_0}\int_s^t\Big(
       \big(\nabla\sigma_\ell\,\nabla\sigma_j\,\sigma_i\big)(Y_{k_n(r)}^n)
       \int_{k_n(r)}^r(B_u^i-B_{k_n(r)}^i)\,dB_u^j\notag\\
 &\qquad+\frac{1}{2}(\nabla^2\sigma_\ell[\sigma_i,\sigma_j])(Y_{k_n(r)}^n)\big(\int_{k_n(r)}^r(B_u^i-B_{k_n(r)}^i)\,dB_u^j
       +\int_{k_n(r)}^r(B_u^j-B_{k_n(r)}^j)\,dB_u^i\big)\Big)\,dB_r^\ell\notag\\
 =&\sum_{i,j,\ell=1}^{d_0}\int_s^t
       (\nabla\sigma_\ell\,\nabla\sigma_j\,\sigma_i
       +\nabla^2\sigma_\ell[\sigma_i,\sigma_j])(Y_{k_n(r)}^n)\big(\int_{k_n(r)}^r(B_u^i-B_{k_n(r)}^i)\,dB_u^j\big)\,dB_r^\ell\notag\\
 \eqqcolon&\sum_{i,j,\ell=1}^{d_0}\int_s^t h_{k_n(r)}^{ij\ell}\,du_r^{ij\ell},\label{eq:Gaussian-triple-factorization}
\end{align}
where for $i,j,\ell\in\{1,\ldots,d_0\}$ and $0\le r\le1$,
\begin{equation*}
 h_r^{ij\ell}
 =\big(\nabla\sigma_\ell\,\nabla\sigma_j\,\sigma_i
       +\nabla^2\sigma_\ell[\sigma_i,\sigma_j]\big)(Y_r^n), \quad u_r^{ij\ell}=\int_0^r\int_{k_n(u)}^u(B_v^i-B_{k_n(u)}^i)\,dB_v^j\,dB_u^\ell.
\end{equation*}
From \cref{holder-x-b} and \cref{eq:triple-increment}, we have
\begin{equation*}
 \|h^{ij\ell}\|_{C^{H\wedge1}([0,1];L^{2q}(\Omega))}
 \le C\bigl(1+[Y^n]_{C^{H\wedge1}([0,1];L^{2q}(\Omega))}\bigr)
 \le C, [u^{ij\ell}]_{C^{\frac{1}{2}}([0,1];L^{2q}(\Omega))}\le Cn^{-2(H\wedge1)}.
\end{equation*}
 %
Now applying \cref{eq:discrete-young-lp} 
gives
\begin{align} \|N_{s,t}\|_{L^q(\Omega)}
 \le&\sum_{i,j,\ell=1}^{d_0}
       \|\int_s^t h_{k_n(r)}^{ij\ell}\,du_r^{ij\ell}\|_{L^q(\Omega)}\notag
\notag\\ \le& Cn^{-2(H\wedge1)}\bigl((t-s)^{\frac{1}{2}}+(t-s)^{(H\wedge1)+\frac{1}{2}}\bigr)
 \le Cn^{-2(H\wedge1)}(t-s)^{\frac{1}{2}}.\notag
\end{align}

Hence 
\begin{align}\label{eq:S4-joint-estimate} \|J_{s,t}\|_{L^q(\Omega)}+\|N_{s,t}\|_{L^q(\Omega)}
 \le& Cn^{-\bigl(((1+\alpha)(H\wedge1)-\varepsilon)\wedge1\bigr)}(t-s)^{H\wedge1}
       +Cn^{-2(H\wedge1)}(t-s)^{\frac{1}{2}}\nonumber\\
 \le& Cn^{-\bigl(((1+\alpha)(H\wedge1)-\varepsilon)\wedge1\bigr)}(t-s)^{\frac{1}{2}}.
\end{align}

For $K_{s,t}$, we apply \cref{lem:mesh-gluing}.
For $0\le u<v\le1$ with $v\le k_n(u)+\frac{1}{n}$, by \cref{young-le}, H\"older's inequality, \cref{eq:S4-remainder-holder} and \cref{eq:B-local-holder}, using $R_{k_n(u),k_n(u)}=0$, we have
\begin{align}
 \|&K_{u,v}\|_{L^q(\Omega)}
 \notag\\=&\big\|R_{k_n(u),u}(B_v-B_u)
       +\int_u^v\big(R_{k_n(u),r}-R_{k_n(u),u}\big)\,dB_r\big\|_{L^q(\Omega)}\notag\\
 \le&C\big\|[R_{k_n(u),\cdot}]_{C^\rho([k_n(u),k_n(u)+\frac{1}{n}])}\big\|_{L^{2q}(\Omega)}
       \big\|[B]_{C^\rho([u,v])}\big\|_{L^{2q}(\Omega)}\big((u-k_n(u))^\rho(v-u)^\rho+(v-u)^{2\rho}\big)\notag\\
 \le& Cn^{-1}\big((u-k_n(u))^\rho(v-u)^\rho+(v-u)^{2\rho}\big).\label{eq:S4-remainder-cell}
\end{align}
By \cref{lem:mesh-gluing}, we have
\begin{align}\label{eq:S4-remainder-target}
 \|K_{s,t}\|_{L^q(\Omega)}
 \le& Cn^{-1}\big(n^{-\rho}(t-s)^\rho
       +(t-s)((t-s)\wedge\frac{1}{n})^{2\rho-1}\big)
 \le Cn^{-1}(t-s)^{\frac{1}{2}}.
\end{align}
Substituting \cref{eq:S4-joint-estimate} and \cref{eq:S4-remainder-target} into \cref{eq:S4-decomposition}, we have
\begin{align*}
 \|\cH_{2,s,t}\|_{L^q(\Omega)}
 \le&\|J_{s,t}\|_{L^q(\Omega)}+\|N_{s,t}\|_{L^q(\Omega)}+\|K_{s,t}\|_{L^q(\Omega)}
 \le C\big(n^{-\big(((1+\alpha)(H\wedge1)-\varepsilon)\wedge1\big)}+n^{-1}\big)(t-s)^{\frac{1}{2}}\nonumber\\
 \le&Cn^{-\big(((1+\alpha)(H\wedge1)-\varepsilon)\wedge1\big)}(t-s)^{\frac{1}{2}},
\end{align*}
which gives \cref{eq:S4-second-estimate}.
\end{proof}

\subsection{Proof of the main theorem}\label{sec:main-proof}
Finally we are ready to give 
\begin{proof}[Proof of \cref{thm:main}]
Take $q_0=p+\frac{4}{2\rho-1}$. Since $q_0>p$, we have
\begin{align}\label{us:supremum}
 \|X-U^n\|_{C^{\frac{1}{2}}([0,1];L^p(\Omega))}
 \le\|X-U^n\|_{C^{\frac{1}{2}}([0,1];L^{q_0}(\Omega))}.
\end{align}
For integers $j\ge0$, set
\begin{align}\label{eq:main-moment-orders}
 q_j=q_0+\frac{j}{j+1}.
\end{align}
We apply \cref{us:drift-target} and \cref{us:S-holder} with $(p_1,p_2)=(q_j,q_{j+1})$. For $L\ge1$ and $0\le s<t\le1$ with $t-s\le c_0L^{-\frac{1}{\rho}}$, by \cref{us:error-identity}, \cref{us:drift-target} and \cref{us:S-holder}, using $q_j\le q_0+1$, 
\begin{align*}
 \|X&-U^n\|_{C^{\frac{1}{2}}([s,t];L^{q_j}(\Omega))}
 \\\le&\|X_s-U_s^n\|_{L^{q_j}}+2[X-U^n]_{C^{\frac{1}{2}}([s,t];L^{q_j}(\Omega))}\\
 \le&\|X_s-U_s^n\|_{L^{q_j}(\Omega)}
       +2\sum_{i=1}^4\big[S^i_{0,\cdot}\big]_{C^{\frac{1}{2}}([s,t];L^{q_j}(\Omega))}\\
 \le&\|X_s-U_s^n\|_{L^{q_j}(\Omega)}
       +C(t-s)^{\frac{1}{2}-(1-\alpha)H}\Big(\|X_s-U_s^n\|_{L^{q_j}(\Omega)}
       +(t-s)^{\frac{1}{2}}[X-U^n]_{C^{\frac{1}{2}}([s,t];L^{q_j}(\Omega))}\Big)\\
 &\quad+CL(t-s)^{\rho-\frac{1}{2}}\Big(\|X_s-U_s^n\|_{L^{q_j}(\Omega)}
       +(t-s)^{\frac{1}{2}}[X-U^n]_{C^{\frac{1}{2}}([s,t];L^{q_j}(\Omega))}\Big)\\
 &\quad+C\sum_{i\in\{2,4\}}\big[S^i_{0,\cdot}\big]_{C^{\frac{1}{2}}([0,1];L^{q_0+1}(\Omega))} +C\big((j+1)(j+2)\big)^{c_1}e^{-\frac{c_2L^2}{(j+1)(j+2)}}
       \|X-U^n\|_{C^{\frac{1}{2}}([0,1];L^{q_{j+1}}(\Omega))}\\
 \le& C\big(1+(t-s)^{\frac{1}{2}-(1-\alpha)H}+L(t-s)^{\rho-\frac{1}{2}}\big)
       \|X_s-U_s^n\|_{L^{q_j}(\Omega)}\\
 &\quad+C\big((t-s)^{1-(1-\alpha)H}+L(t-s)^\rho\big)
       [X-U^n]_{C^{\frac{1}{2}}([s,t];L^{q_j}(\Omega))}\\
 &\quad+C\sum_{i\in\{2,4\}}\big[S^i_{0,\cdot}\big]_{C^{\frac{1}{2}}([0,1];L^{q_0+1}(\Omega))}+C\big((j+1)(j+2)\big)^{c_1}e^{-\frac{c_2L^2}{(j+1)(j+2)}}
       \|X-U^n\|_{C^{\frac{1}{2}}([0,1];L^{q_{j+1}}(\Omega))}.
\end{align*}
We now fix $c_{\ast}\in(0,c_0]$ small enough so that, for $t-s\le c_{\ast}L^{-\frac{1}{\rho}}$,
\begin{align*}
 C\bigl((t-s)^{1-(1-\alpha)H}+L(t-s)^\rho\bigr)
 \le& C\bigl(c_{\ast}^{1-(1-\alpha)H}L^{-\frac{1-(1-\alpha)H}{\rho}}+c_{\ast}^\rho\bigr)
 \le C\bigl(c_{\ast}^{1-(1-\alpha)H}+c_{\ast}^\rho\bigr)\le\frac{1}{2}.
\end{align*}
Therefore, we have
\begin{align*}
 \|&X-U^n\|_{C^{\frac{1}{2}}([s,t];L^{q_j}(\Omega))}
 \\\le& CL^{\frac{1}{2\rho}}\|X_s-U_s^n\|_{L^{q_j}(\Omega)}
       +\frac{1}{2}\|X-U^n\|_{C^{\frac{1}{2}}([s,t];L^{q_j}(\Omega))}\\
 &\quad+C\sum_{i\in\{2,4\}}\big[S^i_{0,\cdot}\big]_{C^{\frac{1}{2}}([0,1];L^{q_0+1}(\Omega))}+C\big((j+1)(j+2)\big)^{c_1}e^{-\frac{c_2L^2}{(j+1)(j+2)}}
       \|X-U^n\|_{C^{\frac{1}{2}}([0,1];L^{q_{j+1}}(\Omega))}.
\end{align*}
For $t-s\le c_{\ast}L^{-\frac{1}{\rho}}$, we obtain
\begin{align}\label{us:local-target}
 \|X-U^n\|_{C^{\frac{1}{2}}([s,t];L^{q_j}(\Omega))}
 \le& CL^{\frac{1}{2\rho}}\|X_s-U_s^n\|_{L^{q_j}(\Omega)}
       +C\sum_{i\in\{2,4\}}\big[S^i_{0,\cdot}\big]_{C^{\frac{1}{2}}([0,1];L^{q_0+1}(\Omega))}\nonumber\\
 &\quad+C\big((j+1)(j+2)\big)^{c_1}e^{-\frac{c_2L^2}{(j+1)(j+2)}}
       \|X-U^n\|_{C^{\frac{1}{2}}([0,1];L^{q_{j+1}}(\Omega))}.
\end{align}

Let $m=\lceil c_{\ast}^{-1}L^{\frac{1}{\rho}}\rceil$ and $t_k=\frac{k}{m}$ for $k=0,\ldots,m$.
For $k\in\{1,\ldots,m-1\}$, by \cref{us:local-target} on $[t_k,t_{k+1}]$, we have
\begin{align}
 \|&X-U^n\|_{C^{\frac{1}{2}}([0,t_{k+1}];L^{q_j}(\Omega))}
 \notag\\\le&\|X-U^n\|_{C^{\frac{1}{2}}([0,t_k];L^{q_j}(\Omega))}
       +\|X-U^n\|_{C^{\frac{1}{2}}([t_k,t_{k+1}];L^{q_j}(\Omega))}\notag\\
 \le&\|X-U^n\|_{C^{\frac{1}{2}}([0,t_k];L^{q_j}(\Omega))}
       +CL^{\frac{1}{2\rho}}\|X_{t_k}-U_{t_k}^n\|_{L^{q_j}(\Omega)}\notag\\
 &\quad+C\sum_{i\in\{2,4\}}\big[S^i_{0,\cdot}\big]_{C^{\frac{1}{2}}([0,1];L^{q_0+1}(\Omega))} +C\big((j+1)(j+2)\big)^{c_1}e^{-\frac{c_2L^2}{(j+1)(j+2)}}
       \|X-U^n\|_{C^{\frac{1}{2}}([0,1];L^{q_{j+1}}(\Omega))}\notag\\
 \le& CL^{\frac{1}{2\rho}}\|X-U^n\|_{C^{\frac{1}{2}}([0,t_k];L^{q_j}(\Omega))}+C\sum_{i\in\{2,4\}}\big[S^i_{0,\cdot}\big]_{C^{\frac{1}{2}}([0,1];L^{q_0+1}(\Omega))}\notag\\
 &\quad+C\big((j+1)(j+2)\big)^{c_1}e^{-\frac{c_2L^2}{(j+1)(j+2)}}
       \|X-U^n\|_{C^{\frac{1}{2}}([0,1];L^{q_{j+1}}(\Omega))}.
\label{eq:tj+1}
\end{align}
By iterating \cref{eq:tj+1} and using \cref{us:local-target} on $[0,t_1]$, we obtain
\begin{align} \|&X-U^n\|_{C^{\frac{1}{2}}([0,1];L^{q_j}(\Omega))}
\notag\\
 \le&  \big(CL^{\frac{1}{2\rho}}\big)^{m-1}
       \|X-U^n\|_{C^{\frac{1}{2}}([0,t_1];L^{q_j}(\Omega))}+C\sum_{k=1}^{m-1}\big(CL^{\frac{1}{2\rho}}\big)^{m-1-k}
       \big(\sum_{i\in\{2,4\}}\big[S^i_{0,\cdot}\big]_{C^{\frac{1}{2}}([0,1];L^{q_0+1}(\Omega))}\notag\\
 &\qquad\qquad\qquad\qquad+\big((j+1)(j+2)\big)^{c_1}e^{-\frac{c_2L^2}{(j+1)(j+2)}}
       \|X-U^n\|_{C^{\frac{1}{2}}([0,1];L^{q_{j+1}}(\Omega))}\big)\notag\\
 \le& C\big(CL^{\frac{1}{2\rho}}\big)^m
       \big(|x_0-x_0^n|+\sum_{i\in\{2,4\}}\big[S^i_{0,\cdot}\big]_{C^{\frac{1}{2}}([0,1];L^{q_0+1}(\Omega))}\notag\\
 &\qquad\qquad\qquad\qquad+\big((j+1)(j+2)\big)^{c_1}e^{-\frac{c_2L^2}{(j+1)(j+2)}}
       \|X-U^n\|_{C^{\frac{1}{2}}([0,1];L^{q_{j+1}}(\Omega))}\big)\notag\\
 \le& C\exp\big(CL^{\frac{1}{\rho}}\log(2+L)\big)
       \big(|x_0-x_0^n|+\sum_{i\in\{2,4\}}\big[S^i_{0,\cdot}\big]_{C^{\frac{1}{2}}([0,1];L^{q_0+1}(\Omega))}\notag\\
 &\qquad\qquad\qquad\qquad+\big((j+1)(j+2)\big)^{c_1}e^{-\frac{c_2L^2}{(j+1)(j+2)}}
       \|X-U^n\|_{C^{\frac{1}{2}}([0,1];L^{q_{j+1}}(\Omega))}\big).\label{us:global-chaining-calculation}
\end{align}
We take $L=2^j$. Since $\rho>\frac{1}{2}$, by \cref{us:global-chaining-calculation}, there exists $c>0$ such that, for every $j\ge0$,
\begin{align} \|X-U^n\|_{C^{\frac{1}{2}}([0,1];L^{q_j}(\Omega))}
 \le& C\exp\big(C2^{\frac{j}{\rho}}\log(2+2^j)\big)
       \big(|x_0-x_0^n|+\sum_{i\in\{2,4\}}\big[S^i_{0,\cdot}\big]_{C^{\frac{1}{2}}([0,1];L^{q_0+1}(\Omega))}\big)\notag\\
 &\quad+C\big((j+1)(j+2)\big)^{c_1}
       \exp\big(C2^{\frac{j}{\rho}}\log(2+2^j)-\frac{c_2\,4^j}{(j+1)(j+2)}\big)\notag\\
 &\qquad\times\|X-U^n\|_{C^{\frac{1}{2}}([0,1];L^{q_{j+1}}(\Omega))}\notag\\
 \le& C\exp\big(C(j+1)2^{\frac{j}{\rho}}\big)
       \big(|x_0-x_0^n|+\sum_{i\in\{2,4\}}\big[S^i_{0,\cdot}\big]_{C^{\frac{1}{2}}([0,1];L^{q_0+1}(\Omega))}\big)\notag\\
 &\quad+C\exp\big(-\frac{c\,4^j}{(j+1)^2}\big)
       \|X-U^n\|_{C^{\frac{1}{2}}([0,1];L^{q_{j+1}}(\Omega))}.\label{eq:main-moment-recursion}
\end{align}
For $N\ge1$, iterating \cref{eq:main-moment-recursion}, we have
\begin{align}
 \|X&-U^n\|_{C^{\frac{1}{2}}([0,1];L^{q_0}(\Omega))}
 \notag\\\le& C\big(1+\sum_{j=1}^{N-1}C^j
       \exp\big(C(j+1)2^{\frac{j}{\rho}}-c\sum_{k=0}^{j-1}\frac{4^k}{(k+1)^2}\big)\big)\big(|x_0-x_0^n|+\sum_{i\in\{2,4\}}\big[S^i_{0,\cdot}\big]_{C^{\frac{1}{2}}([0,1];L^{q_0+1}(\Omega))}\big)\notag\\
 &\quad+C^N\exp\big(-c\sum_{j=0}^{N-1}\frac{4^j}{(j+1)^2}\big)
       \|X-U^n\|_{C^{\frac{1}{2}}([0,1];L^{q_N}(\Omega))}\notag\\
 \le& C\big(|x_0-x_0^n|+\sum_{i\in\{2,4\}}\big[S^i_{0,\cdot}\big]_{C^{\frac{1}{2}}([0,1];L^{q_0+1}(\Omega))}\big)+C\exp\big(-\frac{c\,4^{N-1}}{N^2}\big)
       \|X-U^n\|_{C^{\frac{1}{2}}([0,1];L^{q_N}(\Omega))},\label{eq:main-moment-iteration}
\end{align}
where in the second inequality we use $\sum_{j=0}^{N-1}\frac{4^j}{(j+1)^2}\ge\frac{4^{N-1}}{N^2}$ and 
\begin{align}\label{eq:main-moment-series}
 &\sum_{j=1}^{\infty}\exp\big(C(j+1)2^{\frac{j}{\rho}}-\frac{c\,4^{j-1}}{j^2}\big)<\infty.
\end{align}
For the last term in \cref{eq:main-moment-iteration}, by \cref{us:X-global}, \cref{eq:B-local-holder} and \cref{C-rho},  we have
\begin{align}\label{eq:main-higher-moment-bound}
 \|X&-U^n\|_{C^{\frac{1}{2}}([0,1];L^{q_N})}
 \le\|X-U^n\|_{C^{\frac{1}{2}}([0,1];L^{q_0+1}(\Omega))}
\nonumber\\\le& |x_0-x_0^n|+C\big(\big\|[X]_{C^\rho([0,1])}\big\|_{L^{q_0+1}(\Omega)}
       +\big\|[U^n]_{C^\rho([0,1])}\big\|_{L^{q_0+1}(\Omega)}\big)\le |x_0-x_0^n|+C.
\end{align}
Letting $N\to\infty$ in \cref{eq:main-moment-iteration}, we obtain
\begin{align}\label{eq:main-stability}
 \|X-U^n\|_{C^{\frac{1}{2}}([0,1];L^{q_0}(\Omega))}
 \le C\big(|x_0-x_0^n|+\sum_{i\in\{2,4\}}\big[S^i_{0,\cdot}\big]_{C^{\frac{1}{2}}([0,1];L^{q_0+1}(\Omega))}\big).
\end{align}
By \cref{eq:c0}, choose $\varepsilon\in(0,\frac{1}{2})$ such that $\bigl((\frac{1}{2}+\alpha H)\wedge1\bigr)\le\bigl(((1+\alpha)(H\wedge1)-\varepsilon)\wedge1\bigr)$.
Substituting \cref{est:S-2} and \cref{est:S-4} into \cref{eq:main-stability}, using $\big((2H-1)\wedge1\big)\le\big((\frac{1}{2}+\alpha H)\wedge1\big)$, we have
\begin{align*}
 \|X-U^n\|_{C^{\frac{1}{2}}([0,1];L^{q_0}(\Omega))}
 \le& C|x_0-x_0^n|+Cn^{-\big((\frac{1}{2}+\alpha H)\wedge1\big)}\\
 &\quad+C(1-\iota)n^{-\big((2H-1)\wedge1\big)}
       +C\iota n^{-\big(((1+\alpha)(H\wedge1)-\varepsilon)\wedge1\big)}\\
 \le& C\big(|x_0-x_0^n|+(1-\iota)n^{-\big((2H-1)\wedge1\big)}+\iota n^{-\big((\frac{1}{2}+\alpha H)\wedge1\big)}\big).
\end{align*}
By \cref{us:supremum}, we obtain \cref{main:Euler} and \cref{main:full}. The proof is complete.
\end{proof}

\appendix

\section{Auxiliary proofs}
\label{sec:app}
\begin{proof}[Proof of \eqref{eq:discrete-young-lp}]
Let $N\in\mathbb N$ and $s=t_0<\cdots<t_N=t$ satisfy
\begin{equation*}
 \{t_0,\ldots,t_N\}=\{s,t\}\cup
       \Bigl\{\frac{j}{n}:j\in\mathbb Z,\ ns<j<nt\Bigr\},\qquad N\le n.
\end{equation*}
We write
\begin{align*}
 \int_s^t f_{k_n(r)}\,dg_r
 =&\sum_{j=0}^{N-1}f_{k_n(t_j)}(g_{t_{j+1}}-g_{t_j})\\
 =&f_s(g_t-g_s)+(f_{k_n(s)}-f_s)(g_{t_1}-g_s)+(\sum_{j=0}^{N-1}f_{t_j}(g_{t_{j+1}}-g_{t_j})-f_s(g_t-g_s))\\
 \eqqcolon&f_s(g_t-g_s)+(f_{k_n(s)}-f_s)(g_{t_1}-g_s)+I.
\end{align*}
By H\"older's inequality, we have
\begin{align}\label{eq:discrete-increment}
 \|\int_s^t f_{k_n(r)}\,dg_r\|_{L^q}
 \le&\|f_s\|_{L^{q_1}}\|g_t-g_s\|_{L^{q_2}}+\|f_{k_n(s)}-f_s\|_{L^{q_1}}\|g_{t_1}-g_s\|_{L^{q_2}}+\|I\|_{L^q}\nonumber\\
 \le&C\|f\|_{C^0([k_n(s),t];L^{q_1})}
       [g]_{C^\eta([s,t];L^{q_2})}(t-s)^\eta+\|I\|_{L^q}.
\end{align}

For $\|I\|_{L^q}$, we prove by induction on $m\ge1$ that, for every partition $s=u_0<\cdots<u_m=t$,
\begin{align}\label{eq:discrete-young-series}
 &\|\sum_{j=0}^{m-1}f_{u_j}(g_{u_{j+1}}-g_{u_j})-f_s(g_t-g_s)\|_{L^q}
 \le2^{\theta+\eta}[f]_{C^\theta([s,t];L^{q_1})}[g]_{C^\eta([s,t];L^{q_2})}
       (t-s)^{\theta+\eta}\sum_{j=1}^{m-1}j^{-\theta-\eta}.
\end{align}
For $m=1$, the left-hand side is zero. Let $m\ge2$. Assume that \cref{eq:discrete-young-series} holds with $m$ replaced by $m-1$ for every partition $s=v_0<\cdots<v_{m-1}=t$. Now fix a partition $s=u_0<\cdots<u_m=t$ and we prove that \cref{eq:discrete-young-series} holds with $m$. For every $i\in\{1,\ldots,m-1\}$, we have
\begin{align}\label{eq:discrete-split}
 &\|\sum_{j=0}^{m-1}f_{u_j}(g_{u_{j+1}}-g_{u_j})-f_s(g_t-g_s)\|_{L^q}\nonumber\\
 \le&\|\sum_{j=0}^{i-2}f_{u_j}(g_{u_{j+1}}-g_{u_j})
       +f_{u_{i-1}}(g_{u_{i+1}}-g_{u_{i-1}})+\sum_{j=i+1}^{m-1}f_{u_j}(g_{u_{j+1}}-g_{u_j})
       -f_s(g_t-g_s)\|_{L^q}\nonumber\\&\qquad\qquad
       +\|(f_{u_i}-f_{u_{i-1}})(g_{u_{i+1}}-g_{u_i})\|_{L^q}=:R_1+R_2.
\end{align}
The induction hypothesis for $u_0,\ldots,u_{i-1},u_{i+1},\ldots,u_m$ gives
\begin{align}\label{eq:discrete-coarse}
 R_1\le&2^{\theta+\eta}[f]_{C^\theta([s,t];L^{q_1})}[g]_{C^\eta([s,t];L^{q_2})}
       (t-s)^{\theta+\eta}\sum_{j=1}^{m-2}j^{-\theta-\eta}.
\end{align}
For $R_2$, 
by H\"older's inequality, we have
\begin{align}\label{eq:discrete-removal}
R_2
 \le&\|f_{u_i}-f_{u_{i-1}}\|_{L^{q_1}}
       \|g_{u_{i+1}}-g_{u_i}\|_{L^{q_2}}
 \le [f]_{C^\theta([s,t];L^{q_1})}[g]_{C^\eta([s,t];L^{q_2})}
       (u_i-u_{i-1})^\theta(u_{i+1}-u_i)^\eta\nonumber\\
 \le&[f]_{C^\theta([s,t];L^{q_1})}[g]_{C^\eta([s,t];L^{q_2})}
       (u_{i+1}-u_{i-1})^{\theta+\eta}.
\end{align}

Choose $i\in\{1,\ldots,m-1\}$ such that
\begin{equation}\label{eq:discrete-point}
 u_{i+1}-u_{i-1}
 \le\frac{1}{m-1}\sum_{j=1}^{m-1}(u_{j+1}-u_{j-1})
 \le\frac{2(t-s)}{m-1}.
\end{equation}
By \cref{eq:discrete-coarse}, \cref{eq:discrete-removal} and \cref{eq:discrete-point}, we have 
\begin{align*}
\|\sum_{j=0}^{m-1}f_{u_j}(g_{u_{j+1}}-g_{u_j})-f_s(g_t-g_s)\|_{L^q}
 \le&2^{\theta+\eta}[f]_{C^\theta([s,t];L^{q_1})}[g]_{C^\eta([s,t];L^{q_2})}
       (t-s)^{\theta+\eta}\sum_{j=1}^{m-2}j^{-\theta-\eta}\\
 &\quad+[f]_{C^\theta([s,t];L^{q_1})}[g]_{C^\eta([s,t];L^{q_2})}
     (\frac{2(t-s)}{m-1})^{\theta+\eta}\\
 =&2^{\theta+\eta}[f]_{C^\theta([s,t];L^{q_1})}[g]_{C^\eta([s,t];L^{q_2})}
       (t-s)^{\theta+\eta}\sum_{j=1}^{m-1}j^{-\theta-\eta},
\end{align*}
which shows \cref{eq:discrete-young-series}.

We take $m=N$ and $(u_0,\ldots,u_N)=(t_0,\ldots,t_N)$.
Since $\gamma\le1$ and $\gamma<\theta+\eta$, we see
\begin{align}\label{eq:discrete-young-power-sum}
 \sum_{j=1}^{N-1}j^{-\theta-\eta}
 =&\sum_{j=1}^{N-1}j^{1-\gamma}j^{-(1+\theta+\eta-\gamma)}
 \le N^{1-\gamma}\sum_{j=1}^{\infty}j^{-(1+\theta+\eta-\gamma)} 
 \le CN^{1-\gamma}\le Cn^{1-\gamma}.
\end{align}
Substituting \cref{eq:discrete-young-power-sum} into \cref{eq:discrete-young-series} and then into \cref{eq:discrete-increment}, we obtain \cref{eq:discrete-young-lp}.
\end{proof}
\begin{proof}[Proof of \cref{lem:sewing-2}]
\textup{(i)} \cref{eq:sew:A_bound} follows from \cite[Lemma 2.2]{GG} with $M=1$.\\
\textup{(ii)} The proof is similar to that of \cite[Lemma 2.2]{GG}. For \cref{eq:sew:two-power-bound}, fix $(s,t)\in[S,T]^2_0$. By the $L^q$-continuity of $\mathcal A$, we have
\begin{align}\label{eq:sew:boundary-decomposition}
 &\|\mathcal A_t-\mathcal A_s\|_{L^q(\Omega)}
 =\lim_{N\to\infty}\|\sum_{j=0}^{N-1}
       (\mathcal A_{s+\frac{t-s}{2^j}}
       -\mathcal A_{s+\frac{t-s}{2^{j+1}}})\|_{L^q(\Omega)}
 \le\sum_{j=0}^{\infty}\|
       \mathcal A_{s+\frac{t-s}{2^j}}
       -\mathcal A_{s+\frac{t-s}{2^{j+1}}}\|_{L^q(\Omega)}.
\end{align}
Note that $\bigl(s+\frac{t-s}{2^{j+1}},\,s+\frac{t-s}{2^j}\bigr)\in[S,T]^2_1$ for $j\ge0$. It remains to estimate $\mathcal A_v-\mathcal A_u$ for $(u,v)\in[S,T]^2_1$. For $(u,v)\in[S,T]^2_1$, set
\begin{equation*}
 \widetilde A_{u,v}=A_{u,v}-\E^{2u-v}(f_v-f_u).
\end{equation*}
For a two-parameter map $F$ and $m\in\mathbb N_0$, set
\begin{equation*}
 S_m(F)=\sum_{j=0}^{2^m-1}
       F_{u+\frac{j(v-u)}{2^m},\,u+\frac{(j+1)(v-u)}{2^m}}.
\end{equation*}
For integers $N>M\ge1$, by the definitions of $\delta A$ and $\widetilde A$, we have
\begin{align} \mathcal A_v-\mathcal A_u
 =&S_N(A)+\sum_{j=0}^{2^N-1}(
       \mathcal A_{u+\frac{(j+1)(v-u)}{2^N}}
       -\mathcal A_{u+\frac{j(v-u)}{2^N}}
       -A_{u+\frac{j(v-u)}{2^N},\,u+\frac{(j+1)(v-u)}{2^N}})\notag\\
 =&S_M(A)-\sum_{m=M}^{N-1}(S_m(A)-S_{m+1}(A))
       +(\mathcal A_v-\mathcal A_u-S_N(A))\notag\\
 =&S_M(\widetilde A)+S_M(A-\widetilde A)
       -\sum_{m=M}^{N-1}(S_m(A)-S_{m+1}(A)) +(\mathcal A_v-\mathcal A_u-S_N(A))\notag\\
 =&\widetilde A_{u,v}
       -\sum_{m=0}^{M-1}\bigl(S_m(\widetilde A)-S_{m+1}(\widetilde A)\bigr)
       +S_M(A-\widetilde A)\notag\\
 &\quad-\sum_{m=M}^{N-1}\bigl(S_m(A)-S_{m+1}(A)\bigr)
       +\bigl(\mathcal A_v-\mathcal A_u-S_N(A)\bigr)
 =:I_1-I_2+I_3-I_4+I_5.\label{eq:sew:increment-decomposition}
\end{align}
For $I_1$, by \cref{sew:A-two-powers}, we have
\begin{align}\label{eq:sew:initial-size}
 \|I_1\|_{L^q(\Omega)}
 \le&C_4(v-u)^{\frac{1}{2}+\eps_4}+C_5(v-u)^{\frac{1}{2}-\eps_5}.
\end{align}
For $I_2$, by \cite[(2.10)]{GG} with the filtration $(\cF_{u+\frac{j(v-u)}{2^m}})_{j=-1}^{2^m}$ for each $m\in\{0,\ldots,M-1\}$ and \cref{eq:conditional-centering}, we have
\begin{align} \|I_2\|_{L^q(\Omega)}
 \le &\sum_{m=0}^{M-1}\|\sum_{j=0}^{2^m-1}
       \delta \widetilde A_{u+\frac{j(v-u)}{2^m},\,u+\frac{(2j+1)(v-u)}{2^{m+1}},\,u+\frac{(j+1)(v-u)}{2^m}}\|_{L^q(\Omega)}\notag\\
 \le&\sum_{m=0}^{M-1}\sum_{j=0}^{2^m-1}
      \|\E^{u+\frac{(j-1)(v-u)}{2^m}}
       \delta \widetilde A_{u+\frac{j(v-u)}{2^m},\,u+\frac{(2j+1)(v-u)}{2^{m+1}},\,u+\frac{(j+1)(v-u)}{2^m}}\|_{L^q(\Omega)}\notag\\
 &\quad+C\sum_{m=0}^{M-1}(\sum_{j=0}^{2^m-1}
    \|\delta \widetilde A_{u+\frac{j(v-u)}{2^m},\,u+\frac{(2j+1)(v-u)}{2^{m+1}},\,u+\frac{(j+1)(v-u)}{2^m}}\|_{L^q(\Omega)}^2
     )^{\frac{1}{2}}
 =:II_1+II_2.\label{eq:sew:delta-sum-input}
\end{align}
Note that for $(u,w,v)\in\overline{[S,T]}^3_1$, we have
\begin{align}\label{eq:sew:corrected-defect}
 \E^{2u-v}\delta\widetilde A_{u,w,v}
 =&\E^{2u-v}\delta A_{u,w,v}
       -\E^{2u-v}\bigl[(f_v-f_u)-(f_w-f_u)-(f_v-f_w)\bigr]
 =\E^{2u-v}\delta A_{u,w,v}.
\end{align}
For $II_1$, by \cref{eq:sew:corrected-defect} and \cref{sew:deltaA}, we have
\begin{align}\label{eq:sew:conditional-sum-bound}
 II_1
 \le&C_2\sum_{m=0}^{M-1}\sum_{j=0}^{2^m-1}(\frac{v-u}{2^m})^{1+\eps_2}
 =C_2(v-u)^{1+\eps_2}\sum_{m=0}^{M-1}2^{-m\eps_2}.
\end{align}
For $II_2$, by \cref{sew:A-two-powers}, we have
\begin{align} II_2
 \le&C\sum_{m=0}^{M-1}(\sum_{j=0}^{2^m-1}(
       \|\widetilde A_{u+\frac{j(v-u)}{2^m},\,u+\frac{(j+1)(v-u)}{2^m}}\|_{L^q(\Omega)}+\|\widetilde A_{u+\frac{j(v-u)}{2^m},\,u+\frac{(2j+1)(v-u)}{2^{m+1}}}\|_{L^q(\Omega)}
     \notag  \\
 &\qquad+\|\widetilde A_{u+\frac{(2j+1)(v-u)}{2^{m+1}},\,u+\frac{(j+1)(v-u)}{2^m}}\|_{L^q(\Omega)}
      )^2)^{\frac{1}{2}}\notag\\
 \le&C(v-u)^{\frac{1}{2}}\sum_{m=0}^{M-1}
     (C_4(\frac{v-u}{2^m})^{\eps_4}
       +C_5(\frac{v-u}{2^m})^{-\eps_5}).\label{eq:sew:dyadic-size}
\end{align}
Substituting \cref{eq:sew:conditional-sum-bound} and \cref{eq:sew:dyadic-size} into \cref{eq:sew:delta-sum-input}, we have
\begin{align}\label{eq:sew:delta-sum-bound}
 \|I_2\|_{L^q(\Omega)}
 \le&C_2(v-u)^{1+\eps_2}\sum_{m=0}^{M-1}2^{-m\eps_2} +C(v-u)^{\frac{1}{2}}\sum_{m=0}^{M-1}
       (C_4(\frac{v-u}{2^m})^{\eps_4}
       +C_5(\frac{v-u}{2^m})^{-\eps_5}).
\end{align}
For $I_3$, by \cite[(2.10)]{GG} with the filtration $(\cF_{u+\frac{j(v-u)}{2^M}})_{j=-1}^{2^M}$, \cref{eq:conditional-contraction} and \cref{sew:f}, we have
\begin{align} \|I_3\|_{L^q(\Omega)}
 =&\|\sum_{j=0}^{2^M-1}\E^{u+\frac{(j-1)(v-u)}{2^M}}
       (f_{u+\frac{(j+1)(v-u)}{2^M}}-f_{u+\frac{j(v-u)}{2^M}})\|_{L^q(\Omega)}\notag\\
 \le&\|f_v-f_u\|_{L^q(\Omega)}+\|\sum_{j=0}^{2^M-1}
       (I-\E^{u+\frac{(j-1)(v-u)}{2^M}})
       (f_{u+\frac{(j+1)(v-u)}{2^M}}-f_{u+\frac{j(v-u)}{2^M}})\|_{L^q(\Omega)}\notag\\
 \le&\|f_v-f_u\|_{L^q(\Omega)}
       +C(\sum_{j=0}^{2^M-1}\|
       (I-\E^{u+\frac{(j-1)(v-u)}{2^M}})
       (f_{u+\frac{(j+1)(v-u)}{2^M}}-f_{u+\frac{j(v-u)}{2^M}})\|_{L^q(\Omega)}^2
       )^{\frac{1}{2}}\notag\\
 \le&C_f(v-u)^{\frac{1}{2}-\eta}
       +CC_f2^{\frac M2}(\frac{v-u}{2^M})^{\frac{1}{2}-\eta}
 \le CC_f(\frac{v-u}{2^M})^{-\eta}(v-u)^{\frac{1}{2}}.\label{eq:sew:corrected-endpoint-bound}
\end{align}
For $I_4$, arguing as for $I_2$, we have
\begin{align} \|I_4\|_{L^q(\Omega)}
 \le&\sum_{m=M}^{N-1}\|S_m(A)-S_{m+1}(A)\|_{L^q(\Omega)}
 =\sum_{m=M}^{N-1}\|\sum_{j=0}^{2^m-1}
       \delta A_{u+\frac{j(v-u)}{2^m},\,u+\frac{(2j+1)(v-u)}{2^{m+1}},\,u+\frac{(j+1)(v-u)}{2^m}}\|_{L^q(\Omega)}\notag\\
 \le&C_2(v-u)^{1+\eps_2}\sum_{m=M}^{N-1}2^{-m\eps_2}
       +CC_1(v-u)^{\frac{1}{2}+\eps_1}\sum_{m=M}^{N-1}2^{-m\eps_1}.\label{eq:sew:delta-sum-fine}
\end{align}
For $I_5$, by \cref{sew:A-A}, we have
\begin{align}\label{eq:sew:approximation-sum-bound}
\|I_5\|_{L^q(\Omega)}
 \le&\sum_{j=0}^{2^N-1}\|
       \mathcal A_{u+\frac{(j+1)(v-u)}{2^N}}
       -\mathcal A_{u+\frac{j(v-u)}{2^N}}
       -A_{u+\frac{j(v-u)}{2^N},\,u+\frac{(j+1)(v-u)}{2^N}}\|_{L^q(\Omega)}\nonumber\\
 \le&C_3\,2^N(\frac{v-u}{2^N})^{1+\eps_3}
 = C_3(v-u)^{1+\eps_3}2^{-N\eps_3}.
\end{align}
Taking $L^q$-norms in \cref{eq:sew:increment-decomposition} and substituting \cref{eq:sew:initial-size}, \cref{eq:sew:delta-sum-bound}, \cref{eq:sew:corrected-endpoint-bound}, \cref{eq:sew:delta-sum-fine} and \cref{eq:sew:approximation-sum-bound}, we have
\begin{align} \|\mathcal A_v-\mathcal A_u\|_{L^q(\Omega)}
 \le&C(v-u)^{\frac{1}{2}}[
       \sum_{m=0}^{M-1}(C_4(\frac{v-u}{2^m})^{\eps_4}
       +C_5(\frac{v-u}{2^m})^{-\eps_5})\notag\\
 &\qquad+C_1\sum_{m=M}^{N-1}(\frac{v-u}{2^m})^{\eps_1}
       +C_f(\frac{v-u}{2^M}\Big)^{-\eta}]\label{eq:sew:dyadic-reduction}\\
 &\quad+C_2(v-u)^{1+\eps_2}\sum_{m=0}^{N-1}2^{-m\eps_2}
       +C_3(v-u)^{1+\eps_3}2^{-N\eps_3}.\notag
\end{align}
Letting $N\to\infty$ in \cref{eq:sew:dyadic-reduction}, using \cref{eq:sew:A_bound} and taking the infimum over $M\ge1$, we have %
\begin{align} \|\mathcal A_v-\mathcal A_u\|_{L^q(\Omega)}
 \le&\inf_{M\ge1}\min\Big((K_1C_1(v-u)^{\frac{1}{2}+\eps_1}
       +K_2C_2(v-u)^{1+\eps_2}),\notag\\
 &\quad\big(C(v-u)^{\frac{1}{2}}[
       C_1(\frac{v-u}{2^M})^{\eps_1}
       +C_5(\frac{v-u}{2^M})^{-\eps_5}
       +C_f(\frac{v-u}{2^M})^{-\eta}]\notag\\
 &\qquad+CC_4(v-u)^{\frac{1}{2}+\eps_4}
       +\frac{C_2(v-u)^{1+\eps_2}}{1-2^{-\eps_2}})\Big)\notag\\
 \le&C[(v-u)^{\frac{1}{2}}\inf_{M\ge1}\min\big(
       C_1(v-u)^{\eps_1},
       C_1(\frac{v-u}{2^M})^{\eps_1}+C_5(\frac{v-u}{2^M})^{-\eps_5}
       +C_f(\frac{v-u}{2^M})^{-\eta}\big)\notag\\
 &\qquad
       +C_4(v-u)^{\frac{1}{2}+\eps_4}
       +C C_2(v-u)^{1+\eps_2}].\label{eq:sew:series-reduction}
\end{align}
For the infimum in \cref{eq:sew:series-reduction}, we prove
\begin{align}\label{eq:sew:corrected-short}
 \inf_{M\ge1}\min\big(C_1(v-u)^{\eps_1},
       C_1(\frac{v-u}{2^M})^{\eps_1}
       &+C_5(\frac{v-u}{2^M})^{-\eps_5}
       +C_f(\frac{v-u}{2^M})^{-\eta}\big)\nonumber\\
 \le&C\inf_{r>0}\big(C_1r^{\eps_1}+C_5r^{-\eps_5}+C_fr^{-\eta}\big).
\end{align}
For $r>0$, if $r\le\frac{v-u}{2}$, choose $M\ge1$ such that $r\le\frac{v-u}{2^M}<2r$. Then we have
\begin{align*}
 C_1(\frac{v-u}{2^M})^{\eps_1}
       +C_5(\frac{v-u}{2^M})^{-\eps_5}
       +C_f(\frac{v-u}{2^M})^{-\eta}
 &\le2^{\eps_1}C_1r^{\eps_1}+C_5r^{-\eps_5}+C_fr^{-\eta}
\\& \le C(C_1r^{\eps_1}+C_5r^{-\eps_5}+C_fr^{-\eta}).
\end{align*}
If $r>\frac{v-u}{2}$, we have $C_1(v-u)^{\eps_1}\le2^{\eps_1}C_1r^{\eps_1}$. Taking the infimum over $r>0$, we obtain \cref{eq:sew:corrected-short}.
For the right-hand side of \cref{eq:sew:corrected-short}, we have
\begin{align} \inf_{r>0}(C_1r^{\eps_1}+C_5r^{-\eps_5}+C_fr^{-\eta})
 =&\inf_{r>0}(r+C_5C_1^{\frac{\eps_5}{\eps_1}}r^{-\frac{\eps_5}{\eps_1}}
       +C_fC_1^{\frac{\eta}{\eps_1}}r^{-\frac{\eta}{\eps_1}})\notag\\
 \le&(r+C_5C_1^{\frac{\eps_5}{\eps_1}}r^{-\frac{\eps_5}{\eps_1}}
       +C_fC_1^{\frac{\eta}{\eps_1}}r^{-\frac{\eta}{\eps_1}})
       \big|_{r=C_1^{\frac{\eps_5}{\eps_1+\eps_5}}C_5^{\frac{\eps_1}{\eps_1+\eps_5}}
       +C_1^{\frac{\eta}{\eps_1+\eta}}C_f^{\frac{\eps_1}{\eps_1+\eta}}}\notag\\
 \le&C(C_1^{\frac{\eps_5}{\eps_1+\eps_5}}
       C_5^{\frac{\eps_1}{\eps_1+\eps_5}}
       +C_1^{\frac{\eta}{\eps_1+\eta}}
       C_f^{\frac{\eps_1}{\eps_1+\eta}}).\label{eq:sew:corrected-scale}
\end{align}
Substituting \cref{eq:sew:corrected-short} and \cref{eq:sew:corrected-scale} into \cref{eq:sew:series-reduction}, by \cref{eq:sew:boundary-decomposition}, we have
\begin{align*}
& \|\mathcal A_t-\mathcal A_s\|_{L^q(\Omega)}
\\ & \le C[(C_1^{\frac{\eps_5}{\eps_1+\eps_5}}
       C_5^{\frac{\eps_1}{\eps_1+\eps_5}}
       +C_1^{\frac{\eta}{\eps_1+\eta}}C_f^{\frac{\eps_1}{\eps_1+\eta}})
       \sum_{j=0}^{\infty}(\frac{t-s}{2^{j+1}})^{\frac{1}{2}} +C_4\sum_{j=0}^{\infty}(\frac{t-s}{2^{j+1}})^{\frac{1}{2}+\eps_4}
       +C_2\sum_{j=0}^{\infty}(\frac{t-s}{2^{j+1}})^{1+\eps_2}]\\
& \le K_1'(C_1^{\frac{\eps_5}{\eps_1+\eps_5}}
       C_5^{\frac{\eps_1}{\eps_1+\eps_5}}
       +C_1^{\frac{\eta}{\eps_1+\eta}}C_f^{\frac{\eps_1}{\eps_1+\eta}})(t-s)^{\frac{1}{2}}+K_2'C_4(t-s)^{\frac{1}{2}+\eps_4}+K_2'C_2(t-s)^{1+\eps_2}.
\end{align*}

\end{proof}



\begin{proof}[Proof of \cref{lem:heat-comparison}]
(i) For \cref{eq:2-point}, we have
\begin{align}\label{eq:heat-two-point-identity}
 &\bigl|P_{\cQ(\Gamma_1,\theta_1)}f(x_1)-P_{\cQ(\Gamma_1,\theta_2)}f(x_2)\bigr|\nonumber\\
 &\le\bigl|P_{\cQ(\Gamma_1,\theta_1)}f(x_1)-P_{\cQ(\Gamma_1,\theta_1)}f(x_2)\bigr|
       +\bigl|P_{\cQ(\Gamma_1,\theta_1)}f(x_2)-P_{\cQ(\Gamma_1,\theta_2)}f(x_2)\bigr|\nonumber\\
 &\le\|\nabla P_{\cQ(\Gamma_1,\theta_1)}f\|_\infty|x_1-x_2|
       +\|(P_{\cQ(\Gamma_1,\theta_1)}-P_{\cQ(\Gamma_1,\theta_2)})f\|_\infty.
\end{align}
For $i\in\{1,2\}$, $\theta>0$ and every integer $m\ge1$, by \cite[Proposition 3]{DG}, we have
\begin{align}\label{eq:heat-derivatives}
 &\|\nabla^mP_{\cQ(\Gamma_i,\theta)}f\|_\infty
 \le C\|\cQ(\Gamma_i,\theta)^{-1}\|^{\frac{m-\alpha}{2}}
       \|f\|_{C^\alpha(\mR^d)} 
 \le C\|f\|_{C^\alpha(\mR^d)}\theta^{H(\alpha-m)}.
\end{align}
For positive definite matrices $Q,R\in\mR^{d\times d}$, set $Q_\eta=(1-\eta)R+\eta Q$ for $0\le\eta\le1$. For every integer $m\ge0$, by the fundamental theorem of calculus and differentiation of \cref{eq:p-gamma}, we have
\begin{align}\label{eq:heat-matrix-integral}
 \|&\nabla^m(P_Q-P_R)f\|_\infty
 \nonumber\\=&\|\int_0^1\frac{\partial}{\partial\eta}\nabla^mP_{Q_\eta}f\,d\eta\|_\infty
 \le\int_0^1\|\frac{\partial}{\partial\eta}\nabla^mP_{Q_\eta}f\|_\infty\,d\eta\nonumber\\
 =&\frac{1}{2}\int_0^1\|\operatorname{Tr}\big[(Q-R)\nabla^{m+2}P_{Q_\eta}f\big]\|_\infty\,d\eta
 \le C\|Q-R\|\int_0^1\|\nabla^{m+2}P_{Q_\eta}f\|_\infty\,d\eta.
\end{align}
From  \cite[Proposition 3]{DG} and Gaussian scaling, we know
\begin{align}\label{eq:heat-matrix-smoothing}
 \|\nabla^{m+2}P_{Q_\eta}f\|_\infty
 \le&C\|Q_\eta^{-1}\|^{\frac{m+2-\alpha}{2}}\|f\|_{C^\alpha(\mR^d)} 
 \le C\|f\|_{C^\alpha(\mR^d)}
       \bigl(\|Q^{-1}\|\vee\|R^{-1}\|\bigr)^{\frac{m+2-\alpha}{2}},
\end{align}
which together with \eqref{eq:heat-matrix-integral} and \cref{def:cov} shows 
\begin{align}\label{eq:scale-calculation}
 &\|\nabla^m(P_{\cQ(\Gamma_i,\theta_1)}-P_{\cQ(\Gamma_i,\theta_2)})f\|_\infty\nonumber\\
 &\le C\|f\|_{C^\alpha(\mR^d)}
       \|\cQ(\Gamma_i,\theta_1)-\cQ(\Gamma_i,\theta_2)\|
       \Bigl(\|\cQ(\Gamma_i,\theta_1)^{-1}\|
       \vee\|\cQ(\Gamma_i,\theta_2)^{-1}\|\Bigr)^{\frac{m+2-\alpha}{2}}\nonumber\\
 &\le C\|f\|_{C^\alpha(\mR^d)}\ell^{H(\alpha-m-2)}
       |\theta_1^{2H}-\theta_2^{2H}|
 \le C\|f\|_{C^\alpha(\mR^d)}\ell^{H(\alpha-m)-1}|\theta_1-\theta_2|.
\end{align}
Plugging \cref{eq:heat-derivatives} and \cref{eq:scale-calculation} into \cref{eq:heat-two-point-identity}, we have
\begin{align*}
 \big|P_{\cQ(\Gamma_1,\theta_1)}f(x_1)-P_{\cQ(\Gamma_1,\theta_2)}f(x_2)\big|
 \le& C\|f\|_{C^\alpha(\mR^d)}
       \big(\theta_1^{-H(1-\alpha)}|x_1-x_2|
       +\ell^{\alpha H-1}|\theta_1-\theta_2|\big)\\
 \le& C\|f\|_{C^\alpha(\mR^d)}\ell^{-(1-\alpha)H}
       \big(|x_1-x_2|+|\theta_1-\theta_2|\ell^{H-1}\big).
\end{align*}
For \cref{eq:4-point}, we have
\begin{align}
 &P_{\cQ(\Gamma_1,\theta_1)}f(x_1)-P_{\cQ(\Gamma_1,\theta_2)}f(x_2)
       -P_{\cQ(\Gamma_2,\theta_1)}f(x_3)+P_{\cQ(\Gamma_2,\theta_2)}f(x_4)\notag\\
 &=P_{\cQ(\Gamma_2,\theta_2)}f(x_1)-P_{\cQ(\Gamma_2,\theta_2)}f(x_2)
       -P_{\cQ(\Gamma_2,\theta_2)}f(x_3)+P_{\cQ(\Gamma_2,\theta_2)}f(x_4)\notag\\
 &\quad+(P_{\cQ(\Gamma_1,\theta_2)}-P_{\cQ(\Gamma_2,\theta_2)})f(x_1)
       -(P_{\cQ(\Gamma_1,\theta_2)}-P_{\cQ(\Gamma_2,\theta_2)})f(x_2)\label{eq:heat-four-point-identity}\\
 &\quad+(P_{\cQ(\Gamma_2,\theta_1)}-P_{\cQ(\Gamma_2,\theta_2)})f(x_1)
       -(P_{\cQ(\Gamma_2,\theta_1)}-P_{\cQ(\Gamma_2,\theta_2)})f(x_3)\notag\\
 &\quad+(P_{\cQ(\Gamma_1,\theta_1)}-P_{\cQ(\Gamma_1,\theta_2)}
       -P_{\cQ(\Gamma_2,\theta_1)}+P_{\cQ(\Gamma_2,\theta_2)})f(x_1)
 =:I_1+I_2+I_3+I_4.
\notag
\end{align}
For $I_1$, by \cref{eq:fourpoint-smooth} and \cref{eq:heat-derivatives}, we have
\begin{align}\label{eq:heat-I1}
 |I_1|
 \le&\|\nabla^2P_{\cQ(\Gamma_2,\theta_2)}f\|_\infty|x_1-x_2|\,|x_1-x_3|
       +\|\nabla P_{\cQ(\Gamma_2,\theta_2)}f\|_\infty|x_1-x_2-x_3+x_4|\nonumber\\
 \le&C\|f\|_{C^\alpha(\mR^d)}(
       \ell^{H(\alpha-2)}|x_1-x_2|\,|x_1-x_3|
       +\ell^{H(\alpha-1)}|x_1-x_2-x_3+x_4|).
\end{align}
For $I_2$, we have
\begin{equation}\label{eq:heat-I2-input}
 |I_2|\le\|\nabla(P_{\cQ(\Gamma_1,\theta_2)}-P_{\cQ(\Gamma_2,\theta_2)})f\|_\infty|x_1-x_2|.
\end{equation}
By \cref{eq:heat-matrix-integral}, \cref{eq:heat-matrix-smoothing} and \cref{def:cov}, for $\theta>0$ and every integer $m\ge0$, we have
\begin{align}\label{eq:covariance-calculation}
 &\|\nabla^m(P_{\cQ(\Gamma_1,\theta)}-P_{\cQ(\Gamma_2,\theta)})f\|_\infty\nonumber\\
 \le&C\|f\|_{C^\alpha(\mR^d)}
       \|\cQ(\Gamma_1,\theta)-\cQ(\Gamma_2,\theta)\|
       (\|\cQ(\Gamma_1,\theta)^{-1}\|
       \vee\|\cQ(\Gamma_2,\theta)^{-1}\|)^{\frac{m+2-\alpha}{2}}\nonumber\\
 \le&C\|f\|_{C^\alpha(\mR^d)}\theta^{H(\alpha-m)}
       \|\Gamma_1\Gamma_1^T-\Gamma_2\Gamma_2^T\|
 \le C\|f\|_{C^\alpha(\mR^d)}\theta^{H(\alpha-m)}|\Gamma_1-\Gamma_2|.
\end{align}
Substituting \cref{eq:covariance-calculation}  into \cref{eq:heat-I2-input}, we have
\begin{equation}\label{eq:heat-I2}
 |I_2|\le C\|f\|_{C^\alpha(\mR^d)}\ell^{H(\alpha-1)}|\Gamma_1-\Gamma_2|\,|x_1-x_2|.
\end{equation}
For $I_3$, by \cref{eq:scale-calculation}, we have
\begin{align}\label{eq:heat-I3}
 |I_3|
 \le&\|\nabla(P_{\cQ(\Gamma_2,\theta_1)}-P_{\cQ(\Gamma_2,\theta_2)})f\|_\infty|x_1-x_3| 
 \le C\|f\|_{C^\alpha(\mR^d)}\ell^{H(\alpha-1)-1}|\theta_1-\theta_2|\,|x_1-x_3|.
\end{align}
For $I_4$, we have
\begin{align}\label{eq:heat-I4-integral}
 |I_4|
 =&|\int_{\theta_2}^{\theta_1}\frac{\partial}{\partial\tau}
       (P_{\cQ(\Gamma_1,\tau)}-P_{\cQ(\Gamma_2,\tau)})f(x_1)\,d\tau|
 \le \int_{\theta_1\wedge\theta_2}^{\theta_1\vee\theta_2}
       \|\frac{\partial}{\partial\tau}
       (P_{\cQ(\Gamma_1,\tau)}-P_{\cQ(\Gamma_2,\tau)})f\|_\infty\,d\tau.
\end{align}
By \cref{eq:heat-derivatives} and \cref{eq:covariance-calculation}, for $\tau>0$, we have
\begin{align}\label{eq:heat-I4-derivative}
 \|\frac{\partial}{\partial\tau}
       (P_{\cQ(\Gamma_1,\tau)}-P_{\cQ(\Gamma_2,\tau)})f\|_\infty
 =&\frac{1}{2}\|\operatorname{Tr}\big[
       \frac{\partial}{\partial\tau}\cQ(\Gamma_1,\tau)
       \nabla^2P_{\cQ(\Gamma_1,\tau)}f
       -\frac{\partial}{\partial\tau}\cQ(\Gamma_2,\tau)
       \nabla^2P_{\cQ(\Gamma_2,\tau)}f\big]\|_\infty\nonumber\\
 \le&C\|\frac{\partial}{\partial\tau}
       (\cQ(\Gamma_1,\tau)-\cQ(\Gamma_2,\tau))\|
       \|\nabla^2P_{\cQ(\Gamma_1,\tau)}f\|_\infty\nonumber\\
 &\quad+C\|\frac{\partial}{\partial\tau}\cQ(\Gamma_2,\tau)\|
       \|\nabla^2(P_{\cQ(\Gamma_1,\tau)}-P_{\cQ(\Gamma_2,\tau)})f\|_\infty\nonumber\\
 \le&C\|f\|_{C^\alpha(\mR^d)}\tau^{\alpha H-1}|\Gamma_1-\Gamma_2|.
\end{align}
 \cref{eq:heat-I4-derivative} together with \cref{eq:heat-I4-integral} gives
\begin{align}\label{eq:heat-I4}
 |I_4|
 \le&C\|f\|_{C^\alpha(\mR^d)}|\Gamma_1-\Gamma_2|
       \int_{\theta_1\wedge\theta_2}^{\theta_1\vee\theta_2}\tau^{\alpha H-1}\,d\tau
 \le C\|f\|_{C^\alpha(\mR^d)}\ell^{\alpha H-1}
       |\theta_1-\theta_2|\,|\Gamma_1-\Gamma_2|.
\end{align}
Combining \cref{eq:heat-I1}, \cref{eq:heat-I2}, \cref{eq:heat-I3} and \cref{eq:heat-I4}, we obtain \cref{eq:4-point}.

(ii)
By Taylor's formula, we have
\begin{align}
 &\int_u^v\big(P_{\cQ(\Gamma_1,r-a)}f(y_r)
       -P_{\cQ(\Gamma_1,u-a)}f(y_u)\big)\,dr -\frac{v-u}{2}\big(P_{\cQ(\Gamma_1,v-a)}f(y_v)
       -P_{\cQ(\Gamma_1,u-a)}f(y_u)\big)\notag\\
 =&\int_u^v\big(
       (r-u)\frac{\partial}{\partial\tau}P_{\cQ(\Gamma_1,\tau)}f(y_u)
       \big|_{\tau=u-a}
       +\nabla P_{\cQ(\Gamma_1,u-a)}f(y_u)(y_r-y_u)\notag\\
 &\qquad+\int_0^1(1-\theta)\frac{d^2}{d\theta^2}
       P_{\cQ(\Gamma_1,u-a+\theta(r-u))}
      f\big(y_u+\theta(y_r-y_u)\big)\,d\theta\big)\,dr\notag\\
 &\quad-\frac{v-u}{2}\big(
       (v-u)\frac{\partial}{\partial\tau}P_{\cQ(\Gamma_1,\tau)}f(y_u)
       \big|_{\tau=u-a}
       +\nabla P_{\cQ(\Gamma_1,u-a)}f(y_u)(y_v-y_u)\notag\\
 &\qquad+\int_0^1(1-\theta)\frac{d^2}{d\theta^2}
       P_{\cQ(\Gamma_1,u-a+\theta(v-u))}
       f\big(y_u+\theta(y_v-y_u)\big)\,d\theta\big)\notag\\
 =&\nabla P_{\cQ(\Gamma_1,u-a)}f(y_u)
       \big(\int_u^v(y_r-y_u)\,dr-\frac{v-u}{2}(y_v-y_u)\big)\notag\\*
 &\quad+\int_u^v\int_0^1(1-\theta)\frac{d^2}{d\theta^2}
       P_{\cQ(\Gamma_1,u-a+\theta(r-u))}
     f\big(y_u+\theta(y_r-y_u)\big)\,d\theta\,dr\notag\\*
 &\quad-\frac{v-u}{2}\int_0^1(1-\theta)\frac{d^2}{d\theta^2}
       P_{\cQ(\Gamma_1,u-a+\theta(v-u))}
       f\big(y_u+\theta(y_v-y_u)\big)\,d\theta.
       \label{eq:heat-quadrature-identity}
\end{align}
For the first term in \cref{eq:heat-quadrature-identity}, by \cref{eq:heat-derivatives}, using $u-a\ge\frac\ell6$, we have
\begin{equation}\label{eq:heat-quadrature-linear-bound}
\begin{aligned}
 &\big|\nabla P_{\cQ(\Gamma_1,u-a)}f(y_u)
       \big(\int_u^v(y_r-y_u)\,dr-\frac{v-u}{2}(y_v-y_u)\big)\big|\\
 \le&C\|f\|_{C^\alpha(\mR^d)}\ell^{-(1-\alpha)H}
       \big|\int_u^v(y_r-y_u)\,dr-\frac{v-u}{2}(y_v-y_u)\big|.
\end{aligned}
\end{equation}
For $u\le r\le v$ and $0\le\theta\le1$, we have
\begin{align}
 &\big|\frac{d^2}{d\theta^2}P_{\cQ(\Gamma_1,u-a+\theta(r-u))}
       f\big(y_u+\theta(y_r-y_u)\big)\big|\notag\\
 =&\big|(r-u)^2\frac{\partial^2}{\partial\tau^2}P_{\cQ(\Gamma_1,\tau)}f(x)
       +2(r-u)\frac{\partial}{\partial\tau}\nabla P_{\cQ(\Gamma_1,\tau)}f(x)\,(y_r-y_u)\notag\\
 &\qquad\qquad\qquad\qquad\qquad+\nabla^2P_{\cQ(\Gamma_1,\tau)}f(x)[y_r-y_u,y_r-y_u]\big|
       \Big|_{\substack{\tau=u-a+\theta(r-u)\\x=y_u+\theta(y_r-y_u)}}\notag\\
 \le&\big((r-u)^2\|\frac{\partial^2}{\partial\tau^2}
       P_{\cQ(\Gamma_1,\tau)}f\|_\infty
       +2(r-u)|y_r-y_u|\|\frac{\partial}{\partial\tau}
       \nabla P_{\cQ(\Gamma_1,\tau)}f\|_\infty \notag\\&\qquad\qquad\qquad\qquad\qquad+|y_r-y_u|^2\|\nabla^2P_{\cQ(\Gamma_1,\tau)}f\|_\infty\big)
       \big|_{\tau=u-a+\theta(r-u)}.
       \label{eq:heat-quadrature-derivative-input}
\end{align}
For the first and second terms in \cref{eq:heat-quadrature-derivative-input}, by \cref{def:cov} and \cref{eq:heat-derivatives}, we have
\begin{align}\label{eq:heat-quadrature-mixed}
\|\frac{\partial}{\partial\tau}\nabla P_{\cQ(\Gamma_1,\tau)}f\|_\infty
 =&\frac{1}{2}\|\operatorname{Tr}\big(
       \frac{\partial}{\partial\tau}\cQ(\Gamma_1,\tau)
       \nabla^3P_{\cQ(\Gamma_1,\tau)}f\big)\|_\infty
 \le C\|\frac{\partial}{\partial\tau}\cQ(\Gamma_1,\tau)\|
       \|\nabla^3P_{\cQ(\Gamma_1,\tau)}f\|_\infty\nonumber\\
 \le&C\|f\|_{C^\alpha(\mR^d)}\tau^{(\alpha-1)H-1}
\end{align}
and
\begin{align}\label{eq:heat-quadrature-time-second}
 \|\frac{\partial^2}{\partial\tau^2}P_{\cQ(\Gamma_1,\tau)}f\|_\infty
 =&\|\frac{1}{2}\operatorname{Tr}\big(
       \frac{\partial^2}{\partial\tau^2}\cQ(\Gamma_1,\tau)
       \nabla^2P_{\cQ(\Gamma_1,\tau)}f\big) +\frac{1}{2}\operatorname{Tr}\big(
       \frac{\partial}{\partial\tau}\cQ(\Gamma_1,\tau)
       \frac{\partial}{\partial\tau}\nabla^2P_{\cQ(\Gamma_1,\tau)}f\big)\|_\infty\nonumber\\
 \le&C\|\frac{\partial^2}{\partial\tau^2}\cQ(\Gamma_1,\tau)\|
       \|\nabla^2P_{\cQ(\Gamma_1,\tau)}f\|_\infty
       +C\|\frac{\partial}{\partial\tau}\cQ(\Gamma_1,\tau)\|^2
       \|\nabla^4P_{\cQ(\Gamma_1,\tau)}f\|_\infty\nonumber\\
 \le&C\|f\|_{C^\alpha(\mR^d)}\tau^{\alpha H-2}.
\end{align}
Substituting \cref{eq:heat-derivatives}, \cref{eq:heat-quadrature-mixed} and \cref{eq:heat-quadrature-time-second} into \cref{eq:heat-quadrature-derivative-input}, using $\frac\ell6\le u-a+\theta(r-u)\le2\ell$, we have
\begin{align}
 &\big|\frac{d^2}{d\theta^2}P_{\cQ(\Gamma_1,u-a+\theta(r-u))}
       f\big(y_u+\theta(y_r-y_u)\big)\big|\notag\\*
 \le&C\|f\|_{C^\alpha(\mR^d)}\big(
       (r-u)^2\ell^{\alpha H-2}
       +2(r-u)|y_r-y_u|\ell^{(\alpha-1)H-1}
       +|y_r-y_u|^2\ell^{(\alpha-2)H}\big) \notag\\
 =&C\|f\|_{C^\alpha(\mR^d)}\ell^{(\alpha-2)H}
       \big(|y_r-y_u|+(r-u)\ell^{H-1}\big)^2.
      \label{eq:heat-quadrature-path}
\end{align}
Applying \cref{eq:heat-quadrature-linear-bound} and \cref{eq:heat-quadrature-path} to \cref{eq:heat-quadrature-identity}, we obtain \cref{eq:heat-quadrature}.
\end{proof}

\section*{Acknowledgment}
 CL is supported by Deutsche Forschungsgemeinschaft (DFG) - Projektnummer 563883019. CL also acknowledges inspiring suggestions from one of the anonymous referees of DFG in spring 2025 on the schemes of multiplicative fractional Brownian motion driven SDEs. Fruitful discussion with Khoa L\^e (Leeds)  is  also acknowledged. 
 
The revision of this manuscript was carried out with the assistance of ChatGPT, an AI model developed by OpenAI, which was used for proofreading, for checking arguments and literature references, and for drafting parts of several elementary proofs. One particular contribution of AI is the removal of the $\varepsilon$ loss that often arises from technical estimates in stochastic sewing \cref{lem:sewing-2} (ii). We achieve this result after intensive discussions and corrections with AI.  In addition, AI provides shorter and easier proofs for \cref{lem:fBM} than ours. Hence we present the ones from AI. All such contributions were reviewed by the authors, who take full responsibility for the content of the paper.  
\bibliographystyle{alpha}
\bibliography{reference}
\end{document}